%% file: zeta35.tex
\documentclass{article}

\usepackage{amsmath, amsthm, amssymb, xspace, graphicx, xcolor, marginnote, hyperref}
\usepackage{booktabs}
\usepackage{longtable}
\usepackage{array}
\usepackage{tikz}
\usetikzlibrary{arrows.meta, decorations.markings, decorations.pathmorphing}

\newtheorem{thm}{Theorem}
\newtheorem{prop}{Proposition}
\newtheorem{lem}{Lemma}
\newtheorem{cor}{Corollary}
\newtheorem{defi}{Definition}

\newcommand{\firstmention}[1]{\textbf{#1}}

\newcommand{\Z}{\mathbb{Z}}
\newcommand{\Q}{\mathbb{Q}}
\newcommand{\R}{\mathbb{R}}
\newcommand{\C}{\mathbb{C}}
\newcommand{\PSL}{\operatorname{PSL}}
\newcommand{\SL}{\operatorname{SL}}
\newcommand{\uhp}{\mathbb{H}}
\newcommand{\im}{\operatorname{Im}}
\newcommand{\re}{\operatorname{Re}}

\title{Apéry-Beukers irrationality proofs, modular forms, and the Conway-Norton moonshine groups}
\author{Dan Romik%
\footnote{%
Department of Mathematics, University of California, Davis, One Shields Ave, Davis CA 95616. \\
email: \texttt{romik@ucdavis.edu}
}
}

\begin{document}

\maketitle

\begin{abstract}
Apéry proved the irrationality of $\zeta(3)$ by constructing two integer sequences with certain properties. Beukers found an interpretation for Apéry's sequences as power series expansion coefficients for functions derived from modular forms. We reframe Beukers' approach as a systematic derivation, obtaining a classification of all irrationality proofs for odd zeta values in his modular forms framework associated with the transformation group $\Gamma_0(6)+6$, which reproduces an irrationality-certifying family of modular forms discovered recently by Bortolotto and Oliveira. We then generalize Beukers' framework to the moonshine groups of Conway-Norton, a family of 175 groups commensurable with $\PSL(2,\Z)$ that includes the group $\Gamma_0(6)+6$ and underlies the theory of monstrous moonshine. We prove that no moonshine group other than $\Gamma_0(6)+6$ yields an irrationality proof within this generalized framework, and that consequently, $\zeta(3)$ is the unique odd zeta value whose irrationality can be proved using Beukers' method applied to moonshine groups.
\end{abstract}


\newpage

\tableofcontents

\section{Introduction}

\subsection{Apéry's irrationality proof}

Let $\zeta(s)$ denote the Riemann zeta function. This paper concerns a particular approach to the famous problem of proving the irrationality of the odd zeta values $\zeta(2n+1)$. The irrationality status of the \emph{even} zeta values is classical: $\zeta(2)=\pi^2/6$ was proved irrational by Legendre in 1794, and the irrationality of $\zeta(2n)$ for all $n\ge1$ is a consequence of Lindemann's 1882 theorem that $\pi$ is transcendental.
By contrast, the situation for odd zeta values is the subject of much contemporary research. Apéry famously established in 1979 the irrationality of $\zeta(3)$ \cite{apery, van-der-poorten}. Fauzan in a recent preprint~\cite{fauzan} claims a proof of the irrationality of $\zeta(5)$; that proof is currently unpublished but has been shown to be correct through formalization in the Lean formal proof language \cite{fasten, romik-zeta5}. The irrationality status of $\zeta(2n+1)$ for $n\ge3$ remains open.

Apéry's proof is the starting point for our investigations. At its heart are two integer sequences $(a_n)_{n=0}^\infty$ and $(b_n)_{n=0}^\infty$ with certain remarkable properties. The two sequences can be defined as certain special solutions of a linear three-term recurrence with polynomial coefficients, namely
\begin{align}
\label{eq:apery-an-def}
a_0 &= 1, \qquad a_1 = 5, \qquad
n^3 a_n = (34n^3- 51n^2 + 27n - 5) a_{n-1} - (n-1)^3 a_{n-2} \qquad (n\ge 2),
\\
\label{eq:apery-bn-def}
b_0 &= 0, \qquad b_1 = 6, \qquad
\, n^3 b_n = (34n^3- 51n^2 + 27n - 5) b_{n-1} \, - (n-1)^3 b_{n-2} \qquad \, (n\ge 2).
\end{align}
To prove that $\zeta(3) \notin \Q$, it is sufficient to establish the following properties satisfied by Apéry's sequences:
\begin{align}
\label{eq:an-is-integer}
a_n & \in \Z,
\\
D_n^3 b_n & \in \Z,
\qquad \textrm{where we denote $D_n = \operatorname{lcm}(1,2,\ldots,n)$},
\label{eq:bn-Dn3-is-integer}
\\
\limsup_{n\to\infty} & \big| b_n - \zeta(3)a_n \big|^{1/n}  \le (\sqrt{2}-1)^4,
\label{eq:an-bn-lincomb-decayrate}
\\
b_n &\neq \zeta(3) a_n \qquad \textrm{for infinitely many values of $n$}.
\label{eq:an-bn-infvaluesn}
\end{align}
From this list of properties, together with the well-known fact that $D_n = e^{(1+o(1))n}$ (equivalent to the prime number theorem) and the numerical observation that $e^3 (\sqrt{2}-1)^4 \approx 0.591 < 1$, the irrationality claim follows immediately; see Cor.~\ref{cor:zeta3-irrational} below.

A few approaches are known for proving the properties \eqref{eq:an-is-integer}--\eqref{eq:an-bn-infvaluesn}, some completely elementary \cite{beukers-blms, van-der-poorten}. Of particular interest to us is the approach proposed by Beukers \cite{beukers-asterisque} that looked at the sequences $(a_n)$ and $(b_n)$ through the lens of the theory of modular forms.

\subsection{Beukers' modular forms approach}

Throughout, $z$ will denote a complex variable taking values in the upper half-plane $\uhp = \{ z\in\C \,:\, \im(z)>0 \}$. Denote $q=e^{2\pi i z}$, and let $\eta(z) = q^{1/24} \prod_{n=1}^\infty (1-q^n)$ denote the Dedekind eta function. For $k\ge1$, let
$E_{2k}(z) = 1 - \frac{4k}{B_{2k}} \sum_{n=1}^\infty \sigma_{2k-1}(n) q^n$
denote the classical Eisenstein series (where $\sigma_\alpha(n) = \sum_{d\,|\, n} d^\alpha$ is the divisor function, and $B_{2k}$ are the Bernoulli numbers).
Beukers defined the following functions:
\begin{align}
\label{eq:def-beukerstofz}
t(z) &= \left( \frac{ \eta(z) \eta(6z)}{\eta(2z)\eta(3z)} \right)^{12},
\\
\label{eq:def-beukersfofz}
f(z) &= \frac{ (\eta(2z) \eta(3z))^7 }{ (\eta(z)\eta(6z))^5 },
\\
\label{eq:def-beukersgofz}
g(z) &= \frac{1}{240} \Big( E_4(z) - 28 E_4(2z) + 63 E_4(3z) - 36 E_4(6z) \Big),
\\
\widetilde{g}(z) &= 
4\pi^3 i
\int_z^{i\infty} g(w)(w-z)^2\,dw.
\end{align}
The function $t(z)$ is a modular function, $f(z)$, $g(z)$ are modular forms, and $\widetilde{g}(z)$ is a so-called Eichler integral of $g(z)$.
Beukers showed that Apéry's integer sequences $(a_n)_{n=0}^\infty$, $(b_n)_{n=0}^\infty$ defined in \eqref{eq:apery-an-def}--\eqref{eq:apery-bn-def} can be interpreted in terms of these functions. Specifically, he proved:

\begin{thm}
\label{thm:beukers}
Let $(a_n)_{n=0}^\infty$ and $(b_n)_{n=0}^\infty$ be the sequences of coefficients in the power series expansions
\begin{align}
f(z) &= \sum_{n=0}^\infty a_n t(z)^n,
\label{eq:fofz-aofn-rel}
\\
\label{eq:sixfgofz-bofn-rel}
6f(z) \widetilde{g}(z) & = \sum_{n=0}^\infty b_n t(z)^n.
\end{align}
Then the sequences satisfy the properties \eqref{eq:an-is-integer}--\eqref{eq:an-bn-infvaluesn}.
\end{thm}

Beukers' proof of Theorem~\ref{thm:beukers} makes use only of structural properties of the functions $f(z)$, $\widetilde{g}(z)$ and $t(z)$ and the geometry of the modular curve they are associated with. Moreover, while Beukers notes that these sequences coincide with Apéry's sequences as defined in \eqref{eq:apery-an-def}--\eqref{eq:apery-bn-def}, his proof does not rely on this connection in a logical sense; thus, Beukers' modular forms approach provides a truly independent route towards proving the irrationality of $\zeta(3)$. This approach is more conceptual than Apéry's original approach, and raises the question of whether Beukers' methods can be generalized in a way that allows proving the irrationality of other number-theoretic constants. 
This question has only recently begun to be addressed directly in the literature in work by Bortolotto and Oliveira \cite{bortolotto-oliveira}, who applied Beukers' construction for $\zeta(3)$ to the Fricke groups $\Gamma_0(N)+N$ with $N = 10, 14, 15, 21, 26, 35, 39$; their numerical computations indicate that at each of these levels the resulting linear forms decay too slowly to yield an irrationality proof, so that among the levels they examined, Beukers' original level $N=6$ is the only one at which the method succeeds. Earlier work by Yang \cite{yang-aperylimits} has related motivation. One of our goals in this work has been to develop a more general framework that pursues this question, if not to a full resolution, then at least to a natural boundary. Our framework focuses on a particularly natural and rich class of objects: the \firstmention{Conway-Norton moonshine groups}.

\subsection{The Conway-Norton moonshine groups}

In a parallel thread of research (that coincidentally also had its beginnings in 1978--1979, roughly the same period when Apéry discovered and published his irrationality proof), Conway and Norton conjectured a remarkable connection between the monster group and modular forms, which they dubbed ``monstrous moonshine.'' Their conjecture, which was later proved by Borcherds \cite{borcherds} and has grown into a substantial area of research, revolved around a list of 175 subgroups of $\PSL(2,\R)$ (174 of them distinct) with an arithmetic flavor, now known as the Conway-Norton moonshine groups. Each of the groups $\Gamma$ has an associated genus-0 modular curve $X_\Gamma = \uhp^* / F_\Gamma$, where $\uhp^* = \uhp \cup \Q \cup \{\infty\}$ is the extended upper half-plane and $F_\Gamma$ is a finite-index subgroup of~$\Gamma$, known as its \firstmention{fixing group}. The hauptmodul $T(z)$ of $X_\Gamma$, properly normalized, is known as the \firstmention{McKay-Thompson series} for $\Gamma$, and is a modular function whose $q$-series coefficients appear through a certain pattern in the character table of the monster group. For details, refer to \cite{conway-norton, gannon}.

Our main goal in this work is to explore the use of Conway-Norton's family of groups in the study of the irrationality of $\zeta(3)$ and other number-theoretic constants. The starting point is the observation that Beukers' function $t(z)$ from~\eqref{eq:def-beukerstofz} is a hauptmodul for the group $\Gamma_0(6)+6$, which corresponds in Conway-Norton's notation to the monster group conjugacy class 6B. A natural question we wished to investigate was whether Beukers' irrationality-proving technique may prove fruitful when applied in the context of the other moonshine groups.

Let us summarize the Conway-Norton notation which underlies our discussion. 
For $N\ge1$, let
$$
\Gamma_0(N) = \left\{ \begin{pmatrix} a&b\\c&d \end{pmatrix} \in \PSL(2,\Z) \,:\, 
c \equiv 0 \pmod{N}
\right\},
$$
denote the Hecke congruence subgroup of level~$N$. Each Conway-Norton group can be represented as
\begin{equation}
\label{eq:conway-norton-representation}
\Gamma = \Gamma_0(n \,|\, h) + \langle w_e, w_f, \ldots, w_g \rangle,
\end{equation}
the group generated by $\Gamma_0(n \,|\, h)$ by adjoining to it additional elements $w_e,w_f,\ldots,w_g$,
where the meaning of this notation is as follows: $n,h\ge1$ are parameters attached to the group with $h\mid 24$ and $h\mid n$; $\Gamma_0(n \,|\, h)$ is the group conjugate to $\Gamma_0(n/h)$ under the map $z\mapsto hz$; $e, f, \ldots, g$ are additional integer-valued parameters which are exact divisors of $n/h$; and $w_e, w_f, \ldots, w_g$ are elements of $\PSL(2,\R)$ associated to $e,f,\ldots,g$, the so-called \firstmention{Atkin-Lehner transformations}.
Each of the groups has a \firstmention{name} and a \firstmention{symbol}: the name is the notation assigned in the Atlas of Finite Group Representations to one of the 194 conjugacy classes of the monster group \cite{atlas-reps-monster}, except that only 172 of the conjugacy class names are actually used (22 others being redundant repetitions already accounted for by conjugacy classes from the list of 172, due to the fact that each conjugacy class and its inverse are associated with the same group); and except that 3 additional ``ghost names'' (25Z, 49Z, 50Z) are added in the Conway-Norton list that do not correspond to any monster group conjugacy class. The symbol is a shorthand notation encoding the precise representation of the group as \eqref{eq:conway-norton-representation}.

The group $\Gamma$ in \eqref{eq:conway-norton-representation} contains $\Gamma_0(N)$ for the base value $N=nh$, and is contained in the normalizer of $\Gamma_0(N)$ in $\PSL(2,\R)$.

Each Conway-Norton group as above has an associated subgroup called its fixing group, denoted $F_\Gamma$, which is a subgroup of $\Gamma$ of index $h$, and an associated genus $0$ modular curve $X_\Gamma = \uhp^* / F_\Gamma$. The curve $X_\Gamma$ being of genus 0, it possesses a \firstmention{hauptmodul}, that is, a biholomorphic map $t:X_\Gamma\to \mathbb{P}^1$ realizing the isomorphism of $X_\Gamma$ with the Riemann sphere. It is traditional and customary to identify a hauptmodul with an ordinary function $t:\uhp \to \mathbb{P}^1$ of a complex variable that is invariant under $F_\Gamma$. Since the map $z \mapsto z+1$ belongs to the fixing groups $F_\Gamma$, all hauptmoduln of Conway-Norton groups satisfy $t(z+1)=t(z)$, or equivalently, are meromorphic expressions in the variable $q=e^{2\pi iz}$ for $|q|<1$, and therefore possess a $q$-series expansion
$$
t(z) = \frac{a}{q} + b + cq + dq^2 + \ldots 
$$
in a neighborhood of $q=0$.
The choice of hauptmodul can be made unique if one specifies that the $q$-series expansion should have the form
$$
T = \frac{1}{q} + cq + dq^2 + \ldots .
$$
With this normalization, the hauptmodul is referred to as the McKay-Thompson series of the group $\Gamma$, and denoted $T_\Gamma$.

The list of Conway-Norton groups consists of 175 entries, with two of them (27A and 27B) corresponding to the same group; thus, for our purposes it is more helpful to consider the list as consisting of 174 \emph{distinct} groups and to merge the 27A and 27B entries into a single entry labeled 27AB.
See the table in Appendix~\ref{app:cn-groups} for the full list with their class, symbol and additional information.

\subsection{Our contributions}
\label{subsec:main-results}

In this paper we make three main contributions.

\paragraph{Systematic derivation of Beukers' functions and the Bortolotto-Oliveira family.} Our efforts began by revisiting Beukers' seminal work \cite{beukers-asterisque} and rethinking his approach in a way that would make possible the generalization we were interested in. A key obstacle was that Beukers' results were presented as a \emph{verification} rather than as a \emph{derivation}: the functions \eqref{eq:def-beukerstofz}--\eqref{eq:def-beukersgofz} are simply defined rather than obtained through some sort of systematic process, and their properties verified in a somewhat ad hoc manner. Our new treatment of Beukers' ideas solves this problem, and derives Beukers' functions in an essentially guess-free manner: starting from a set of natural assumptions about structural properties of the functions $f(z)$, $g(z)$, $t(z)$ that are guided by the desire to apply them to obtain an irrationality proof for $\zeta(3)$, Beukers' functions are reproduced. The only assumption used as input in this process that is arbitrary in nature is the decision to use the Conway-Norton group $\Gamma_0(6)+6$ (also denoted using its symbol $6+6$) associated with monster conjugacy class 6B.

In the process of carrying out this new derivation, we discovered that Beukers' function $f(z)$ is not the unique one that leads to a $\zeta(3)$ irrationality proof, but is in fact a single instance of an infinite family of functions which all share this property. This turned out to be a known result, previously discovered by Bortolotto and Oliveira in their recent work \cite{bortolotto-oliveira}. Our derivation includes a new result explaining why Beukers' function $f(z)$ is the most natural element of the Bortolotto-Oliveira family through four different characterizations singling out Beukers' function; see Theorem~\ref{thm:beukers-f-characterization} in Sec.~\ref{sec:characterizing-beukersf}.

Our new derivation has one more novel feature worth mentioning. Beukers' analysis \cite{beukers-asterisque}, and its more general application \cite{bortolotto-oliveira}, both rely on an analytic continuation lemma due to Hecke as a key component. We devised an alternative approach relying on an Abelian summation lemma --- Lemma~\ref{lem:analytic-continuation} in Sec.~\ref{sec:abelian-summation-lemma} --- which, despite belonging to a circle of ideas known in analytic number theory folklore, does not seem to be documented in the literature in the precise form in which we use it, and is of independent interest.

\paragraph{A general framework for Apéry-Beukers irrationality proofs.} Following the detailed rederivation of Beukers' and Bortolotto and Oliveira's results, we develop in Sec.~\ref{sec:general-conway-norton} a general framework that generalizes the method to an arbitrary group from the Conway-Norton list of moonshine groups. The method is defined to be as general as possible within the scope of this class of arithmetic groups and the class of irrationality proofs singling out the odd zeta values $\zeta(2k+1)$. We illustrate how the method works with several concrete examples analyzed in detail as part of the work of fleshing out the correct generality. We show that the method does not produce new irrationality proofs for the analyzed examples, with each example's failure serving as motivation for a part of the definitions in the general framework. This is done in Sections~\ref{sec:cn-four-examples}--\ref{sec:beukers-triples}.

\paragraph{Classification of Apéry-Beukers irrationality proofs.} Finally, in Sec.~\ref{sec:cn-classification} we prove what may be considered as this paper's main result, which is the statement that --- perhaps surprisingly --- within the framework we constructed, the Apéry-Beukers method works only on Conway-Norton class 6B, only to prove irrationality of $\zeta(3)$ and no other constant, and with the family of irrationality-certifying functions $(t,f,g)$ being precisely the Bortolotto-Oliveira family of known solutions.
For the Fricke groups considered by Bortolotto and Oliveira, this confirms their numerical findings with complete proofs, and extends them to all Conway–Norton groups, all even weights, and all choices of the hauptmodul.
See Theorem~\ref{thm:classification-summary} below for a summarized statement, and 
Theorem~\ref{thm:classification-new} in Sec.~\ref{sec:cn-classification} for the full details.

\subsection{Main new result}

We believe that the value of the contributions in the paper lies more in the approach and the framework we are developing than in any one particular result. However, the main new mathematical result can be summarized as follows.

\begin{thm}[Classification of Apéry-Beukers irrationality proofs in the Conway-Norton moonshine group landscape]
\label{thm:classification-summary}

In the framework of Apéry-Beukers-style irrationality proofs associated with Conway-Norton moonshine groups, as defined in Sec.~\ref{sec:general-conway-norton}, the only irrationality proofs are those proving irrationality of $\zeta(3)$ using the group $\Gamma_0(6)+6$ associated with Conway-Norton class 6B, and the functions $t, f, g$ in the one-parameter family given in Theorem~\ref{thm:classification-assumptions19}.
\end{thm}

This result does not preclude the existence of yet-undiscovered irrationality proofs following the Apéry-Beukers approach, since the scope of our framework is not exhaustive of the types of modular curves one can work with, and since we limited the current framework to modular forms of even weight. Producing a full classification of all irrationality proofs that can be constructed using the modular forms approach remains an interesting open problem, which we hope to address in future work.

\subsection{AI usage statement}

The author used Claude AI models for help with proofs, writing code, and drafting parts of the manuscript, which he then edited for clarity. The author takes responsibility for all content.

\section{Preliminaries}

\subsection{The modular form spaces $M_k(\Gamma_0(N))$ and their old Eisenstein subspaces}

Our analysis will involve modular forms of particular types that can be related to special values $\zeta(s)$ because of the form their associated $L$-functions take. We recall some relevant definitions.
For $N\ge1$, with $\Gamma_0(N)$ denoting as above
the Hecke congruence subgroup of level~$N$, denote by $X_0(N) = \uhp^*/\Gamma_0(N)$ the associated modular curve, where $\uhp^* = \uhp \cup \Q \cup \{\infty\}$ is the extended upper half-plane. Let $k\ge1$ be even. The modular form space $M_k(\Gamma_0(N))$ consists of all holomorphic modular forms of weight $k$ for $\Gamma_0(N)$, that is, holomorphic functions $f:\uhp\to\C$ satisfying
$$
f\left( \frac{az+b}{cz+d} \right) = (cz+d)^k f(z) \qquad \textrm{for all } \begin{pmatrix}a&b\\c&d\end{pmatrix} \in \Gamma_0(N)
$$
and the additional condition that $f$ is holomorphic at all cusps of $X_0(N)$. 

More generally, let $\Gamma$ be a discrete subgroup of $\PSL(2,\R)$ commensurable with $\PSL(2,\Z)$. For a real matrix $\gamma = \begin{pmatrix} a & b \\ c& d\end{pmatrix}$ with $\det\gamma>0$, and a function $f : \uhp \to \C$, define the weight-$k$ slash operator
$$
\left( f \big|_k \gamma \right)(z)
=
(\det \gamma)^{k/2} (cz+d)^{-k} f\!\left( \frac{az+b}{cz+d} \right),
$$
an expression which depends on $\gamma$ only through its image in $\PSL(2,\R)$. By a \firstmention{character} of $\Gamma$ we mean a group homomorphism $\chi : \Gamma \to \C^\times$. Given such a $\chi$, we denote by $M_k(\Gamma,\chi)$ the space of holomorphic functions $f:\uhp\to\C$ that are holomorphic at the cusps of $\uhp^*/\Gamma$ and satisfy
$$
f \big|_k \gamma = \chi(\gamma) f
\qquad \textrm{for all } \gamma \in \Gamma.
$$
An element of $M_k(\Gamma,\chi)$ is called a \firstmention{modular form of weight $k$ for $\Gamma$ with respect to the character $\chi$}. When $\chi$ is the trivial character we write $M_k(\Gamma) = M_k(\Gamma,\chi)$, consistently with the notation used above for $\Gamma=\Gamma_0(N)$.

The vector space $M_k(\Gamma_0(N))$ decomposes into a direct sum
$$
M_k(\Gamma_0(N)) = E_k(\Gamma_0(N)) \oplus
S_k(\Gamma_0(N)),
$$
where $S_k(\Gamma_0(N))$ is the subspace of cusp forms; and $E_k(\Gamma_0(N))$ is the Eisenstein subspace, spanned by Eisenstein series $G_{k, a}^{(N)}(z)$, as $a$ ranges over the cusps of $X_0(N)$. These Eisenstein series are linearly independent in the case $k\ge4$. For $k=2$ this needs a slight modification: the individual series $G_{2,a}^{(N)}(z)$ are not holomorphic modular forms, and $E_2(\Gamma_0(N))$ is spanned instead by the linear combinations of them whose coefficients satisfy one linear condition. Thus if we denote by $s_N$ the number of cusps of $X_0(N)$, the dimension of $E_k(\Gamma_0(N))$ is $s_N$ for $k\ge4$ and $s_N-1$ for $k=2$. The value of $s_N$ is known \cite[Sec.~3.8, p.~103]{diamond-shurman} to be
$$
s_N = \sum_{d \,|\, N} \varphi(\gcd(d,N/d)).
$$

Assume that $k\ge4$. We will focus our attention on the particular elements of $E_k(\Gamma_0(N))$ which are ``old Eisenstein series''. These are the functions $E_k(d z)$ where $d \,|\, N$; it is a standard fact that they form a linearly independent subset of $E_k(\Gamma_0(N))$ \cite[Thm.~4.5.2]{diamond-shurman}. We refer to the subspace of $E_k(\Gamma_0(N))$ that they span as the \firstmention{old Eisenstein subspace}, and denote it by $E_k^{\textnormal{(old)}}(\Gamma_0(N))$. This subspace has dimension $d(N)$, the number of divisors of $N$. 

For the case $k=2$ the situation is slightly different; in this case, the function 
$
E_2(z) - d E_2(d z)
$ is in $E_2(\Gamma_0(N))$ for any divisor $d \,|\, N$ greater than $1$, and these functions are linearly independent \cite[Thm.~4.6.2]{diamond-shurman}. The old Eisenstein subspace for weight $2$, denoted $E_2^{\textnormal{(old)}}(\Gamma_0(N))$, is defined as the subspace of $M_2(\Gamma_0(N))$ spanned by these functions, and has dimension $d(N)-1$.

\subsection{Linear ODEs satisfied by modular forms}

\label{sec:linear-ODEs-modforms}

One tool that will play a role in our analysis is the theory of linear differential equations satisfied by modular forms. A foundational result in this theory is attributed to Stiller \cite{stiller}, though in various forms it has been known since the late nineteenth century; see the discussion in \cite[pp.~61, 102]{zagier123}. The statement of Stiller's theorem, as given in Yang \cite{yang}, is as follows.

\begin{thm}[Homogeneous linear ODE satisfied by a modular form]
\label{thm:stiller-yang}
Let $\Gamma$ be a discrete subgroup of $\PSL(2,\R)$ commensurable with $\PSL(2,\Z)$. Suppose that $t=t(q)$ is a non-constant (meromorphic) modular function invariant under $\Gamma$, and that $f(t) = f(t(q))$ is a (meromorphic) modular form of weight $k$ on the group $\Gamma$ with respect to a character $\chi$ of~$\Gamma$. Then the functions $f(t)$, $z f(t)$, \ldots, $z^k f(t)$, regarded as functions of $t$, are linearly independent solutions of a $(k+1)$-st order linear differential equation of the form
\begin{equation} \label{eq:modular-ode-yang}
D_t^{k+1} \varphi + r_k(t) D_t^k \varphi + r_{k-1}(t) D_t^{k-1} \varphi + \ldots + r_0(t) \varphi = 0,
\end{equation}
where $\varphi$ is the unknown function, $D_t = t \frac{d}{dt}$, and $r_j(t)$ are algebraic functions of $t$. More precisely, denoting $D_q = q \frac{d}{dq} = \frac{1}{2\pi i} \frac{d}{dz}$, and setting
\begin{align}
G_1 &= \frac{D_q t}{t} = \frac{1}{2\pi i} \frac{t'(z)}{t(z)}, 
\label{eq:yangthm-def-G1}
\\
G_2 &= \frac{D_q F}{F} = \frac{1}{2\pi i} \frac{F'(z)}{F(z)}, 
\label{eq:yangthm-def-G2}
\\
p_1(t) &= 
\frac{D_q G_1 - \frac{2}{k} G_1 G_2}{G_1^2}
\label{eq:yangthm-def-p1}
\\
p_2(t) &= - \frac{D_q G_2 - \frac{1}{k} G_2^2}{G_1^2},
\label{eq:yangthm-def-p2}
\end{align}
the functions $r_j(t)$ can be expressed as polynomials in $t$, $p_1$, $p_2$, and derivatives of $p_1$ and $p_2$. 
In the specific case $k=1$, the equation \eqref{eq:modular-ode-yang} takes the form
\begin{equation}
\label{eq:modular-ode-casek1}
D_t^2 \varphi + p_1 D_t \varphi + p_2 = 0.
\end{equation}
In the specific case $k=2$, \eqref{eq:modular-ode-yang} takes the form
\begin{equation} \label{eq:modular-ode-casek2}
D_t^3 \varphi + 3 p_1 D_t^2 \varphi + (2p_1^2 + t p_1' + 2p_2) D_t \varphi + (2 p_1 p_2 + t p_2') \varphi = 0.
\end{equation}
\end{thm}

\subsection{An Abelian summation lemma}

%
%

\label{sec:abelian-summation-lemma}

Our analysis will require evaluating certain radial limits of mixed Dirichlet-power series. The following Abelian summation lemma encapsulates the relevant calculations. We have not seen a precise result with this formulation in the literature (and believe the result is quite natural and deserves to be more widely known); the technique used in the proof is a standard Mellin inversion argument.

\begin{lem}[Summability of mixed Dirichlet-power series] 
\label{lem:analytic-continuation}
Let $\alpha\in\R$, and let $(a_n)_{n=1}^\infty$ be a sequence of complex numbers satisfying $a_n = O(n^{\alpha+\epsilon})$ for any $\epsilon>0$. Denote
\begin{align*}
\varphi(x, s) &= \sum_{n=1}^\infty \frac{a_n x^n}{n^s}
\qquad (s \in \C, \ 0<x<1),
\\
F(s) &= \sum_{n=1}^\infty \frac{a_n}{n^s}
\ \quad \qquad (\re(s) > 1+\alpha).
\end{align*}
Assume that $F(s)$ has an analytic continuation (which we also denote $F(s)$) to a half-plane $\re(s)>\mu$ for some $\mu < 1+\alpha$, with the further property that for any closed interval $[A,B] \subset (\mu,\infty)$ there exists some $\delta \in \R$ such that
\begin{equation} \label{eq:Fofs-verticalstrip-bound}
F(\sigma+it) = O(|t|^\delta) 
\quad \textrm{as $t\to\pm \infty$ uniformly as $\sigma$ ranges over $[A,B]$}.
\end{equation}
Then for any $\sigma > \mu$ we have
\begin{equation}
\label{eq:dirichletpower-radiallim}
\lim_{x\nearrow 1} \varphi(x, \sigma) = F(\sigma).
\end{equation}
\end{lem}

\begin{proof}
First, recall the standard asymptotic bound for the gamma function on vertical strips: \cite[p.~34]{paris-kaminski} for any real numbers $\sigma_1 < \sigma_2$, we have
\begin{equation}
\label{eq:gamma-bound}
|\Gamma(x+iy)| = O\left( |y|^{x-1/2} e^{-\pi |y|/2} \right) \quad \textrm{uniformly as $x,y$ range over\ \ }\Big\{ |y| \ge 1, \ \sigma_1 \le x \le \sigma_2 \Big\}.
\end{equation}

Fix $\sigma>\mu$. By a standard Mellin transform calculation, for any $s$ with $\re(s)> \max(0, 1+\alpha-\sigma)$ we have that
\begin{align*}
\int_0^\infty \varphi(e^{-t}, \sigma) t^{s-1}\, dt &=
\int_0^\infty \sum_{n=1}^\infty \frac{a_n e^{-nt}}{n^\sigma} t^{s-1} \,dt
=
\sum_{n=1}^\infty \frac{a_n}{n^\sigma} \int_0^\infty e^{-nt} t^{s-1} \,dt
\\ & =
\sum_{n=1}^\infty \frac{a_n}{n^\sigma} n^{-s} \Gamma(s)
= \Gamma(s) F(s+\sigma).
\end{align*}
Here, the step of swapping the order of the integration and summation is justified by noting that
\begin{align*}
\int_0^\infty \sum_{n=1}^\infty \left| \frac{a_n e^{-nt}}{n^\sigma} t^{s-1}\right| \,dt
&=
\int_0^\infty \sum_{n=1}^\infty \frac{|a_n| e^{-nt}}{n^\sigma} t^{\re(s)-1} \,dt
=
\sum_{n=1}^\infty \frac{|a_n|}{n^\sigma} \int_0^\infty e^{-nt} t^{\re(s)-1} \,dt
\\ &=
\sum_{n=1}^\infty \frac{|a_n|}{n^\sigma} n^{-\re(s)} \int_0^\infty e^{-u} u^{\re(s)-1} \,du
=
\Gamma( \re(s) ) \sum_{n=1}^\infty \frac{|a_n|}{n^{\sigma+\re(s)}} < \infty.
\end{align*}
Denote $\kappa = 1 + \max(0,1+\alpha-\sigma)$.
By Mellin inversion, we have that
\begin{equation}
\label{eq:invmellin-varphi}
\varphi(e^{-t}, \sigma) = 
\frac{1}{2\pi i} \int_{\kappa-i\infty}^{\kappa+i\infty} \Gamma(s)F(s + \sigma) t^{-s} \, ds
\qquad (t>0).
\end{equation}
Set $\nu_0 = \max\left(-\frac12, \frac{\mu-\sigma}{2}\right)$.
Note that $\nu_0 > \mu-\sigma$, so in particular $F(s+\sigma)$ is holomorphic in a half-plane $\re(s)>\mu-\sigma$ containing the vertical line $\re(s)=\nu_0$;
also, we have $-\frac12 \le \nu_0 < 0$.

We now shift the integration contour to the left, transforming it into the line $\re(s)=\nu_0$. 
The integrand $\Gamma(s)F(s+\sigma)t^{-s}$ has a possible simple pole at $s=0$, with residue $F(\sigma)$, and no other singularities bounded between the original contour and the shifted one.
Therefore, by the residue theorem and a standard limiting argument making use of \eqref{eq:Fofs-verticalstrip-bound} and \eqref{eq:gamma-bound}, the relation \eqref{eq:invmellin-varphi} becomes
$$
\varphi(e^{-t}, \sigma) = 
F(\sigma) + 
\frac{1}{2\pi i} \int_{\nu_0-i\infty}^{\nu_0+i\infty} \Gamma(s)F(s + \sigma) t^{-s} \, ds.
$$
From this, it follows (again using \eqref{eq:Fofs-verticalstrip-bound} and \eqref{eq:gamma-bound}) that, for some constants $C_1,C_2,C_3>0$, and for some $\delta \in \R$ (depending on $\sigma$) guaranteed to exist as part of the Lemma's assumptions,
\begin{align*}
\Big| \varphi(e^{-t}, \sigma) - F(\sigma) \Big| 
&\le 
\frac{1}{2\pi}
\int_{-\infty}^\infty |\Gamma(\nu_0+i u)| \cdot |F(\sigma + \nu_0 + i u)| \cdot |t^{-\nu_0 - iu}| \, du
\\ &=
\frac{1}{2\pi}
t^{-\nu_0} 
\int_{-\infty}^\infty |\Gamma(\nu_0+i u)| \cdot |F(\sigma + \nu_0 + i u)| \, du
\\ & \le 
C_1 t^{-\nu_0} \left( C_2 + 2 \int_1^\infty e^{-\pi |u|/2} |u|^{\nu_0 + \delta -1/2} \,du \right)
\le C_3 t^{-\nu_0}
\xrightarrow[t \to 0+]{} 0 
\ \ \ \textrm{(since $\nu_0<0$).}
\end{align*}
This is equivalent to \eqref{eq:dirichletpower-radiallim}, and finishes the proof.
\end{proof}

\section{A motivated derivation of Beukers' functions and the Bortolotto-Oliveira family}

\label{sec:motivated-derivation-beukers}

Beukers framed the construction used in his $\zeta(3)$ irrationality proof as a \emph{verification}, not a derivation: the functions in \eqref{eq:def-beukerstofz}--\eqref{eq:def-beukersgofz} were simply defined without an explanation of how they were found, and their properties verified in a post hoc manner. This presents a challenge for extending Beukers' work to analogous settings. In this section we reproduce Beukers' results in a way that allows us to derive the functions he defines, starting from a certain set of assumptions tied to the way the irrationality argument works. The idea is to give a clearer view of the underlying structure of Beukers' variant of Apéry's irrationality proof, and to set the stage for further generalization in the next section.

In the process of deriving Beukers' functions, we will encounter an intriguing phenomenon, namely that Beukers' functions are in fact just a single member of a larger one-parameter family of constructions, each of which can be used to prove the irrationality of $\zeta(3)$. We are not the first to make this discovery: this phenomenon was already discovered recently by Bortolotto and Oliveira~\cite{bortolotto-oliveira}. Our derivation can therefore be interpreted as giving a motivated way to understand that recent discovery. In our analysis we will go further and show how Beukers' functions are not just a random element of the one-parameter family, but can be understood as the most natural element of the family in several distinct senses: see Theorem~\ref{thm:beukers-f-characterization} in Sec.~\ref{sec:characterizing-beukersf}. 
This sheds light on the apparent historical coincidence that Beukers' original construction, discovered out of the motivation to reproduce Apéry's sequence \eqref{eq:apery-an-def}--\eqref{eq:apery-bn-def} using modular forms, remained for a long time the only construction of its kind that was known, with the more general family being noticed much later.

Below we assume that $t(z)$, $f(z)$, $g(z)$ are still-unknown meromorphic functions on $\uhp$, and that $\widetilde{g}(z)$ is an additional function defined by
\begin{equation}
\label{eq:widetilde-g-def}
\widetilde{g}(z)
=
4\pi^3 i
\int_z^{i\infty} g(w)(w-z)^2\,dw.
\end{equation}

\subsection{Assumptions}

\label{sec:assumptions}

We will make the following assumptions:
\begin{enumerate}

\item \textbf{Choice of transformation group.} $\Gamma$ is a group chosen from the list of Conway-Norton moonshine groups. We make the specific choice $\Gamma = \Gamma_0(6|1)+6$ (the group associated with Monster conjugacy class 6B), defined as the group generated from $\Gamma_0(6)$ by adjoining to it the \firstmention{Fricke involution}
$$
W_6 = \begin{pmatrix} 0 & -1 \\ 6 & 0\end{pmatrix}.
$$

\item \textbf{Requirements for the hauptmodul.} $t(z)$ is a hauptmodul for $\Gamma$ with a $q$-series expansion with integer coefficients that starts as
\begin{equation}
\label{eq:hauptmodul-6B-assumption} 
t(z) = q + c_2 q^2 + c_3 q^3 + \ldots
\end{equation}

\item \textbf{Modularity assumptions on $f$.} $f(z) \in M_2(\Gamma,\chi) \cap E_2^{\textnormal{(old)}}(\Gamma_0(6))$, where $\chi$ is some character of $\Gamma$. 

\item \textbf{Normalization for $f$.} $f(z)$ is normalized to have constant term~1 in its $q$-series expansion.

\item \textbf{Modularity assumptions on $g$.} $g(z) \in M_4(\Gamma,\chi) \cap E_4^{\textnormal{(old)}}(\Gamma_0(6))$, where $\chi$ is the same character of $\Gamma$ as in Assumption $3$ above, and the $q$-series expansion of $g(z)$ has vanishing constant term. 

\item \textbf{First analytic continuation condition.} The $L$-function $L(s)$ associated to the modular form $g$ has an analytic continuation to a half-plane $\re(s)>\sigma_0$ for some $\sigma_0<1$. (See \eqref{eq:def-Lofs} below for the definition of $L(s)$.)

\item \textbf{Modular-like transformation law.} The function 
\begin{equation}
\label{eq:def-hofz}
h(z) = \widetilde{g}(z) - \frac16 \zeta(3)
\end{equation}
satisfies the transformation law
\begin{equation}
\label{eq:h-modularrel}
h(-1/6z) = \frac16 \chi(W_6)  z^{-2} h(z)
\qquad (z\in \uhp).
\end{equation}

\item \textbf{Second analytic continuation condition.} The function $C(u)$, holomorphic in a neighborhood of $u=0$ and defined uniquely in that neighborhood by the requirement that
\begin{equation}
\label{def:Cofu}
C(t(z)) = f(z) h(z)
\end{equation}
for all $z\in \uhp$ with $\im(z)$ sufficiently large,
has an analytic continuation to a disk $|u|<R$ for some $R > e^3$.

\item \textbf{Bounded denominators.} The coefficients of the $q$-series expansion of $f(z)$ are rational numbers and have bounded denominators; that is, there exists a positive integer $N$ such that $N f(z)$ has a $q$-series expansion with integer coefficients.

\end{enumerate}

\paragraph{Remarks.}
In the above list, the first assumption seems a priori arbitrary and unmotivated, but as we will see, it will be the only step in the derivation that requires some kind of ``guessing''. Note that the group $\Gamma$ contains $\Gamma_0(6)$ as an index-$2$ subgroup; we refer to $\Gamma_0(6)$ as its ``base'' group.

We write $\varepsilon = \chi(W_6)$, where $\chi$ is the character from Assumptions~3 and 5.
Since the Fricke involution satisfies $W_6^2 = I$ as elements of $\PSL(2,\R)$, we have $\varepsilon = \pm 1$. 

In Assumption 7, the constant $\frac16$ on the right-hand side of \eqref{eq:def-hofz} is included so as to maintain consistency between the functions we will be deriving and the functions from Beukers' original proof. If we were not bound by the desire to maintain this historical consistency, it would be perhaps more natural to omit this constant. This would have the effect of leading to a function $g(z)$ that differs from Beukers' function by a factor of $6$.

In Assumption~8, the reason that $C(u)$ as defined by \eqref{def:Cofu} exists and is unique is that $t(z)$, $f(z)$ and $h(z)$, being $1$-periodic, are functions of the variable $q$, combined with \eqref{eq:hauptmodul-6B-assumption}.

The assumptions are laid out as a carefully arranged row of Chekhov's rifles, each ready to fire at an appropriate moment; each is needed for the $\zeta(3)$ irrationality proof to work.

\subsection{The derivation}

\bigskip

\subsubsection{Hauptmodul normalization} 

Recall that the canonical Hauptmodul $T_{6B}$ associated with the Monster conjugacy class 6B, as given in Table~3 of the Conway-Norton paper \cite{conway-norton}, is
$$
T_{6B}(z) = 
\frac{\eta(2z)^{12}\,\eta(3z)^{12}}{\eta(z)^{12}\,\eta(6z)^{12}}
$$
and has $q$-series expansion
$$
T_{6B} = 
\frac{1}{q}+12+78 q+364 q^2+ \ldots.
$$
The general form of any hauptmodul for the same modular curve will be $\frac{a T_{6B}(z)+b}{c T_{6B}(z)+d}$. In our case, Assumption~2 above dictates that the general form for the hauptmodul $t(z)$ satisfying \eqref{eq:hauptmodul-6B-assumption} is
\begin{equation}
\label{eq:tofz-kappa}
t(z) = \frac{1}{T_{6B}(z) + \kappa}.
\end{equation}
This determines $t(z)$ up to a single unknown coefficient $\kappa$. We will sometimes denote $t = t_\kappa$ to emphasize the dependence of $t$ on $\kappa$. Note that
$$
t_\kappa = \frac{t_0}{1 + \kappa t_0},
$$
and that $t_0$ corresponds to Beukers' choice \eqref{eq:def-beukerstofz} of hauptmodul. It is easy to see that the $q$-series expansion of $t_0$ has integer coefficients, and consequently, in order for $t_\kappa$ to have integer coefficients, $\kappa$ must be an integer.

We could have added the choice $\kappa=0$ as a further unmotivated assumption, but to keep our derivation as general (and generalizable) as possible we will instead show later how the specific choice $\kappa=0$ is forced by the desire to get a working irrationality proof.

\subsubsection{Ansatz for $f(z)$ and $g(z)$}

The assumptions that $f(z)$ and $g(z)$ belong to the old Eisenstein subspaces imply that they must satisfy the ansatz
\begin{align}
\label{eq:def-fofz-unknownparams}
f(z) &= \alpha_1 E_2(z) + \alpha_2 E_2(2z) + \alpha_3 E_2(3z) + \alpha_4 E_2(6z),
\\
\label{eq:def-gofz-unknownparams}
g(z) &= \beta_1 E_4(z) + \beta_2 E_4(2z) + \beta_3 E_4(3z) + \beta_4 E_4(6z),
\end{align}
for some unknown coefficients $\alpha_1$, $\alpha_2$, $\alpha_3$, $\alpha_4$, $\beta_1$, $\beta_2$, $\beta_3$, $\beta_4$.
In the case of $f(z)$, the Eisenstein subspace assumption also implies that $\alpha_1$, $\alpha_2$, $\alpha_3$, $\alpha_4$ satisfy the relation
\begin{equation}
\label{eq:fofz-unknownparams-linrel}
\alpha_1 + \frac12 \alpha_2 + \frac13 \alpha_3 + \frac16\alpha_4 = 0 .
\end{equation}
This is because the Eisenstein subspace is spanned by the three functions $E_2(z)-2E_2(2z)$, $E_2(z)-3E_2(3z)$, $E_2(z)-6E_2(6z)$, which all lie in the linear subspace of functions that satisfy the same relation. 
Assumption 4 gives an additional linear relation
\begin{equation}
\label{eq:fofz-unknownparams-linrel2}
\alpha_1 + \alpha_2 + \alpha_3 + \alpha_4 = 1. 
\end{equation}

For the case of $g(z)$, the assumption that the constant term of the $q$-expansion of $g$ vanishes implies that
\begin{equation}
\label{eq:lincons-g-constvanishes}
\beta_1 + \beta_2 + \beta_3 + \beta_4 = 0.
\end{equation}

Next, we take into account the additional assumptions about modularity of $f(z)$ and $g(z)$ under the group $\Gamma$. Modularity under $\Gamma_0(6)$ is already implicit in \eqref{eq:def-fofz-unknownparams}, \eqref{eq:def-gofz-unknownparams}, \eqref{eq:fofz-unknownparams-linrel}, so the remaining added assumption is that $f(z)$ and $g(z)$ transform under the Fricke involution as
\begin{align}
\label{eq:fmodularity-fricke}
f(-1/6z) & = 6 \varepsilon z^2 f(z),
\\
\label{eq:gmodularity-fricke}
g(-1/6z) & = 36 \varepsilon z^4 g(z).
\end{align}
To see what this implies for the coefficients, making the substitution $z\mapsto -1/6z$ in \eqref{eq:def-fofz-unknownparams}, \eqref{eq:def-gofz-unknownparams} and using 
the standard transformation relations
$$
E_2(-1/z) = z^2 E_2(z)  - \frac{6iz}{\pi},
\qquad
E_4(-1/z) = z^4 E_4(z)
$$
for the Eisenstein series $E_2$ and $E_4$ \cite[pp.~4--5 and eq.~(1.5) on p.~19]{diamond-shurman} gives
\begin{align*}
f(-1/6z)
& = 
\alpha_1 E_2\Big(-1/6z\Big) + \alpha_2 E_2\Big(2(-1/6z)\Big) + \alpha_3 E_2\Big(3(-1/6z)\Big) + \alpha_4 E_2\Big(6(-1/6z)\Big)
\\ & = 
\alpha_1 E_2(-1/6z) + \alpha_2 E_2(-1/3z) + \alpha_3 E_2(-1/2z) + \alpha_4 E_2(-1/z)
\\ & =
\alpha_1 \left( (6z)^2 E_2(6z) - \frac{6i}{\pi} (6z) \right) + \alpha_2 \left( (3z)^2 E_2(3z) - \frac{6i}{\pi} (3z) \right)
\\ & \qquad\qquad  + \alpha_3 \left( (2z)^2 E_2(2z) - \frac{6i}{\pi} (2z) \right) 
 + \alpha_4 \left( z^2 E_2(z) - \frac{6i}{\pi} z \right)
\\ & = 
z^2 \Big( \alpha_4 E_2(z) + 4 \alpha_3 E_2(2z) + 9 \alpha_2 E_2(3z) + 36 \alpha_1 E_2(6z) \Big)
- \frac{6iz}{\pi} \Big( 6\alpha_1 + 3 \alpha_2 + 2 \alpha_3 + \alpha_4 \Big)
\\ & = 
6 z^2 \left( \frac16 \alpha_4 E_2(z) + \frac23 \alpha_3 E_2(2z) + \frac32 \alpha_2 E_2(3z) + 6 \alpha_1 E_2(6z)
\right)
\quad \textrm{(by \eqref{eq:fofz-unknownparams-linrel})},
\\
g(-1/6z)
& =
\beta_1 E_4\Big(-1/6z\Big) + \beta_2 E_4\Big(2(-1/6z)\Big) + \beta_3 E_4\Big(3(-1/6z)\Big) + \beta_4 E_4\Big(6(-1/6z)\Big)
\\ & =
\beta_1 E_4(-1/6z) + \beta_2 E_4(-1/3z) + \beta_3 E_4(-1/2z) + \beta_4 E_4(-1/z)
\\
& = 
\beta_1 (6z)^4 E_4(6z) + \beta_2 (3z)^4 E_4(3z) + \beta_3 (2z)^4 E_4(2z) + \beta_4 z^4 E_4(z)
\\ & = 36
z^4 \left( \frac{1}{36}\beta_4 E_4(z) + \frac49 \beta_3 E_4(2z) + \frac94 \beta_2 E_4(3z) + 36 \beta_1 E_4(6z)
\right).
\end{align*}
So we see that \eqref{eq:fmodularity-fricke} and \eqref{eq:gmodularity-fricke} will be satisfied if and only if the parameters $\alpha_1$, $\alpha_2$, $\alpha_3$, $\alpha_4$, $\beta_1$, $\beta_2$, $\beta_3$, $\beta_4$ satisfy the relations
\begin{align}
\label{eq:alpha1236-relations}
\alpha_4 = 6 \varepsilon \alpha_1,
\quad
\alpha_3 = \frac32 \varepsilon \alpha_2,
\\
\label{eq:beta1236-relations}
\beta_4 = 36 \varepsilon \beta_1,
\quad
\beta_3 = \frac94 \varepsilon \beta_2.
\end{align}

\subsubsection{The $L$-function associated to $g(z)$ and its analytic continuation}

Next, let $(\gamma_n)_{n=1}^\infty$ denote the coefficients in the $q$-series expansion
$$
g(z) = \sum_{n=1}^\infty \gamma_n q^n.
$$
By \eqref{eq:def-gofz-unknownparams}, the $\gamma_n$ are given explicitly by
\begin{equation} \label{eq:gamman-explicitly}
\gamma_n =
240 \times 
\begin{cases}
\beta_1 \sigma_3(n)  & \textrm{if }n \equiv 1, 5 \pmod{6},
\\
\beta_1 \sigma_3(n) + \beta_2 \sigma_3(n/2)  & \textrm{if }n \equiv 2, 4 \pmod{6},
\\
\beta_1 \sigma_3(n) + \beta_3 \sigma_3(n/3)  & \textrm{if }n \equiv 3 \pmod{6},
\\
\beta_1 \sigma_3(n) + \beta_2 \sigma_3(n/2) + \beta_3 \sigma_3(n/3) 
+ \beta_4 \sigma_3(n/6)  & \textrm{if }n \equiv 0 \pmod{6}.
\end{cases}
\end{equation}
Define the associated $L$-function by
\begin{equation}
\label{eq:def-Lofs}
L(s) = \sum_{n=1}^\infty \frac{\gamma_n}{n^s}.
\end{equation}
Since $\sigma_\alpha(n) = n^\alpha \sum_{d\,|\,n} d^{-\alpha} \le \zeta(\alpha) n^\alpha$ for $\alpha>1$, we have $\gamma_n = O(n^3)$.
Therefore $L(s)$ is well-defined and holomorphic in the half-plane $\re(s)>4$.

\begin{lem}[Explicit formula for the $L$-function associated to $g$]
\label{lem:Lofs-formula}
We have the relation
\begin{equation}
\label{eq:Lofs-zetas-relation}
L(s) = 
240 \left( \beta_1 + \frac{\beta_2}{2^s} + \frac{\beta_3}{3^s} + \frac{\beta_4}{6^s} \right) \zeta(s) \zeta(s-3)
\qquad (\re(s) > 4).
\end{equation}
\end{lem}

\begin{proof} 
Recall the standard result that
\begin{align*}
\zeta(s)\zeta(s-3) & = \left( \sum_{j=1}^\infty \frac{1}{j^s} \right)
\left( \sum_{k=1}^\infty \frac{k^3}{k^s} \right)
=
\sum_{m=1}^\infty \left(  \vphantom{1^{2^{3^{4^{5^{6^{7^{8^9}}}}}}}} \right.
\sum_{ \begin{array}{c} \scriptstyle j,k\ge 1 \\[-4pt] \scriptstyle jk=m \end{array}} k^3  
\left. \vphantom{1^{2^{3^{4^{5^{6^{7^{8^9}}}}}}}} \right) 
m^{-s} 
= 
\sum_{m=1}^\infty \frac{\sigma_3(m)}{m^s}.
\end{align*}
Making use of \eqref{eq:gamman-explicitly}, it follows that
\begin{align*}
\left( \beta_1 + \frac{\beta_2}{2^s} + \frac{\beta_3}{3^s} + \frac{\beta_4}{6^s} \right) \zeta(s) \zeta(s-3)
& =
\beta_1 \sum_{m=1}^\infty \frac{\sigma_3(m)}{m^s} 
+ \beta_2 \sum_{m=1}^\infty \frac{\sigma_3(m)}{(2m)^s} 
+ \beta_3 \sum_{m=1}^\infty \frac{\sigma_3(m)}{(3m)^s} 
+ \beta_4 \sum_{m=1}^\infty \frac{\sigma_3(m)}{(6m)^s} 
\\ & =
\frac{1}{240}
\sum_{n=1}^\infty \frac{\gamma_n}{n^s} = \frac{1}{240} L(s).
\qedhere
\end{align*}
\end{proof}

Assumption~6 requires $L(s)$ to have an analytic continuation to an open half-plane containing the points $s=1,2,3$. From~\eqref{eq:Lofs-zetas-relation} it is immediate that this happens if and only if the residue of $L(s)$ at $s=4$ is equal to $0$ (and moreover, when it happens, $L(s)$ is in fact entire). The residue evaluates to
$$
\operatorname{Res}_{s=4}\Big( L(s) \Big) = 240 \zeta(4) \left(
\beta_1 + \frac{\beta_2}{2^4} + \frac{\beta_3}{3^4} + \frac{\beta_4}{6^4} \right).
$$
Thus, the analytic continuation condition is equivalent to the linear equation
\begin{equation}
\label{eq:analcont-linrel}
\beta_1 + \frac{\beta_2}{2^4} + \frac{\beta_3}{3^4} + \frac{\beta_4}{6^4} = 0.
\end{equation}

\subsubsection{The period polynomial of $g$}

By differentiating \eqref{eq:widetilde-g-def} three times, we have
\begin{equation}
\label{eq:gofz-gtildeofz-rel}
\widetilde{g}'''(z) = (2\pi i)^3 g(z),
\end{equation}
Equivalently, $\widetilde{g}(z)$ is given in terms of the Fourier coefficients of $g(z)$ as
$$
\widetilde{g}(z) = \sum_{n=1}^\infty \frac{\gamma_n}{n^3} q^n.
$$

\begin{lem}[The period polynomial of $g$]
\label{lem:gtilde-periodpoly}
There exist coefficients $\delta_0$, $\delta_1$, $\delta_2$ such that
\begin{equation}
\label{eq:gtildeofz-sortofmodular}
\widetilde{g}(z) - 6 \varepsilon z^2 \widetilde{g}(-1/6z) = \delta_2 z^2 + \delta_1 z + \delta_0 \qquad (z\in \uhp).
\end{equation}
\end{lem}

\begin{proof}
Observe that
\begin{align*}
\frac{d}{dz} \left( z^2 \widetilde{g}(-1/6z) \right) &= 
2z \widetilde{g}(-1/6z) + \frac16 \widetilde{g}'(-1/6z),
\\
\frac{d^2}{dz^2} \left( z^2 \widetilde{g}(-1/6z) \right) &= 
2 \widetilde{g}(-1/6z) + \frac{1}{3z} \widetilde{g}'(-1/6z) + \frac{1}{36 z^2} \widetilde{g}''(-1/6z),
\\
\frac{d^3}{dz^3} \left( z^2 \widetilde{g}(-1/6z) \right) &= 
\frac{1}{216 z^4} \widetilde{g}'''(-1/6z).
\end{align*}
Therefore, by \eqref{eq:gmodularity-fricke} and \eqref{eq:gofz-gtildeofz-rel}, we have
$$
\frac{d^3}{dz^3} \left( \widetilde{g}(z) - 6 \varepsilon z^2 \widetilde{g}(-1/6z) \right)
=
\widetilde{g}'''(z)
-
\frac{ \varepsilon}{36 z^4} \widetilde{g}'''(-1/6z)
=
(2\pi i)^3 \Big( g(z)
- \frac{\varepsilon}{36 z^4} g(-1/6z) \Big)
= 0.
$$
In other words, $\widetilde{g}(z) - 6 \varepsilon z^2 \widetilde{g}(-1/6z)$ is a polynomial of degree $\le 2$, which was the claim to prove.
\end{proof}

\begin{lem}[Coefficients of the period polynomial]
\label{lem:delta012-values}
The coefficients $\delta_0, \delta_1, \delta_2$ are given by
\begin{align}
\label{eq:delta0-value}
\delta_0 & = 
-120\left( \beta_1 + \frac{\beta_2}{2^3} + \frac{\beta_3}{3^3} + \frac{\beta_4}{6^3} \right)
\zeta(3),
\\
\label{eq:delta1-value}
\delta_1 & =
- \frac{20 \pi^3 i}{3}
\left( \beta_1 + \frac{\beta_2}{2^2} + \frac{\beta_3}{3^2} + \frac{\beta_4}{6^2} \right),
\\
\label{eq:delta2-value}
\delta_2 & =
120 \left( \beta_1 + \frac{\beta_2}{2} + \frac{\beta_3}{3} + \frac{\beta_4}{6} \right) \zeta(3).
\end{align}
\end{lem}

\begin{proof}
Observe that
\begin{align*}
\delta_0 &= 
\lim_{z\to 0, \ z=iy,\  y>0} 
\Big( \delta_2 z^2 + \delta_1 z + \delta_0 \Big)
=
\lim_{z\to 0, \ z=iy,\  y>0} 
\Big( \widetilde{g}(z) - 6 \varepsilon z^2 \widetilde{g}(-1/6z) \Big)
\\ & =
\lim_{y\to 0+} 
\Big( \widetilde{g}(iy) + 6 \varepsilon y^2 \widetilde{g}(i/6y) \Big)
=
\lim_{y\to 0+} \left( \sum_{n=1}^\infty \frac{\gamma_n}{n^3} e^{-2\pi n y}
\right)
+
6 \varepsilon \lim_{y \to 0+} \left( y^2 \sum_{n=1}^\infty \frac{\gamma_n}{n^3} e^{-\pi n / 3y}
\right)
\\ & =
\lim_{y\to 0+} \left( \sum_{n=1}^\infty \frac{\gamma_n}{n^3} e^{-2\pi n y}
\right)
+
6 \varepsilon \lim_{u \to \infty} \left( \frac{1}{u^2} \sum_{n=1}^\infty \frac{\gamma_n}{n^3} e^{-\pi n u / 3}
\right)
=
\lim_{y\to 0+} \left( \sum_{n=1}^\infty \frac{\gamma_n}{n^3} e^{-2\pi n y}
\right).
\end{align*}
This last limit evaluation fits the framework of Lemma~\ref{lem:analytic-continuation}, since we imposed the constraint that $L(s)$ continues analytically to a half-plane $\re(s)>\sigma_0$ for some $\sigma_0<1$. Applying the lemma with $a_n = \gamma_n$, $F(s)= L(s)$, and $\sigma= 3$ (and noting that the hypothesis \eqref{eq:Fofs-verticalstrip-bound} is satisfied for this case, by \eqref{eq:Lofs-zetas-relation} and standard properties of $\zeta(s)$), we deduce that
\begin{align*}
\delta_0 &=  L(3)
=
\left[ 240
\left( \beta_1 + \frac{\beta_2}{2^s} + \frac{\beta_3}{3^s} + \frac{\beta_4}{6^s} \right) \zeta(s) \zeta(s-3) \right]_{\raisebox{5pt}{$\Big|$} s=3}
=
240 \left( \beta_1 + \frac{\beta_2}{2^3} + \frac{\beta_3}{3^3} + \frac{\beta_4}{6^3} \right) \zeta(0)\zeta(3) 
\\ & = -120 \left( \beta_1 + \frac{\beta_2}{2^3} + \frac{\beta_3}{3^3} + \frac{\beta_4}{6^3} \right) \zeta(3).
\end{align*}
The logic for calculating $\delta_1$ and $\delta_2$ is similar. We have
\begin{align*}
\delta_1 &= 
\lim_{z\to 0, \ z=iy,\  y>0} 
\Bigg[ \frac{d}{dz}
\Big( \delta_2 z^2 + \delta_1 z + \delta_0 \Big)
\Bigg]
=
\lim_{z\to 0, \ z=iy,\  y>0} 
\Bigg[ \frac{d}{dz}
\Big( \widetilde{g}(z) - 6 \varepsilon z^2 \widetilde{g}(-1/6z) \Big)
\Bigg]
\\
& =
\lim_{z\to 0, \ z=iy,\  y>0} 
\Bigg( 
\widetilde{g}'(z) -
12 \varepsilon z \widetilde{g}(-1/6z) - \varepsilon \widetilde{g}'(-1/6z)
\Bigg)
=
\lim_{y\to 0+} 
\left( 
\widetilde{g}'(iy) -
12 \varepsilon i y \widetilde{g}(i/6y) - \varepsilon \widetilde{g}'(i/6y) \right)
\\ & =
(2\pi i) \lim_{y\to 0+} \left( \sum_{n=1}^\infty \frac{\gamma_n}{n^2} e^{-2\pi n y}
\right)
-
12 \varepsilon i \lim_{y \to 0+} \left( y \sum_{n=1}^\infty \frac{\gamma_n}{n^3} e^{-\pi n / 3y}
\right)
-
2\pi i \varepsilon \lim_{y \to 0+} \left( \sum_{n=1}^\infty \frac{\gamma_n}{n^2} e^{-\pi n / 3y}
\right)
\\ & =
(2\pi i) \lim_{y\to 0+} \left( \sum_{n=1}^\infty \frac{\gamma_n}{n^2} e^{-2\pi n y}
\right) 
= 2\pi i L(2) \qquad \textrm{(by Lemma~\ref{lem:analytic-continuation} with $F(s)= L(s)$, $\sigma= 2$)}
\\ & =
480\pi i \left[
\left( \beta_1 + \frac{\beta_2}{2^s} + \frac{\beta_3}{3^s} + \frac{\beta_4}{6^s} \right) \zeta(s) \zeta(s-3) \right]_{\raisebox{5pt}{$\Big|$} s=2}
=
480\pi i
\left( \beta_1 + \frac{\beta_2}{2^2} + \frac{\beta_3}{3^2} + \frac{\beta_4}{6^2} \right) \zeta(2) \zeta(-1)
\\ & = 
- \frac{20 \pi^3 i}{3} 
\left( \beta_1 + \frac{\beta_2}{2^2} + \frac{\beta_3}{3^2} + \frac{\beta_4}{6^2} \right),
\\
\delta_2 & = \textrm{[... calculations similar to above ...]} 
= \frac12 (2\pi i)^2 L(1) \quad \textrm{(by Lemma~\ref{lem:analytic-continuation} with $F(s)= L(s)$, $\sigma= 1$)}
\\ & = - 480 \pi^2 
\left( \beta_1 + \frac{\beta_2}{2} + \frac{\beta_3}{3} + \frac{\beta_4}{6} \right)
\zeta'(-2)
= 120 
\left( \beta_1 + \frac{\beta_2}{2} + \frac{\beta_3}{3} + \frac{\beta_4}{6} \right)
\zeta(3).
\end{align*}
In the last step, we used the identity $- 4 \pi^2 \zeta'(-2) = \zeta(3)$, a standard consequence of the functional equation of the Riemann zeta function.
\end{proof}

\paragraph{Remark.}
Lemma~\ref{lem:gtilde-periodpoly} is a special case of a standard construction in
Eichler--Shimura theory. If $g \in M_k(\Gamma,\chi)$ and $\widetilde{g}$ is an Eichler
integral of $g$, that is, a $(k-1)$-fold antiderivative, then for each $\gamma \in \Gamma$
the function $\widetilde{g} - \chi(\gamma)^{-1}\, \widetilde{g}\big|_{2-k}\gamma$ is a
polynomial of degree at most $k-2$, called the \firstmention{period polynomial} of $g$
at $\gamma$. This is a consequence of \firstmention{Bol's identity} \cite{bol}, which asserts that
$\frac{d^{k-1}}{dz^{k-1}}\big( F\big|_{2-k}\gamma\big) =
\big(\frac{d^{k-1}F}{dz^{k-1}}\big)\big|_{k}\gamma$, and which reduces the claim to the
modularity of $g$ itself. In our setting $k=4$ and $\gamma = W_6$; since
$\big(\widetilde{g}\big|_{-2}W_6\big)(z) = 6z^2 \widetilde{g}(-1/6z)$ and
$\chi(W_6)^{-1} = \varepsilon$, the polynomial in question is precisely the left-hand
side of \eqref{eq:gtildeofz-sortofmodular}. The calculation in the proof of Lemma~\ref{lem:delta012-values}, which
evaluates $\delta_0$, $\delta_1$, $\delta_2$ in terms of the critical values $L(3)$,
$L(2)$, $L(1)$, is similarly an instance of the classical relation between periods and
critical $L$-values. (Note that that relation is usually stated for cusp forms; for Eisenstein
series such as our $g(z)$, it is the mechanism underlying Ramanujan's formula for
$\zeta(2n+1)$, as discussed in \cite{berndt-straub}, and the appearance of $\zeta(3)$ in
\eqref{eq:delta0-value} and \eqref{eq:delta2-value} is the case $k=4$ of that
phenomenon.) 
See \cite{kohnen-zagier}, \cite[Sec.~5]{zagier123} for further details.
We include the proofs of the two lemmas above because they offer some instructive lessons that are not completely apparent from the existing discussions in the literature: in the case of Lemma~\ref{lem:gtilde-periodpoly}, it is useful to see that its proof involves nothing more than an elementary algebraic calculation. In the case of Lemma~\ref{lem:delta012-values}, we are not aware of previous attempts to prove it using the Abelian summation methods of Lemma~\ref{lem:analytic-continuation}, and believe that this approach deserves to be better known.

\bigskip

\subsubsection{The modular-like transformation law}
The values $\delta_0$, $\delta_1$, $\delta_2$ can now be identified explicitly from the assumption~\eqref{eq:h-modularrel}.

\begin{lem}[Constraints on the period polynomial coefficients following from the modular-like transformation law]
\label{lem:delta-values-from-transformation-law}
The unique values $\delta_0$, $\delta_1$, $\delta_2$ for which \eqref{eq:h-modularrel} is satisfied are
\begin{align}
\label{eq:delta0-value-new}
\delta_0 &= \frac{\zeta(3)}{6},
\\
\label{eq:delta1-value-new}
\delta_1 & = 0,
\\
\label{eq:delta2-value-new}
\delta_2 & = -\varepsilon \zeta(3).
\end{align}
\end{lem}

\begin{proof}
Recall that $\varepsilon = \chi(W_6)$.
By \eqref{eq:def-hofz} and \eqref{eq:gtildeofz-sortofmodular},
\begin{align*}
h(z) - 6 \varepsilon z^2 h(-1/6z) & =
\widetilde{g}(z) - 6 \varepsilon z^2 \widetilde{g}(-1/6z)
- \frac16 \zeta(3) + 6 \varepsilon z^2 \cdot \frac16 \zeta(3)
\\ & =
\left(\delta_2 + \varepsilon \zeta(3)\right) z^2 + \delta_1 z
+ \left(\delta_0 - \frac16 \zeta(3) \right).
\end{align*}
Assumption \eqref{eq:h-modularrel} is the requirement that this quadratic polynomial in $z$ vanishes identically. This is trivially
equivalent to \eqref{eq:delta0-value-new}--\eqref{eq:delta2-value-new}.
\end{proof}

Comparing the relations \eqref{eq:delta0-value}--\eqref{eq:delta2-value} to \eqref{eq:delta0-value-new}--\eqref{eq:delta2-value-new}, we obtain three additional linear relations on the coefficients $\beta_1$, $\beta_2$, $\beta_3$, $\beta_4$, namely
\begin{align}
\label{eq:psi1236-newlinrel1}
\beta_1 + \frac{\beta_2}{2} + \frac{\beta_3}{3} + \frac{\beta_4}{6} & =
-\frac{\varepsilon}{120},
\\
\label{eq:psi1236-newlinrel2}
\beta_1 + \frac{\beta_2}{2^2} + \frac{\beta_3}{3^2} + \frac{\beta_4}{6^2} & = 0,
\\
\label{eq:psi1236-newlinrel3}
\beta_1 + \frac{\beta_2}{2^3} + \frac{\beta_3}{3^3} + \frac{\beta_4}{6^3} & = -\frac{1}{720}.
\end{align}

\subsubsection{Determination of $g(z)$ and $\chi$}
We now have enough information to determine $g(z)$ uniquely, which in the process will also identify the value of $\varepsilon$ --- or, equivalently, identify the character $\chi$ from Assumptions~3 and 5.

There are two cases to consider, $\varepsilon = -1$ and $\varepsilon = 1$. In the first case,
the linear equations \eqref{eq:lincons-g-constvanishes}, \eqref{eq:beta1236-relations},\eqref{eq:analcont-linrel}, \eqref{eq:psi1236-newlinrel1}, \eqref{eq:psi1236-newlinrel2}, \eqref{eq:psi1236-newlinrel3} for the coefficients $\beta_1$, $\beta_2$, $\beta_3$, $\beta_4$ have the unique solution
$$
(\beta_1, \beta_2, \beta_3, \beta_4) = \frac{1}{240} \Big( 1, -28, 63, -36 \Big).
$$
In the case $\varepsilon = +1$, using \eqref{eq:beta1236-relations} to eliminate $\beta_3$ and $\beta_4$ turns \eqref{eq:lincons-g-constvanishes} and \eqref{eq:psi1236-newlinrel2} into the two equations
$$
148 \beta_1 + 13 \beta_2 = 0,
\qquad
4 \beta_1 + \beta_2 = 0,
$$
whose only common solution is $\beta_1 = \beta_2 = 0$. This forces $\beta_3=\beta_4=0$, so all four coefficients vanish, in contradiction with \eqref{eq:psi1236-newlinrel1}. Thus this case cannot occur.
To conclude, we have determined that 
$$\varepsilon = -1$$
and that $g(z)$ is given by
\begin{equation}
\label{eq:beukers-gofz-derivedformula}
g(z) = \frac{1}{240} \Big( E_4(z) - 28 E_4(2z) + 63 E_4(3z) -36 E_4(6z) \Big).
\end{equation}

\subsubsection{A one-parameter family of candidate solutions for $f(z)$} 
The assumptions made so far constrain the coefficients $\alpha_1$, $\alpha_2$, $\alpha_3$, $\alpha_4$ in the definition of $f(z)$ through the linear relations \eqref{eq:fofz-unknownparams-linrel}, \eqref{eq:fofz-unknownparams-linrel2} and \eqref{eq:alpha1236-relations}, while the parameter $\kappa$ of \eqref{eq:tofz-kappa} remains undetermined. 
The linear relations have as their space of solutions a one-parameter family:
\begin{equation}
\label{eq:alpha-family-epsminus}
(\alpha_1, \alpha_2, \alpha_3, \alpha_4) =
\big( \alpha_1,\ -2-10\alpha_1,\ 3+15\alpha_1,\ -6\alpha_1 \big)
\in (0,-2,3,0) + \C\cdot(1,-10,15,-6).
\end{equation}

\subsubsection{Geometry of the modular curve $X_\Gamma$}

\label{sec:geometry-Xgamma}

We now turn our attention to the geometry of the modular curve
$X_\Gamma = \uhp^*/\Gamma$, which ends up having a crucial role in explaining why Beukers' proof technique works for a particular value of $\kappa$ (the value $\kappa=0$), and failing for other values.

By a \firstmention{special point} of $X_\Gamma$ we mean a cusp or an elliptic point.
These are precisely the points at which the hauptmodul $t_\kappa$ fails to be locally injective, and studying them will help us understand when Assumption~8 can be satisfied.

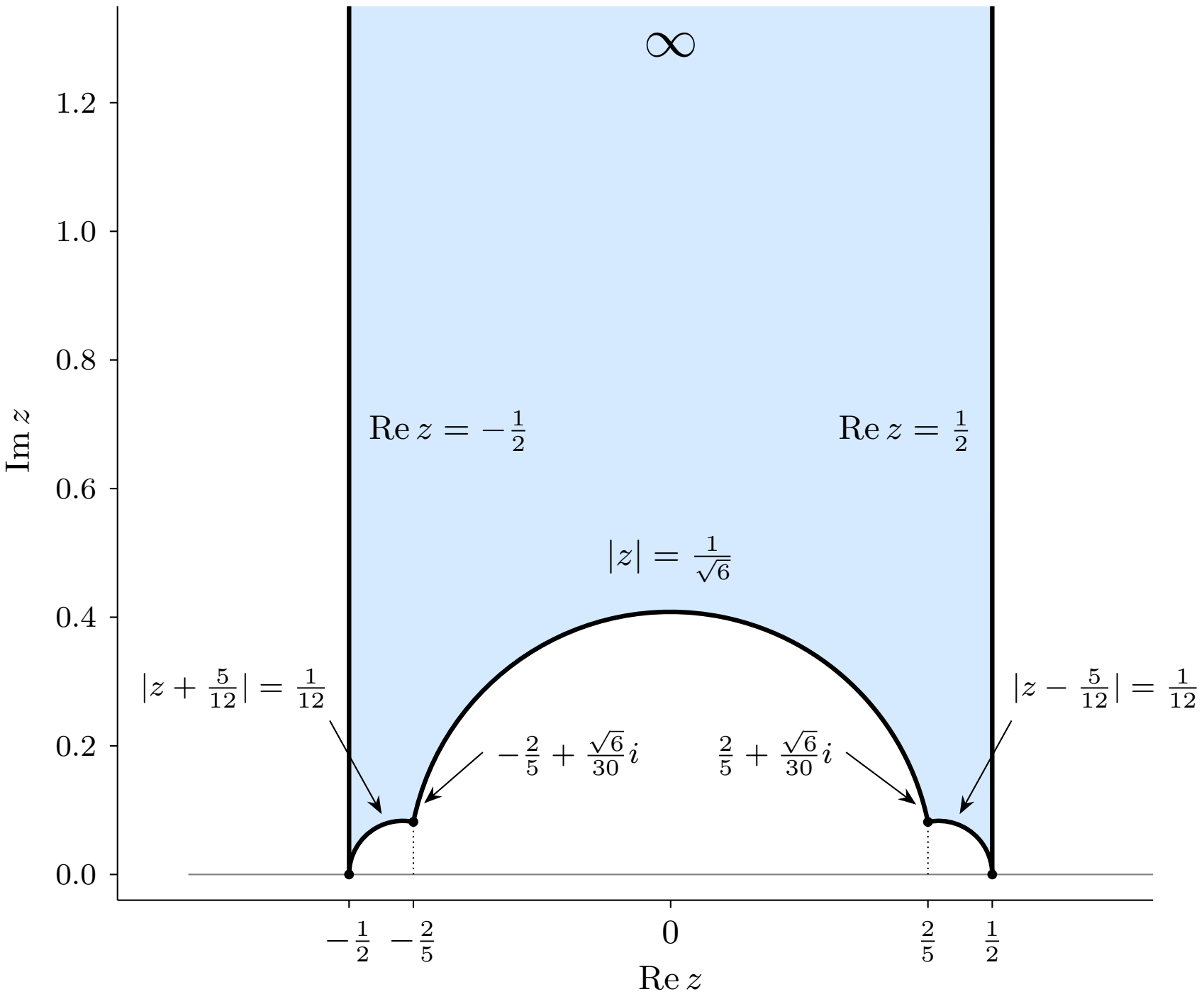
\begin{figure}
\begin{center}
\input{fundamental_domain_6B}
\end{center}
\caption{The fundamental domain $D_{\textnormal{6B}}$ for $\Gamma = \Gamma_0(6|1)+6$.}
\label{fig:6b-funddomain}
\end{figure}

\begin{lem}[Fundamental domain for $\Gamma$]
\label{lem:6b-funddomain}
Define a region
$$
D_{\textnormal{6B}} = \Big\{ z\in\uhp
\,:\,
|\re(z)|\le \frac12, \ 
|z| > \frac{1}{\sqrt{6}}, \ 
\left| z - \frac{5}{12} \right| > \frac{1}{12}, \ 
\left| z + \frac{5}{12} \right| > \frac{1}{12}, \ 
\Big\},
$$
as shown in Fig.~\ref{fig:6b-funddomain}.
Then $D_{\textnormal{6B}}$ is a fundamental domain for $\Gamma$. Its sides are paired as follows: the two
vertical sides by $z \mapsto z+1$; the two small arcs by
$z \mapsto \frac{5z+2}{12z+5}$; and the large arc is folded onto itself, its two
halves being interchanged by $W_6 : z \mapsto -1/6z$.
\end{lem}

\begin{proof}
See \cite[group $1B^0_6$ in electronic Appendix~3]{cummins-fd}, where the same domain appears with its left half translated by~$1$; a fundamental domain of this shape also appears in
\cite{beukers-asterisque}.
For the claim about the side pairings, write
$$
c_\pm = \pm \frac{2}{5} + \frac{\sqrt 6}{30} i
$$
for the two points at which the large arc meets the small arcs. The matrix
$\begin{pmatrix} 5 & 2 \\ 12 & 5\end{pmatrix}$ lies in $\Gamma_0(6)$ and maps
$-\frac12 \mapsto \frac12$ and $c_- \mapsto c_+$, so it carries the left small arc
onto the right one; and $W_6$ fixes $\frac{i}{\sqrt 6}$, the apex of the large arc,
and interchanges $c_-$ and $c_+$, so it folds the large arc onto itself.
\end{proof}

\begin{lem}[Special points of $X_\Gamma$]
\label{lem:6b-special-points}
The special points of $X_\Gamma$ consist of exactly the following: 
(i) two cusps: $[\infty]$ and $[1/2] = [-1/2]$
(where $[w]=\Gamma\cdot w$ is the $\Gamma$-equivalence class of a point $w \in \uhp^*$); and (ii) two elliptic points $[e_-]$ and $[e_+]$ of order $2$, where
$$
e_- = \frac{i}{\sqrt 6},
\qquad
e_+ = \frac{2}{5} + \frac{\sqrt 6}{30} i .
$$
\end{lem}

\begin{proof}
All four of the special points can be read off from Fig.~\ref{fig:6b-funddomain} together with the side
pairings of Lemma~\ref{lem:6b-funddomain}. The boundary of $D_{\textnormal{6B}}$
meets $\partial \uhp$ at the three points $\infty$, $-\frac12$ and $\frac12$, with the
latter two being identified by $z \mapsto z+1$; this gives the two cusps
$\infty$ and $\tfrac12$.

The remaining vertices of $D_{\textnormal{6B}}$ are the midpoint $e_- = i/\sqrt 6$ of
the large arc and the two corners $c_\pm$. The large arc is folded onto itself by
$W_6$, which fixes $e_i$; that point is therefore elliptic (of order $2$
because $W_6$ is an involution). As for the corners, they are identified with each
other, and at each of them the boundary of $D_{\textnormal{6B}}$ turns through a
right angle, because the circles $|z| = \frac{1}{\sqrt 6}$ and
$|z - \frac{5}{12}| = \frac{1}{12}$ are orthogonal: the distance between their
centers satisfies
$$
\left( \frac{5}{12} \right)^2 = \frac{25}{144}
= \frac16 + \frac{1}{144} .
$$
The two angles at $c_-$ and $c_+$ therefore add up to
$\frac\pi2 + \frac\pi2 = \pi$, so their common image in $X_\Gamma$ is again
an elliptic point of order $2$. Every other point of $D_{\textnormal{6B}}$ is an
interior point of the domain or an interior point of one of its sides, and the side
pairings account for all identifications among such points, so no further special
points arise.
\end{proof}

We now record the values taken by the hauptmodul at the four special points. Define
$$
\mu_- = (\sqrt{2}-1)^4 = 0.0294\ldots,
\qquad
\mu_+ = (\sqrt{2}+1)^4 = 33.97056\ldots,
$$
the two roots of the quadratic equation $t^2 - 34t + 1 = 0$; note in
particular that $\mu_- \mu_+ = 1$.

\begin{lem}[Special values of the hauptmodul]
\label{lem:6b-hauptmodul-specialvals}
The hauptmodul $t_0 = 1/T_{6B}$ takes the values
$$
t_0(\infty) = 0,
\qquad
t_0(\tfrac12) = \infty,
\qquad
t_0(e_-) = \mu_-,
\qquad
t_0(e_+) = \mu_+ ,
$$
and consequently the hauptmodul $t_\kappa$ of \eqref{eq:tofz-kappa}
takes the values
\begin{equation}
\label{eq:6b-hauptmodul-specialvals}
t_\kappa(\infty) = 0,
\qquad
t_\kappa(\tfrac12) = \frac{1}{\kappa},
\qquad
t_\kappa(e_\mp) = \frac{\mu_\mp}{1 + \kappa \mu_\mp},
\end{equation}
with the usual convention that $1/0 = \infty$.
\end{lem}

\begin{proof}
The second display follows from the first together with the relation
$t_\kappa = t_0/(1+\kappa t_0)$ recorded after \eqref{eq:tofz-kappa}.

For the first display, the expansion $t_0 = q + O(q^2)$ shows that $t_0$
vanishes at the cusp $\infty$, and a standard computation of the orders of
vanishing of the eta quotient $T_{6B}$ at the cusps of $\Gamma_0(6)$ \cite[p.~18, Thm.~1.65]{ono-web} shows
that $T_{6B}$ vanishes at the cusps $\frac12$ and $\frac13$; hence
$t_0 = 1/T_{6B}$ has a pole at $\tfrac12$. Since $t_0$ is a
hauptmodul it is an isomorphism $X_\Gamma \to \mathbb{P}^1$, so it has exactly one
zero and one pole, and both have now been located.

The points $e_\pm$ are CM points of discriminant $-24$, so the values $t_0(e_\pm)$
are singular moduli of $t_0$: they are algebraic integers forming a single orbit
under the Galois action, of size $h(-24) = 2$. \cite{chen-yui} They are
therefore the two roots of a monic quadratic polynomial with integer coefficients,
which a numerical evaluation of $t_0(e_\pm)$ identifies as $t^2 - 34t + 1$. Since
$t_0(e_-) = 0.0294372\ldots < 1$, we get $t_0(e_-) = \mu_-$ and
$t_0(e_+) = \mu_+$.
\end{proof}

\subsubsection{Analytic continuation of $C(u)$}

\label{sec:anaytic-cont-Cofu}

We now address the analytic continuation of the function $C(u)$ defined by \eqref{def:Cofu}, which will lead us to an understanding of when Assumption~8 is satisfied. For the present discussion we relabel $C(u)$ as $C_\kappa(u)$ to highlight its dependence on the still-undetermined parameter $\kappa$. First, let us consider why the definition \eqref{def:Cofu} near $u=0$ is even a valid one. Define a function $\Phi(z)$ by
\begin{equation}
\label{eq:def-Phiofz}
\Phi(z) = f(z) h(z) = f(z) \left( \widetilde{g}(z) - \frac16 \zeta(3) \right),
\qquad (z\in \uhp).
\end{equation}
With this notation, \eqref{def:Cofu} can be rewritten as the statement that
\begin{equation}
\label{eq:Coft-intermsof-Phi}
C_\kappa(u) = \Phi(Z_\kappa(u)),
\end{equation}
where $Z_\kappa(u)$ denotes a holomorphic local inverse of $t_\kappa$. An added minor complication is that this local inverse is actually undefined at $u=0$ (because of the infinite branching associated with the many-to-one mapping $z\mapsto q=e^{2\pi i z}$ near $z=i\infty$). So in order to make sense of \eqref{eq:Coft-intermsof-Phi} we should really interpret $Z_\kappa(u)$ as taking values in $\uhp/\Z \cup \{ i\infty \}$, or equivalently, think of it as being defined in terms of its associated $q$-coordinate. That is, we let $Q_\kappa(u)$ denote the holomorphic local inverse to $t_\kappa$ when regarded as a function of $q=e^{2\pi i z}$ with the property that $Q_\kappa(0)=0$, which exists by~\eqref{eq:hauptmodul-6B-assumption}. Then let $Z_\kappa(u)$ be defined as $\frac{1}{2\pi i} \log Q_\kappa(u)$, where $\log$ is regarded as a multivalued function defined up to additive integer multiples of $2\pi i$. For $u=0$ we interpret this in the usual way as $Z_\kappa(u) = i \infty$.

With this interpretation of $Z_\kappa(u)$, since $\Phi(z)$ is $1$-periodic, it is easy to see that \eqref{eq:Coft-intermsof-Phi} makes sense and defines $C_\kappa(u)$ as a proper holomorphic function in a neighborhood of $u=0$. Our goal is now to continue $C_\kappa(u)$ analytically to a larger region.

Fix a base point $u_0 = t_\kappa(z_0)$, where $z_0 = iy_0$ for some large real value of $y_0$, such that $0<u_0<\mu_-$ and such that $u_0$ is close enough to $0$ that $C(u)$ is holomorphic there. Let $U$ be a fixed neighborhood of $u_0$ that does not contain $0$. Then a holomorphic local inverse $Z_\kappa(u)$ is well-defined (as a regular single-valued function taking values in $\uhp$), and can be made unique by requiring further that $Z_\kappa(u_0) = z_0$. With such a definition, \eqref{eq:Coft-intermsof-Phi} can now be interpreted as a regular equality that holds for all $u\in U$.

For $\gamma\in \Gamma$ denote
\begin{equation}
\label{eq:def-period-polynomial}
r_\gamma(z) = h(z) - \chi(\gamma) \, (h \big|_{-2} \gamma )(z).
\end{equation}

\begin{lem}
\label{lem:Phi-monodromy-transformation}
For any $\gamma \in \Gamma$, we have
\begin{equation}
\label{eq:Phi-transformation}
\Phi(\gamma z) = \Phi(z) - r_\gamma(z) f(z)
\qquad (z \in \uhp).
\end{equation}
\end{lem}

\begin{proof}
Observe that $f\big|_2\gamma = \chi(\gamma) f$
by Assumption~3, and that
$h\big|_{-2}\gamma = \chi(\gamma)\big( h - r_\gamma\big)$ (since $\chi(\gamma)^2 = 1$). Therefore
\begin{align*}
\Phi(\gamma z) &=
f(\gamma z) h(\gamma z)
= \big( f\big|_2 \gamma\big)(z) \big( h \big|_{-2}\gamma \big)(z)
= 
\big( \chi(\gamma) f(z) \big)
\Big( \chi(\gamma)\big( h(z) - r_\gamma(z)\big) \big)
\\ &= 
f(z) \big( h(z) - r_\gamma(z)\big) 
=
\Phi(z) - r_\gamma(z) f(z) ,
\end{align*}
proving \eqref{eq:Phi-transformation}.
\end{proof}

\begin{lem}
\label{lem:rS-rW6}
For the translation map $S(z) = z+1$ and the Fricke involution $\gamma = W_6$, we have
\begin{equation}
\label{eq:rS-rW6}
r_{S} \equiv 0, \qquad r_{W_6}(z) \equiv 0.
\end{equation}
\end{lem}

\begin{proof}
\begin{align*}
r_S(z) = h(z) - \chi(S) (h \big|_{-2} S )(z)
= h(z) - h(z+1) \equiv 0,
\\
r_{W_6}(z) = h(z) - \chi(W_6) (h \big|_{-2} W_6 )(z)
=
h(z) - 6 \chi(W_6) z^2 h(-1/6z),
\end{align*}
so the claim $r_{W_6} \equiv 0$ is equivalent to \eqref{eq:h-modularrel}.
\end{proof}

Denote $V(z) = \frac{12z-5}{30z-12}$. The map $V$ is the unique involution in $\Gamma$ other than the identity element that fixes $e_+$.

\begin{lem}
\label{lem:rV-notzero}
We have $r_V \not\equiv 0$.
\end{lem}

\begin{proof}
First, note that directly from the definition \eqref{eq:def-period-polynomial}, for any $\gamma_1,\gamma_2\in\Gamma$ we have
$$
\chi(\gamma_1\gamma_2)\, h\big|_{-2}\gamma_1\gamma_2
=
\chi(\gamma_2) \Big( \chi(\gamma_1) h\big|_{-2}\gamma_1 \Big)\Big|_{-2}\gamma_2
=
\chi(\gamma_2) \big( h - r_{\gamma_1} \big)\big|_{-2}\gamma_2
=
h - r_{\gamma_2} - \chi(\gamma_2)\, r_{\gamma_1}\big|_{-2}\gamma_2,
$$
that is, the functions $r_\gamma$ satisfy the cocycle relation
\begin{equation}
\label{eq:r-cocycle}
r_{\gamma_1\gamma_2} = r_{\gamma_2} + \chi(\gamma_2)\, r_{\gamma_1}\big|_{-2}\gamma_2 .
\end{equation}
Now let
$$
P = \begin{pmatrix} -5 & 3 \\ -12 & 7 \end{pmatrix} \in \Gamma_0(6),
$$
a parabolic element fixing the cusp $\frac12$. A direct matrix multiplication shows that $S W_6 V = P^{-1}$ in $\PSL(2,\R)$. By \eqref{eq:r-cocycle} and Lemma~\ref{lem:rS-rW6}, $r_{SW_6} = r_{W_6} + \chi(W_6)\, r_S\big|_{-2}W_6 = 0$, and therefore
$$
r_{P^{-1}} = r_{SW_6V} = r_V + \chi(V)\, r_{SW_6}\big|_{-2}V = r_V.
$$
Moreover, $\chi$ is trivial on $\Gamma_0(6)$ (since $f\in E_2^{\textnormal{(old)}}(\Gamma_0(6))$ is invariant under the weight-$2$ action of $\Gamma_0(6)$), so applying \eqref{eq:r-cocycle} to $I = PP^{-1}$ gives $0 = r_{P^{-1}} + r_P\big|_{-2}P^{-1}$. It follows that $r_V \not\equiv 0$ if and only if $r_P \not\equiv 0$.

To show that $r_P \not\equiv 0$, let $\sigma = \begin{pmatrix} 1 & 0 \\ 2 & 1 \end{pmatrix}$, so that $\sigma(\infty) = \frac12$ and $P = \sigma \tau \sigma^{-1}$, where $\tau = \begin{pmatrix} 1 & 3 \\ 0 & 1 \end{pmatrix}$ is the translation $w\mapsto w+3$. Denote $H = h\big|_{-2}\sigma$ and $G = g\big|_4 \sigma$. Since $\chi(P)=1$,
\begin{equation}
\label{eq:rP-sigma}
\big(r_P\big|_{-2}\sigma\big)(w) = H(w) - \big(h\big|_{-2}P\sigma\big)(w)
= H(w) - \big(H\big|_{-2}\tau\big)(w)
= H(w) - H(w+3).
\end{equation}
By Bol's identity (see the Remark following Lemma~\ref{lem:delta012-values}) and \eqref{eq:gofz-gtildeofz-rel}, we have $H''' = (2\pi i)^3 G$. The function $G$ satisfies $G(w+3) = (g|_4 P\sigma)(w) = G(w)$, and is bounded as $\im(w)\to\infty$ since $g$ is holomorphic at the cusps; hence it has an expansion
$$
G(w) = c + \sum_{n=1}^\infty c_n e^{2\pi i n w/3}.
$$
Integrating three times, it follows that
$$
H(w) = \frac{(2\pi i)^3 c}{6} w^3 + \sum_{n=1}^\infty \frac{27\, c_n}{n^3} e^{2\pi i n w/3} + p(w)
$$
for some polynomial $p(w)$ of degree at most $2$. Substituting this into \eqref{eq:rP-sigma}, the $3$-periodic sum cancels, and $p(w)-p(w+3)$ has degree at most $1$, so
$$
\big(r_P\big|_{-2}\sigma\big)(w) = -\frac{3}{2}(2\pi i)^3 c\, w^2 + (\textrm{terms of degree} \le 1) = 12\pi^3 i\, c\, w^2 + (\textrm{terms of degree} \le 1).
$$
Thus it suffices to show that $c \neq 0$, that is, that $g$ has a nonvanishing constant term at the cusp $\frac12$.

To compute $c$, write $\delta_d = \begin{pmatrix} d & 0 \\ 0 & 1 \end{pmatrix}$, so that $E_4(dz) = d^{-2} \big(E_4\big|_4 \delta_d\big)(z)$. Decomposing each matrix $\delta_d\sigma$ as a product of an element of $\SL(2,\Z)$ (under which $E_4$ is invariant) and an upper-triangular matrix,
\begin{align*}
\delta_1\sigma &= \sigma \cdot \begin{pmatrix} 1 & 0 \\ 0 & 1 \end{pmatrix}, &
\delta_2\sigma &= \begin{pmatrix} 1 & 0 \\ 1 & 1 \end{pmatrix} \begin{pmatrix} 2 & 0 \\ 0 & 1 \end{pmatrix}, \\
\delta_3\sigma &= \begin{pmatrix} 3 & 1 \\ 2 & 1 \end{pmatrix} \begin{pmatrix} 1 & -1 \\ 0 & 3 \end{pmatrix}, &
\delta_6\sigma &= \begin{pmatrix} 3 & -1 \\ 1 & 0 \end{pmatrix} \begin{pmatrix} 2 & 1 \\ 0 & 3 \end{pmatrix},
\end{align*}
we find that
$$
E_4(z)\big|_4\sigma = E_4(w), \quad
E_4(2z)\big|_4\sigma = E_4(2w), \quad
E_4(3z)\big|_4\sigma = \tfrac{1}{81} E_4\big(\tfrac{w-1}{3}\big), \quad
E_4(6z)\big|_4\sigma = \tfrac{1}{81} E_4\big(\tfrac{2w+1}{3}\big),
$$
whose constant terms are $1$, $1$, $\frac{1}{81}$, $\frac{1}{81}$, respectively. Therefore, by \eqref{eq:beukers-gofz-derivedformula},
$$
c = \frac{1}{240}\left( 1 - 28 + \frac{63}{81} - \frac{36}{81} \right)
= \frac{1}{240}\left( -27 + \frac13 \right)
= -\frac19 \neq 0,
$$
which completes the proof.
\end{proof}

Denote 
$$
\Sigma_\kappa = \left\{ 0, \frac{1}{\kappa},\ \frac{\mu_-}{1+\kappa\mu_-},\
\frac{\mu_+}{1+\kappa\mu_+} \right\} \subset \mathbb{P}^1 ,
$$
with the convention $1/0 = \infty$.

\begin{lem}[Monodromy]
\label{lem:new-monodromy}

\begin{enumerate}

\item[(i)]
For any path $\pi \subset \C \setminus \Sigma_\kappa$ connecting $u_0$ to an endpoint $u_1$, $Z_\kappa$ can be analytically continued along $\pi$.

\item[(ii)]
If the path $\pi$ in (i) is a loop, then there exists a unique $\gamma = \gamma_\pi \in \Gamma$ for which 
the analytic continuation $\widetilde{Z}_\kappa$ is given by
\begin{equation}
\label{eq:analytic-cont-Zkappa}
\widetilde{Z}_\kappa(u) = \gamma(Z_\kappa(u)) \qquad (u \in U).
\end{equation}

\end{enumerate}
\end{lem}

\begin{proof}
(i) Let $H' = \uhp \setminus \Big( (\Gamma \cdot e_-) \cup (\Gamma \cdot e_+) \Big)$. Since $[e_-]$ and $[e_+]$ are the elliptic points of $X_\Gamma$, $\Gamma$ acts freely on $H'$, so it is a standard fact \cite[Prop.~1.7]{shimura}
that the quotient map $H' \to H'/\Gamma$ is an unbranched covering. Therefore the restriction ${t_\kappa}_{|H'}$ of $t_\kappa$ to $H'$, 
being the composition of that quotient map with a biholomorphism,
is a covering map of $H'$ onto $\mathbb{P}^1\setminus \Sigma_\kappa$. This map has $Z_\kappa$ as a local section. The claimed analytic continuation $\widetilde{Z}_\kappa$ of $Z_\kappa$ along $\pi$ is now obtained by the standard construction: lift $\pi$ to a path $\widetilde{\pi}$ such that $\pi \equiv t_\kappa \circ \widetilde{\pi}$ that has $z_0$ as its starting point; then define $\widetilde{Z}_\kappa$ by gluing together the holomorphic local inverses $({t_\kappa}_{|V_\alpha})^{-1}$ for each point $s=\pi(\alpha)$ along $\pi$ (as $\alpha$ ranges over the interval $[a,b]$ where $\pi$ is parametrized), specified by the requirement that $({t_\kappa}_{|V_\alpha})^{-1}(s) = \widetilde{\pi}(\alpha)$. Here, $V_\alpha$ denotes a neighborhood of $\widetilde{\pi}(\alpha)$ where the local inverse $({t_\kappa}_{|V_\alpha})^{-1}$ exists.

(ii) 
The identity $t_\kappa(Z_\kappa(u)) = u$ holds for $u\in U$, so by analytic continuation we also have $t_\kappa(\widetilde{Z}_\kappa(u)) = u = t_\kappa(Z_\kappa(u))$ for $u \in U$. By the freeness of the action of $\Gamma$ on $H'$ and the fact that $t_\kappa$ is a hauptmodul, for any $z_1,z_2\in H'$ we have that $t_\kappa(z_1)=t_\kappa(z_2)$ if and only if there exists a unique $\gamma\in\Gamma$ such that $z_2=\gamma(z_1)$. Applying this to $z_1=Z_\kappa(u_0)$ and $z_2=\widetilde{Z}_\kappa(u_0)$ shows that there exists a unique $\gamma \in \Gamma$ such that $\widetilde{Z}_\kappa(u_0) = \gamma(Z_\kappa(u_0))$. Now, for $u\in U$, the maps $u \mapsto \widetilde{Z}_\kappa(u)$ and $z\mapsto \gamma(Z_\kappa(u))$ are both local inverses of $t_\kappa$ near $u_0$, and both send $u_0$ to $\gamma(z_0)$; so the two maps must agree on the neighborhood $U$, as claimed.
\end{proof}

\begin{lem}[Analytic continuation of $C_\kappa(u)$ along loops]
\label{lem:anaytic-cont-Cofu}
For any loop $\pi \subset \C \setminus \Sigma_\kappa$ starting and ending at $u_0$, $C_\kappa$ can be analytically continued along $\pi$, with its analytic continuation 
$\widetilde{C}_\kappa$ being given by
$$
u \mapsto C_\kappa(u) - r_{\gamma_\pi}\big(Z_\kappa(u)\big)\, f\big(Z_\kappa(u)\big)
\qquad (u \in U),
$$
where $\gamma_\pi$ is the unique element of $\Gamma$ from \eqref{eq:analytic-cont-Zkappa}.
\end{lem}

\begin{proof}
Perform analytic continuation on $C_\kappa(u) = \Phi(Z_\kappa(u))$ by composing $\Phi$ with the analytic continuations of $Z_\kappa(u)$ as one moves along the path $\pi$. This results in the analytically continued ${C}_\kappa(u)$ given by
\begin{align*}
\widetilde{C}_\kappa(u) = \Phi(\widetilde{Z}_\kappa(u))
= 
\Phi(\gamma (Z_\kappa(u))) 
=
\Phi(Z_\kappa(u)) - r_\gamma(Z_\kappa(u)) f(Z_\kappa(u))
=
C_\kappa(u) - r_\gamma(Z_\kappa(u)) f(Z_\kappa(u))
\end{align*}
for $u\in U$, as claimed.
\end{proof}

\begin{figure}[h!]
\begin{center}
\begin{tabular}{@{}c@{\hspace{0.02\textwidth}}c@{}}
\begin{minipage}[c]{0.49\textwidth}\centering
\input{monodromy_loops_i}
\end{minipage}
&
\begin{minipage}[c]{0.49\textwidth}\centering
\input{monodromy_lifts_i}
\end{minipage}
\\[2pt]
(a) & (b)
\\[10pt]
\begin{minipage}[c]{0.49\textwidth}\centering
\input{monodromy_loops_ii}
\end{minipage}
&
\begin{minipage}[c]{0.49\textwidth}\centering
\input{monodromy_lifts_ii}
\end{minipage}
\\[2pt]
(c) & (d)
\end{tabular}
\end{center}
\caption{Monodromy of the loops in the proof of Proposition~\ref{prop:anaytic-cont-C0ofu2} (the $u$-plane pictures are schematic). (a)~The loops $\sigma_0$ and $\sigma_{\mu_-}$ used in part (i). (b)~Their lifts under $t_0$ starting at $z_0=0.8i$, which end at $S(z_0)$ and $W_6(z_0)$. (c)~The loop $\pi$ used in part (ii): $\beta$, then $\sigma_{\mu_+}$, then $\beta$ in reverse. (d)~Its lift, which makes a half-turn around $e_+$ (magnified on the right) and ends at $V(z_0)$.}
\label{fig:monodromy}
\end{figure}
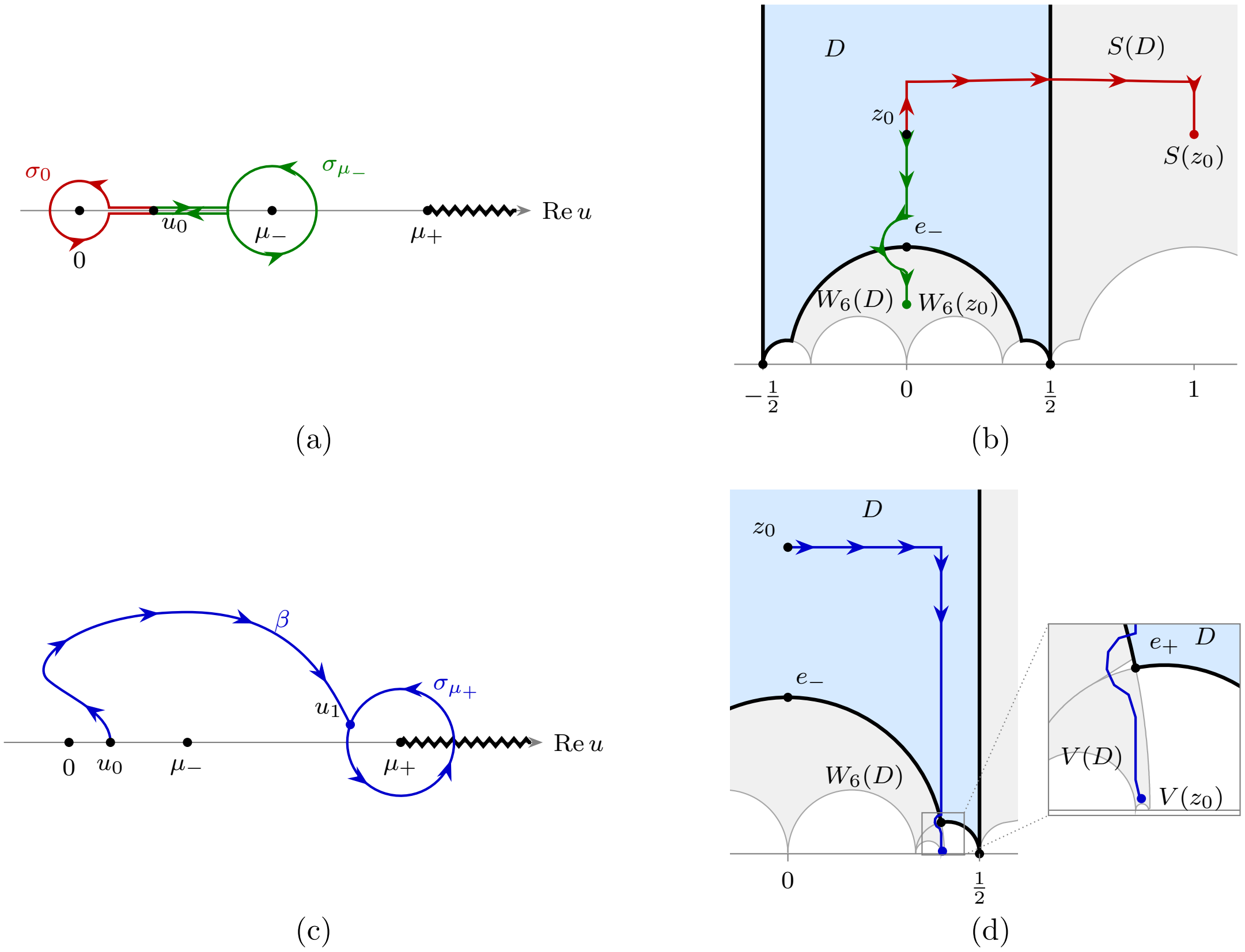

\begin{prop}[Analytic continuation of $C_0(u)$]
\label{prop:anaytic-cont-C0ofu2}
\begin{enumerate}
\item[(i)] $C_0(u)$ has an analytic continuation to the slit plane $\C \setminus [\mu_+, \infty)$.

\item[(ii)] $C_0(u)$ does not have an analytic continuation to any region containing $\C \setminus [\mu_+, \infty)$ that contains a neighborhood of $\mu_+$.
\end{enumerate}
\end{prop}

\begin{proof}
(i) Denote $\Omega = \C\setminus [\mu_+,\infty)$ and $\Omega' = \Omega \setminus \{ 0, \mu_- \}$. We first prove that $C_0(u)$ has an analytic continuation to $\Omega'$. Note that the fundamental group $\pi_1(\Omega', u_0)$ is a free group with two generators: $\sigma_0$, a counterclockwise circular path around $0$, and $\sigma_{\mu_-}$, a counterclockwise circular path around $\mu_-$ (both regarded as loops based at $u_0$ by connecting them to $u_0$ with straight line segments before and after the circular paths). It is easy to see by tracking how the inverse images under $t_0$ change as the loops are traversed (see Fig.~\ref{fig:monodromy}(a)--(b)) that the associated monodromy maps $\gamma_{\sigma_0}$ and $\gamma_{\sigma_{\mu_-}}$ are $S$ and $W_6$, respectively. For a general loop $\pi$ starting at $u_0$, $\pi$ is homotopic to a concatenation of copies of $\sigma_0$ and $\sigma_{\mu_-}$, so, applying Lemma~\ref{lem:anaytic-cont-Cofu} iteratively and making use of \eqref{eq:rS-rW6}, we see that the analytic continuation $\widetilde{C}_0$ along $\pi$ satisfies $\widetilde{C}_0 \equiv C_0$ in a neighborhood of $u_0$. The fact that analytic continuation along any loop gives the original local function means precisely that $C_0$ can be analytically continued to all of~$\Omega'$.

(ii) Define a loop $\pi$ starting at $u_0$ as follows. Let $\widetilde{\beta}$ be the path in $\uhp$ that goes horizontally from $z_0 = iy_0$ to $\frac25 + iy_0$, and then vertically downward along the line $\re(z)=\frac25$ to the point $\frac25 + i\big(\frac{\sqrt6}{30}+\epsilon\big)$ lying just above $e_+$, where $\epsilon>0$ is small. Let $\beta = t_0\circ\widetilde{\beta}$, a path from $u_0$ to a point $u_1$ near $\mu_+$, and let $\sigma_{\mu_+}$ be a small counterclockwise circle around $\mu_+$ starting and ending at $u_1$. Then $\pi$ is the concatenation of $\beta$, $\sigma_{\mu_+}$, and $\beta$ traversed in reverse. Again, by tracking the lifting of $\pi$ under $t_0$ (see Fig.~\ref{fig:monodromy}(c)--(d)), it is not difficult to verify that the monodromy element $\gamma_\pi$ is exactly the involution $V$. By Lemma~\ref{lem:rV-notzero}, the associated $r_V$ is nonzero, and by Lemma~\ref{lem:anaytic-cont-Cofu} this means the analytic continuation of $C_0$ around the loop results in a nonzero change. That means $C_0$ cannot have a single-valued analytic continuation in a region containing the loop $\pi$.
\end{proof}

\begin{prop}[Analytic continuation of $C_\kappa(u)$]
\label{prop:anaytic-cont-Ckappaofu2}
Let $\kappa \in \Z\setminus\{0\}$, and let $I_\kappa \subset \R$ denote the closed interval with endpoints
$$
t_\kappa(e_+) = \frac{\mu_+}{1+\kappa\mu_+} = \frac{1}{\kappa+\mu_-}
\qquad \textrm{and} \qquad
t_\kappa(\tfrac12) = \frac{1}{\kappa}.
$$
\begin{enumerate}
\item[(i)] $C_\kappa(u)$ has an analytic continuation to $\C \setminus I_\kappa$.

\item[(ii)] $C_\kappa(u)$ does not have an analytic continuation to any region containing $\C \setminus I_\kappa$ that contains a neighborhood of one of the endpoints of $I_\kappa$.
\end{enumerate}
\end{prop}

\begin{proof}
Denote $M_\kappa(u) = \frac{u}{1-\kappa u}$. Since $t_\kappa = t_0/(1+\kappa t_0)$, we have $t_0 = M_\kappa \circ t_\kappa$, and therefore, for $z$ near $i\infty$,
$C_\kappa(t_\kappa(z)) = \Phi(z) = C_0(t_0(z)) = C_0(M_\kappa(t_\kappa(z)))$. That is,
\begin{equation}
\label{eq:Ckappa-C0-relation}
C_\kappa(u) = C_0\big(M_\kappa(u)\big)
\end{equation}
in a neighborhood of $u=0$. The M\"obius transformation $M_\kappa$ maps $\mathbb{P}^1$ bijectively to itself, and maps the interval $I_\kappa$ onto the segment $[\mu_+,\infty] \subset \mathbb{P}^1$, with $M_\kappa(t_\kappa(e_+)) = \mu_+$ and $M_\kappa(1/\kappa) = \infty$. (Note that $M_\kappa^{-1}(\infty) = 1/\kappa$ lies in $I_\kappa$, and that $M_\kappa(\infty) = -1/\kappa \notin [\mu_+,\infty]$, since $\kappa$ is a nonzero integer.) Thus $M_\kappa$ maps $\C\setminus I_\kappa$ holomorphically into $\C\setminus[\mu_+,\infty)$, and part (i) follows from \eqref{eq:Ckappa-C0-relation} and Proposition~\ref{prop:anaytic-cont-C0ofu2}(i).

For part (ii), by \eqref{eq:Ckappa-C0-relation} the claim for the endpoint $t_\kappa(e_+)$ is equivalent to Proposition~\ref{prop:anaytic-cont-C0ofu2}(ii), and the claim for the endpoint $1/\kappa$ is equivalent to the statement that $C_0$ does not have an analytic continuation to a region containing $\C\setminus[\mu_+,\infty)$ and a neighborhood of $\infty$ in $\mathbb{P}^1$. To see this, suppose that such a continuation existed. Then $C_0$ would be single-valued and holomorphic on $\mathbb{P}^1 \setminus [\mu_+, \rho]$ for some $\rho>\mu_+$, so its analytic continuation along a loop encircling the segment $[\mu_+,\rho]$ would return it to itself. But that loop is homotopic in $\C\setminus\Sigma_0$ to a small circle around $\mu_+$, and by the proof of Proposition~\ref{prop:anaytic-cont-C0ofu2}(ii), analytic continuation along such a circle changes $C_0$; this is a contradiction.
\end{proof}

\begin{cor}
Let $R_\kappa$ denote the maximal radius $r>0$ for which $C_\kappa(u)$ has an analytic continuation to the disk $|u|<r$. Then $R_\kappa$ satisfies
\begin{equation}
\label{eq:Rofkappa-formula}
R_\kappa = \begin{cases} \mu_+ \approx 33.9705 & \textrm{if }\kappa=0,
\\[3pt]
\dfrac{1}{\kappa+\mu_-} & \textrm{if }\kappa \ge 1,
\\[8pt]
\dfrac{1}{|\kappa|} & \textrm{if }\kappa \le -1.
\end{cases}
\end{equation}
In particular, $R_\kappa \le 1$ for all $\kappa\in\Z\setminus\{0\}$.
\end{cor}

\begin{proof}
For $\kappa=0$, Proposition~\ref{prop:anaytic-cont-C0ofu2}(i) shows that $R_0 \ge \mu_+$. Conversely, if $C_0$ had an analytic continuation to a disk $D$ of radius $r>\mu_+$, then, since $D\setminus[\mu_+,\infty)$ is connected, this continuation would agree with the one from Proposition~\ref{prop:anaytic-cont-C0ofu2}(i) on $D\setminus[\mu_+,\infty)$, and the two together would give a continuation to a region containing $\C\setminus[\mu_+,\infty)$ and a neighborhood of $\mu_+$, contradicting Proposition~\ref{prop:anaytic-cont-C0ofu2}(ii). So $R_0 = \mu_+$.

For $\kappa\neq0$, the same argument, using Proposition~\ref{prop:anaytic-cont-Ckappaofu2} in place of Proposition~\ref{prop:anaytic-cont-C0ofu2}, shows that $R_\kappa$ is the distance from $0$ to the interval $I_\kappa$, which is the smaller of the absolute values of its two endpoints. If $\kappa\ge1$, both endpoints are positive and $\frac{1}{\kappa+\mu_-} < \frac{1}{\kappa}$, so $R_\kappa = \frac{1}{\kappa+\mu_-}$. If $\kappa\le-1$, both endpoints are negative and $\big|\frac{1}{\kappa+\mu_-}\big| = \frac{1}{|\kappa|-\mu_-} > \frac{1}{|\kappa|}$, so $R_\kappa = \frac{1}{|\kappa|}$. In both cases $R_\kappa \le 1$.
\end{proof}

\subsubsection{Determination of $\kappa$}

\begin{cor}
Assumption~8 is satisfied if and only $\kappa=0$.
\end{cor}

\begin{proof}
Assume $\kappa=0$. Then $R_\kappa = \mu_+ \approx 33.9705$, while $e^3 \approx 20.0855$. Thus $R_\kappa>e^3$, so Assumption~8 is satisfied.
Conversely, if $\kappa\neq 0$, then $R_\kappa \le 1 < e^3$, so Assumption~8 is not satisfied.
\end{proof}

\subsubsection{The bounded denominators assumption}

Up to this point in the derivation we have made use of Assumptions 1--8, which led us to the following conclusions:
$t(z)$ is Beukers' hauptmodul $t_0$ of \eqref{eq:def-beukerstofz}; $g(z)$ is Beukers'
function \eqref{eq:beukers-gofz-derivedformula}; and $f(z)$ is of the form \eqref{eq:def-fofz-unknownparams} where the coefficients $\alpha_1,\alpha_2,\alpha_3,\alpha_4$ belong to the
one-parameter family \eqref{eq:alpha-family-epsminus}. 
We now make use of the remaining assumption to narrow down the space of solutions further, bringing it to its final form.
\begin{lem}
Assume $t(z)$, $f(z)$ and $g(z)$ are valid solutions satisfying Assumptions~1--8 as as described above.
Then assumption~9 is satisfied if and only if $\alpha_1$ is rational.
\end{lem}

\begin{proof}
Since $E_2(z) = 1 - 24\sum_{n\ge1}\sigma_1(n) q^n$, for any $n\ge1$ the coefficient of
$q^n$ in the $q$-series expansion of \eqref{eq:def-fofz-unknownparams}
is given by
\begin{align}
&
-24 \Big( \alpha_1 \sigma_1(n) + \alpha_2 \sigma_1(n/2) + \alpha_3 \sigma_1(n/3)
+ \alpha_4 \sigma_1(n/6) \Big)
\nonumber \\ & =
-24 \Big( \alpha_1 \sigma_1(n) + (-2-10\alpha_1) \sigma_1(n/2) + (3+15\alpha_1) \sigma_1(n/3)
- 6 \alpha_1 \sigma_1(n/6) \Big)
\label{eq:fofz-coeffs-alpha1}
\end{align}
(with the convention that $\sigma_1(x)=0$ for non-integer $x$).
If Assumption~9 is satisfied, that is, these coefficients are rational with bounded denominators, then in particular the coefficient for $n=1$ is rational; this coefficient is equal to $-24\alpha_1$, so $\alpha_1\in\Q$.

Conversely, if $\alpha_1 \in \Q$, that is, $\alpha=M/N$ with $M,N\in \Z$, $N\neq 0$, then all the coefficients in \eqref{eq:fofz-coeffs-alpha1} are rational numbers with denominator $N$, so Assumption~9 is satisfied.
\end{proof}

\begin{thm}
\label{thm:classification-assumptions19}
A triple of meromorphic functions $t(z), f(z), g(z)$ on $\uhp$ satisfy Assumptions~1--9 if and only if it is given by
\begin{align}
\label{eq:beukers-assumptions-t}
t(z) &=
\frac{\eta(z)^{12}\,\eta(6z)^{12}}{\eta(2z)^{12}\,\eta(3z)^{12}},
\\
f(z) &=
\alpha_1 E_2(z) + \alpha_2 E_2(2z) + \alpha_3 E_2(3z) + \alpha_4 E_2(6z)
\nonumber \\ & \qquad\qquad\qquad
\textrm{with }
(\alpha_1, \alpha_2, \alpha_3, \alpha_4) 
\in (0,-2,3,0) + \Q\cdot(1,-10,15,-6),
\label{eq:beukers-assumptions-f}
\\
\label{eq:beukers-assumptions-g}
g(z) &=
\frac{1}{240} \Big( E_4(z) - 28 E_4(2z) + 63 E_4(3z) - 36 E_4(6z) \Big).
\end{align}
\end{thm}

\subsubsection{The irrationality proof}

\label{sec:zeta3-irr-proof}

Let $t(z)$, $f(z)$, $g(z)$ be functions satisfying Assumptions 1--9 and given by \eqref{eq:beukers-assumptions-t}--\eqref{eq:beukers-assumptions-g}. 
We now show how we can use these quite special objects as certificates proving the irrationality of $\zeta(3)$.

Define sequences $(a_n)_{n=0}^\infty$ and $(b_n)_{n=0}^\infty$ as the coefficients
in the power series expansions
\begin{align}
\label{eq:f-power-series-in-t}
f(z) &= \sum_{n=0}^\infty a_n \, t(z)^n,
\\
\label{eq:fgtilde-power-series-in-t}
6 f(z) \widetilde{g}(z) & = \sum_{n=0}^\infty b_n \, t(z)^n.
\end{align}
These expansions are well-defined and converge in a neighborhood of $z = i\infty$, since $f(z)$ and $g(z)$ are holomorphic functions of the variable $q$, and, by \eqref{eq:hauptmodul-6B-assumption} (Assumption~2), $t(z)$ is a locally invertible function of $q$ near $q=0$.

Denote by $N$ the positive integer from Assumption~9 with the property that the $q$-series coefficients of $Nf(z)$ are integers.

\begin{lem}
\label{lem:Nan-is-integer}
$N a_n \in \Z$ for all $n\ge 0$.
\end{lem}

\begin{proof}
The functions $t(z)$ and $N f(z)$ can be expanded in Fourier series
$$
t(z) = \sum_{n=1}^\infty t_n q^n,
\qquad
N f(z) = \sum_{n=0}^\infty f_n q^n,
$$
where the coefficients $t_n$ and $f_n$ are integers and $t_1 = 1$. Then~\eqref{eq:f-power-series-in-t} can be rewritten as a formal identity of power series of the form
\begin{equation}
\label{eq:fofz-Aoftofz-rewritten}
\sum_{n=0}^\infty f_n q^n = \sum_{n=0}^\infty N a_n \left( \sum_{m=1}^\infty t_m q^m \right)^n
=
\sum_{n=0}^\infty N a_n \left( q + \sum_{m=2}^\infty t_m q^m \right)^n.
\end{equation}
The coefficients $N a_n$ can be recovered uniquely from this identity and expressed in terms of the coefficients $f_n$ and $t_m$ using series reversion --- expanding the right-hand side of \eqref{eq:fofz-Aoftofz-rewritten} in powers of $q$ and equating coefficients, then solving for $N a_n$, $n\ge 0$. This will result in each $N a_n$ being expressed as a linear combination of the $f_j$'s with coefficients that are polynomials in $t_k$ with integer coefficients. (Here, it is important that $t_1= 1$, otherwise the preceding statement is no longer true.) Since the $t_n$ and $f_n$ are all integers, it follows that $N a_n \in \Z$ for all $n\ge0$.
\end{proof}

\begin{lem}
\label{lem:DN3bn-is-integer}
$D_n^3 b_n \in \Z$ for all $n \ge 0$, where $D_n = \operatorname{lcm}(1,2,\ldots,n)$.
\end{lem}

\begin{proof}
This follows from \eqref{eq:fgtilde-power-series-in-t} in an analogous manner to the proof of Lemma~\ref{lem:Nan-is-integer} above. 
\end{proof}

By \eqref{def:Cofu} and \eqref{eq:def-Phiofz}, $C(u)$ has the power series expansion
\begin{equation}
\label{eq:Cofu-taylor}
C(u) = \sum_{n=0}^\infty \left(a_n - \frac16\zeta(3)\right) u^n.
\end{equation}
This power series has radius of convergence $>e^3$, by Assumption~8.

\begin{lem}
\label{lem:Cofu-coeffs-growth}
The coefficients in the power series expansion \eqref{eq:Cofu-taylor} satisfy
\begin{equation}
\label{eq:Coft-coeffs-growth}
\limsup_{n\to\infty} \left|b_n - \frac16 \zeta(3) a_n\right|^{1/n} < e^{-3}.
\end{equation}
\end{lem}

\begin{proof}
The $\limsup$ on the left is the reciprocal of the radius of convergence of \eqref{eq:Cofu-taylor}, by the Cauchy--Hadamard formula.
\end{proof}

\begin{lem}
\label{lem:anbn-infinitelymany}
$b_n \neq \frac16 \zeta(3) a_n$ for infinitely many values of $n$.
\end{lem}

\begin{proof}
Assume by contradiction that $b_n = \frac16 \zeta(3) a_n$ for all but finitely many values of $n$. Then $C(u)$ is a polynomial, contradicting the case $\kappa=0$ of \eqref{eq:Rofkappa-formula}.
\end{proof}

\begin{cor}
\label{cor:zeta3-irrational}
$\zeta(3)$ is irrational.
\end{cor}

\begin{proof}
Assume by contradiction that $\zeta(3) = p/q$ with $p,q \in \Z$, $q\neq 0$.
An equivalent form of the prime number theorem states that $D_n^{1/n} \to e$ as $n\to\infty$ \cite[Lemma~2.13 and Exercise~2.21]{romik-tca}.
Therefore, using Lemma~\ref{lem:Cofu-coeffs-growth},
\begin{align*}
\limsup_{n\to\infty} \left| N q D_n^3 b_n - N p D_n^3 a_n \right|^{1/n}
=
\limsup_{n\to\infty} \Bigg[ 
(N q)^{1/n} D_n^{3/n} \left| b_n - \frac{1}{6} \zeta(3) a_n  \right|^{1/n}
\Bigg]
 < e^3 \cdot e^{-3} = 1,
\end{align*}
whence
\begin{equation}
\label{eq:linearform-lim0}
N q D_n^3 b_n - N p D_n^3 a_n \xrightarrow[n\to\infty]{} 0.
\end{equation}
On the other hand, by Lemmas~\ref{lem:Nan-is-integer},~\ref{lem:DN3bn-is-integer} and ~\ref{lem:anbn-infinitelymany}, $N q D_n^3 b_n - N p D_n^3 a_n$ is an integer for all $n$, and is nonzero for infinitely many values of $n$, which implies that $|N q D_n^3 b_n - N p D_n^3 a_n|\ge1$ for infinitely many $n$, yielding a contradiction with \eqref{eq:linearform-lim0}.
\end{proof}

]

\subsubsection{Characterizing Beukers' function $f$}

\label{sec:characterizing-beukersf}

Our analysis showed that while the hauptmodul $t$ and the modular form $g$ are determined uniquely, for the function $f$ there is a one-parameter family of functions satisfying the requirements for a valid irrationality proof. Beukers' particular function $f$, tailored to produce the same sequence of coefficients $a_n$ that appeared in Apéry's original proof, is a member of this family, corresponding to the coefficient choice
$$
(\alpha_1, \alpha_2, \alpha_3, \alpha_4) = \frac1{24}(-5,2,-3,30).
$$
It is natural to ask whether this member of the one-parameter family has any distinguishing features that single it out as worthy of special attention, other than the historical fact of it being associated with Apéry's original irrationality proof for $\zeta(3)$. The answer is that it does:
we will show that there are four such features, of quite different natures, with each being sufficient to characterize Beukers' function.

Throughout, $f$ denotes a member of the family \eqref{eq:beukers-assumptions-f} with $\alpha_1 \in \Q$, as required by Assumption~9, and we write $\lambda = 24\alpha_1 + 5$, so that Beukers' function corresponds to $\lambda = 0$. 

Our first characterization involves the zeros of $f$. Since $D_{\textnormal{6B}}$ has hyperbolic area $2\pi$, the valence formula (see, e.g., \cite{diamond-shurman}) implies that $f$, like any nonzero modular form of weight $2$ on $\Gamma$, has exactly one zero on $X_\Gamma$, counted with multiplicity (with the usual conventions at elliptic points and cusps). This zero is not at the cusp $\infty$, since $f(i\infty) = 1$. On the other hand, a computation similar to the one at the end of the proof of Lemma~\ref{lem:rV-notzero} shows that the value of $f$ at the cusp $\frac12$, defined as the constant term of $f\big|_2\sigma$ (with $\sigma$ as in that proof), is $f(\frac12) = -\frac{\lambda}{3}$. Thus Beukers' function has its zero at the cusp $\frac12$ and therefore no zero in $\uhp$. By contrast, every other member of the family \eqref{eq:beukers-assumptions-f} has its zero in $\uhp$.

Our next characterizations involve the differential equation satisfied by $f$ as a function of $t$, and the recurrence satisfied by its expansion coefficients $a_n$ from \eqref{eq:f-power-series-in-t}. Both of those features carry traces that reflect whether the zero of $f$ lies in $\uhp$ or at the cusp $\frac12$. By Theorem~\ref{thm:stiller-yang} with $k=2$, the functions $f$, $zf$, $z^2 f$, regarded as functions of $t$, form a basis of solutions of a third-order linear differential equation whose coefficients are rational functions of $t$. Clearing denominators, we write this ODE as
\begin{equation}
\label{eq:fode-general}
\sum_{j=0}^3 P_j(t) \, D_t^j \varphi = 0,
\qquad
\end{equation}
where for $0\le j\le 3$, $P_j(t) = \sum_{i} p_{j,i}\, t^i$ are polynomials without a common factor; this determines them up to a common multiplicative constant. Substituting the expansion \eqref{eq:f-power-series-in-t} into \eqref{eq:fode-general} and comparing coefficients of $t^n$ gives a linear recurrence for the $a_n$ of order $d = \max_j \deg P_j$, namely
\begin{equation}
\label{eq:fode-recurrence}
\sum_{i=0}^{d} \left( \sum_{j=0}^3 p_{j,i}\, (n-i)^j \right) a_{n-i} = 0 .
\end{equation}

The zeros of $f$ in $\uhp$ show up as singular points of \eqref{eq:fode-general}. To see this, let $\tau_0 \in \C\setminus\{0,\mu_-,\mu_+\}$. By Lemma~\ref{lem:6b-hauptmodul-specialvals}, $\tau_0 = t(z_0)$ for some $z_0 \in \uhp$ that is not an elliptic point, so near $\tau_0$ the local inverse $z(t)$ of $t$ with $z(\tau_0) = z_0$ is holomorphic and satisfies $D_t z \neq 0$. The solutions $f$, $zf$, $z^2 f$ are then holomorphic near $\tau_0$, and their Wronskian with respect to $D_t$ is
\begin{equation}
\label{eq:wronskian-fzfz2f}
W(f, zf, z^2 f) = f^3 \, W(1, z, z^2) = 2 f^3 (D_t z)^3 .
\end{equation}
Now consider when the equation is singular at $\tau_0$. By definition, this happens exactly when the leading coefficient vanishes: $P_3(\tau_0) = 0$. On the other hand, since the equation has a basis of solutions that are holomorphic near $\tau_0$, an equivalent condition is that the Wronskian of this basis vanishes at $\tau_0$, which, by \eqref{eq:wronskian-fzfz2f} and the fact that $D_t z \neq 0$, happens exactly when $f(z_0) = 0$. Thus a point $\tau_0 \in \C\setminus\{0,\mu_-,\mu_+\}$ is a singular point of the differential equation if and only if $f$ vanishes at the corresponding point $z_0$. Note that at such a singular point the solutions $f$, $zf$, $z^2 f$ remain holomorphic; a singular point of this kind, at which all solutions are holomorphic, is called an \firstmention{apparent singularity} \cite[Sec.~16.4]{ince}.

We can observe the location of the singular points directly from the leading coefficient $P_3(t)$. A computation with $q$-series gives the coefficients explicitly. With the normalization $P_3(0) = 1$, they are
\begin{equation}
\label{eq:fode-coeffs}
\begin{aligned}
P_0(t) &= -t\,\big( (5-\lambda) - (4\lambda^2-97\lambda+1)\,t - \lambda(\lambda^2-97\lambda+4)\,t^2 + \lambda^2(5\lambda-1)\,t^3 \big),
\\
P_1(t) &= -3t\,(1-\lambda t)\,\big( (9-\lambda) - (\lambda^2-50\lambda+1)\,t + \lambda(9\lambda-1)\,t^2 \big),
\\
P_2(t) &= -3t\,(1-\lambda t)^2\,\big( (17-\lambda) + (17\lambda-1)\,t \big),
\\
P_3(t) &= (1-\lambda t)^3\,(t^2-34t+1).
\end{aligned}
\end{equation}
The factor $t^2 - 34t + 1$ of $P_3(t)$ is common to all members of the family \eqref{eq:beukers-assumptions-f}; its roots $\mu_\mp = t(e_\mp)$ are genuine singular points, at which $z(t)$ branches. If $\lambda \neq 0$, the remaining root $t_1 = 1/\lambda$ of $P_3$ is a nonzero rational number, hence different from $\mu_\pm$. By the above, $t_1$ is an apparent singularity, and the zero of $f$ is at the point of $\uhp$ where $t = t_1$. In this scenario, $P_3(t)$ has degree $5$, and \eqref{eq:fode-recurrence} is a six-term recurrence. By contrast, for Beukers' function, which corresponds to $\lambda = 0$, we have~$P_3(t) = t^2-34t+1$. In this case $P_3(t)$ is a \emph{quadratic} polynomial; the recurrence \eqref{eq:fode-recurrence} is a \emph{three}-term recurrence (see \eqref{eq:apery-an-def}); and the differential equation has no apparent singularity, taking the form
\begin{equation}
\label{eq:beukers-fode}
(t^2-34t+1)\, D_t^3 \varphi + 3t(t-17)\, D_t^2 \varphi + 3t(t-9)\, D_t \varphi + t(t-5)\, \varphi = 0.
\end{equation}

Our final characterization concerns a feature of Beukers' function which may otherwise seem somewhat mysterious, namely that it can be written as the eta quotient \eqref{eq:def-beukersfofz}. This, too, is a consequence of the location of its zero. As shown above, the only zero of Beukers' $f$ on $X_\Gamma$ is a simple zero at the cusp $\frac12$. Regarded as a modular form on $\Gamma_0(6)$, $f$ therefore has no zeros in $\uhp$, and its only zeros on $X_0(6)$ are simple zeros at the cusps $\frac12$ and $\frac13$, the two cusps of $\Gamma_0(6)$ lying over the cusp $\frac12$ of $X_\Gamma$. Let $F$ denote the eta quotient on the right-hand side of \eqref{eq:def-beukersfofz}. By the standard formulas for eta quotients \cite[Thms.~1.64 and~1.65]{ono-web}, $F$ is a modular form of weight $2$ on $\Gamma_0(6)$ whose orders of vanishing at the cusps $\infty$, $0$, $\frac12$, $\frac13$ are $0$, $0$, $1$, $1$, respectively; and $F$ has no zeros in $\uhp$, since $\eta$ has none. Thus $f$ and $F$ have the same zeros, so $f/F$ is a modular function on $\Gamma_0(6)$ with no zeros or poles on the compact Riemann surface $X_0(6)$. It is therefore constant, and comparing constant terms gives $f = F$. Conversely, since an eta quotient has no zeros in $\uhp$, no other member of the family \eqref{eq:beukers-assumptions-f} can be written as an eta quotient.

Summarizing the above discussion, we have proved the following result giving several characterizations of Beukers' function $f$.

\begin{thm}[Characterizations of Beukers' function $f$]
\label{thm:beukers-f-characterization}
Let $f$ be a member of the one-parameter family \eqref{eq:alpha-family-epsminus} with
$\alpha_1 \in \Q$. The following are equivalent.
\begin{enumerate}
\item[(a)] $f$ is Beukers' function, that is, $\alpha_1=-5/24$ and 
$$
f(z) = \frac{1}{24}\Big( -5 E_2(z) + 2 E_2(2z) - 3 E_2(3z) + 30 E_2(6z) \Big)
=
\frac{ (\eta(2z) \eta(3z))^7 }{ (\eta(z)\eta(6z))^5 }.
$$
\item[(b)] The recurrence \eqref{eq:fode-recurrence} satisfied by the coefficients
$(a_n)$ has three terms.
\item[(c)] The differential equation \eqref{eq:fode-general} satisfied by $f$ as a
function of $t$ has no apparent singularity; equivalently, its polynomial coefficients
have the smallest possible degree.
\item[(d)] $f$ has no zero in $\uhp$.
\item[(e)] $f$ is an eta quotient, that is, $f(z) = \prod_{\delta \in S} \eta(\delta z)^{r_\delta}$ for some finite set $S$ of positive integers and some integers $r_\delta$.
\end{enumerate}
\end{thm}

\section{Generalizing Beukers' technique to other moonshine modular curves}

\label{sec:general-conway-norton}

The derivation of the previous section provided a clean, motivated exposition of Beukers' method, and highlights the roles that each of the assumptions we made plays in the final outcome of obtaining an irrationality proof for $\zeta(3)$.

With a view towards identifying potential opportunities for finding new irrationality proofs, we now discuss how Beukers' approach can be generalized to the setting of other Conway-Norton groups. We start with four case studies related to the specific Conway-Norton classes 6B, 6D, 10D, and 12H. This highlights the interaction between the group class chosen, the weight of the modular forms considered, and the constant whose irrationality the method attempts to prove. We will see that in all cases, the purported irrationality proof fails, with the failure coming about in several different ways, each of which is worth understanding.

After discussing the four examples, Sec.~\ref{sec:beukers-triples} gives a completely general analysis applicable to all Conway-Norton moonshine classes and proves the classification theorem that is our main result.

\subsection{Four attempted irrationality constructions}

\label{sec:cn-four-examples}

\subsubsection{First example: $\zeta(5)$ and the class 6B}

\label{sec:cn-first-example}

Throughout this section it will be convenient to normalize the McKay--Thompson
series with vanishing constant term. We write
\begin{equation}
\label{eq:mkcay-thompson}
T = T_\Gamma = q^{-1} + 0 + \sum_{n\ge1} c_n q^n \qquad (c_n \in \Z)
\end{equation}
for the series attached to the Conway--Norton class of $\Gamma$, and
$$
t_\kappa = \frac{1}{T + \kappa} = q + O(q^2)
\qquad (\kappa \in \Z)
$$
for the associated expansion coordinate. For the class 6B this differs from the
normalization of Section~\ref{sec:motivated-derivation-beukers} by a shift:
there, we used $T_{\textnormal{6B}} = q^{-1} + 12 + 78q + \ldots$, so that
$T_{\textnormal{6B}} = T + 12$ and Ap\'ery's coordinate
$t_0 = 1/T_{\textnormal{6B}}$ is the coordinate $t_{12}$ in the present
notation. The special values of Lemma~\ref{lem:6b-hauptmodul-specialvals}
become, in this normalization,
$$
T(\infty) = \infty, \qquad
T(\tfrac12) = -12, \qquad
T(e_\pm) = 5 \mp 12\sqrt2 ,
$$
the two elliptic values being at distance $(\sqrt2-1)^4 = 0.029437\ldots$ from
the integers $-12$ and $22$ respectively.

Suppose now that we keep the group $\Gamma = \Gamma_0(6)+6$ and attempt a version of
the derivation of Section~\ref{sec:motivated-derivation-beukers} with
$\zeta(3)$ replaced by $\zeta(5)$. 
We make the following changes to our assumptions from that section. We still assume that $t(z)$, $f(z)$, $g(z)$ are meromorphic functions on $\uhp$, and that $\widetilde{g}(z)$ is an additional function, now defined by
\begin{equation}
\label{eq:gtilde-weight6}
\widetilde{g}(z)
=
-\frac{4\pi^5 i}{3}
\int_z^{i\infty} g(w)(w-z)^4\,dw.
\end{equation}
so that
\[
\frac{d^5 \widetilde{g}(z)}{dz^5} = (2\pi i)^5 g(z),
\]
the analogue of \eqref{eq:gofz-gtildeofz-rel}.
Out of the nine assumptions in Sec.~\ref{sec:assumptions}, we make changes to four of the nine assumptions, with the rest remaining unchanged:

\begin{itemize}
\item \textbf{Assumption 3$'$.} $f(z) \in M_4(\Gamma,\chi) \cap
E_4^{\textnormal{(old)}}(\Gamma_0(6))$, where $\chi$ is some character of $\Gamma$. 

\item \textbf{Assumption 5$'$.} $g(z) \in M_6(\Gamma,\chi) \cap E_6^{\textnormal{(old)}}(\Gamma_0(6))$, where $\chi$ is the same character of $\Gamma$ as in Assumption $3'$ above, and the $q$-series expansion of $g(z)$ has vanishing constant term. 

\item \textbf{Assumption 7$'$.} There exists a nonzero constant $W$ such that the function 
$$
h(z) = \widetilde{g}(z) - W
$$
satisfies the transformation law
\begin{equation}
\label{eq:h-modularrel-weight6}
h(-1/6z) = \frac{1}{36}\,\chi(W_6)\, z^{-4}\, h(z) .
\end{equation}

\item \textbf{Assumption 8$'$.} The function $C(u)$ (defined as in \eqref{def:Cofu}) continues analytically to a
disc $|u| < R$ with $R > e^{5}$.
\end{itemize}

The shift from $z^{-2}$ to $z^{-4}$ and from $\tfrac16$ to $\tfrac1{36}$ in
\eqref{eq:h-modularrel-weight6} is the general rule that an Eichler integral of
a weight-$k$ form transforms with weight $2-k$; the shift from $e^3$ to $e^5$
in Assumption 8$'$ is related to the growth $D_n^{k-1} = e^{(k-1)(1+o(1))n}$ of the
denominators of the $b_n$.

If one tries to carry out the derivation with these assumptions, one finds out that the construction fails, for two unrelated reasons. The first and most obvious reason has to do with the fact that the condition $R>e^5$ is harder to satisfy than the condition $R>e^3$ from the original Assumption 8; and indeed we claim that Assumption 8$'$ is impossible to satisfy for this reason, assuming the other assumptions on the list. To see this, observe that, due to the geometric properties of the modular curve $X_\Gamma$ discussed in Sec.~\ref{sec:geometry-Xgamma}, the function $C(u)$ cannot be analytically continued past the singularity at the special value $t_{12}(e_+) = (\sqrt{2}+1)^4$: if it could be, it would be entire, which would mean (by the weight-$6$ analogue of Lemma~\ref{lem:anaytic-cont-Cofu}) that the functions $r_\gamma = h - \chi(\gamma)\, h\big|_{-4}\gamma$ vanish identically for all $\gamma\in\Gamma$. But this is impossible, since in particular we would then have $r_P \equiv 0$ for the parabolic element $P = \left(\begin{smallmatrix} -5 & 3 \\ -12 & 7 \end{smallmatrix}\right)$ fixing the cusp $\frac12$, which, by the weight-$6$ version of the argument in the proof of Lemma~\ref{lem:rV-notzero}, forces $g$ to have vanishing constant term at $\frac12$, and hence at all four cusps $\frac12, \frac13, 0, \infty$ of $\Gamma_0(6)$
(since $g\big|_6 W_6 = \varepsilon g$ and $W_6$ interchanges the cusps $\infty \leftrightarrow 0$ and $\frac12 \leftrightarrow \frac13$, with $\varepsilon = \chi(W_6)$ as before).
Then $g$ would be a cusp form lying in the Eisenstein space of $\Gamma_0(6)$, forcing $g \equiv 0$ and $h \equiv -W$, so that $r_{W_6}(z) = -W(1 - 36\varepsilon z^4) \not\equiv 0$, a contradiction. 

The above explanation shows that $R \le (\sqrt{2}+1)^4 = 33.97056\ldots$,
which is smaller than $e^5 = 148.41315\ldots $ by a factor of around $4.37$. Thus, Assumption 8$'$ cannot be satisfied.

The second reason the construction fails is more subtle: it turns out that actually Assumption~7$'$ cannot be satisfied. To see this, write
$$
g(z) = \beta_1 E_6(z) + \beta_2 E_6(2z) + \beta_3 E_6(3z) + \beta_4 E_6(6z),
$$
(a consequence of Assumptions~3$'$ and~5$'$ as in Section~\ref{sec:motivated-derivation-beukers}).
The transformation law $g(-1/6z) = 216\,\varepsilon z^6 g(z)$ and the vanishing of the constant term give
\begin{equation}
\label{eq:6b-weight6-beta-relations}
\beta_4 = 216\varepsilon\beta_1, \qquad
\beta_3 = \tfrac{27}{8}\varepsilon\beta_2, \qquad
\beta_1+\beta_2+\beta_3+\beta_4 = 0.
\end{equation}
Repeating the calculations of Lemmas~\ref{lem:gtilde-periodpoly} and~\ref{lem:delta012-values} at weight $6$ gives
$$
h(z) - 36\varepsilon z^4 h(-1/6z) =
\big(L(5) - W\big) + 2\pi i\, L(4)\, z + \frac{(2\pi i)^3}{6} L(2)\, z^3 + \left(\frac{(2\pi i)^4}{24} L(1) + 36\varepsilon W\right) z^4,
$$
where now $L(s) = -504\big(\beta_1 + \beta_2 2^{-s} + \beta_3 3^{-s} + \beta_4 6^{-s}\big)\zeta(s)\zeta(s-5)$; the $z^2$ term is absent because $\zeta(-2)=0$. The coefficients of $z^3$ and $z^4$ are $6\varepsilon$ and $-36\varepsilon$ times those of $z$ and $1$, so Assumption~7$'$ implies that $W = L(5)$ and $L(4)=0$, that is,
\begin{equation}
\label{eq:6b-weight6-beta-relations2}
\beta_1 + \frac{\beta_2}{2^4} + \frac{\beta_3}{3^4} + \frac{\beta_4}{6^4} = 0.
\end{equation}
Now in each of the two scenarios $\varepsilon = \pm1$, it is easy to see that the four linear equations \eqref{eq:6b-weight6-beta-relations}, \eqref{eq:6b-weight6-beta-relations2} have $\beta_1 = \beta_2= \beta_3 = \beta_4 = 0$ as their only solutions, so $g\equiv 0$ and hence $W=L(5)=0$, contradicting Assumption 7$'$.

\subsubsection{Second example: $\zeta(3)$ and the class 10D}

\label{sec:cn-second-example}

In the first example we kept the group fixed but changed the constant whose irrationality we are trying to prove. We now do the opposite, changing the group but keeping the constant the same; the idea is to use the group $\Gamma = \Gamma_0(10)+10$ associated with Conway-Norton class 10D to try to get a new irrationality proof for $\zeta(3)$. This is likely the easiest generalization of Beukers' method one can try, since the class 10D is a close structural analogue of 6B: it is next on the small list of Conway-Norton classes whose group is of the
form $\Gamma_0(N)$ extended by the Fricke involution with $N$ squarefree and
with exactly two prime divisors. 
(The full list consists of the classes 6B, 10D, 14C, 15C, 21D, 26B, 35B and 39C/D, with $N = 6, 10, 14, 15, 21, 26, 35, 39$, respectively; these are exactly the levels at which Bortolotto and Oliveira \cite{bortolotto-oliveira} carried out Beukers' construction numerically.)
We now go through the derivation of Section~\ref{sec:motivated-derivation-beukers}, making appropriate adaptations, to check if an irrationality proof for $\zeta(3)$ can be made to work.

The curve $X_\Gamma$ in this case has five special points: two cusps and three elliptic
points of order $2$. Their $T$-values are
$$
\infty, \qquad -6 \ (\textnormal{a cusp}), \qquad
-5, \qquad 3 \pm 4\sqrt5 \ \ (\textnormal{elliptic of order }2),
$$
as recorded in the table of Appendix~\ref{app:special-values}, and illustrated in Fig.~\ref{fig:cn-examples-funddomains}(a) on page~\pageref{fig:cn-examples-funddomains}. We
take~$\kappa = 6$ for now (we will see below that no other choice does better),
so that the pole of $t$ is at the cusp $[1/2]$ (where $T = -6$),
as is the case for the cusp $\tfrac12$ for 6B.

With $f$ and $g$ sought in the old Eisenstein subspaces, we can write, analogously to \eqref{eq:def-fofz-unknownparams}--\eqref{eq:def-gofz-unknownparams},
\begin{align*}
f(z) &= \alpha_1 E_2(z) + \alpha_2 E_2(2z) + \alpha_3 E_2(5z)
+ \alpha_4 E_2(10z), \\
g(z) &= \beta_1 E_4(z) + \beta_2 E_4(2z) + \beta_3 E_4(5z)
+ \beta_4 E_4(10z).
\end{align*}
The modularity assumption for $g$ then gives the linear relations
\[
\beta_4 = 100\varepsilon\,\beta_1, \qquad
\beta_3 = \tfrac{25}{4}\varepsilon\,\beta_2.
\] 
The vanishing of the
constant term gives an additional linear relation which then determines $g(z)$ up to a constant. 
For $\varepsilon = +1$, the transformation law of Assumption~7 additionally requires, as in the case of 6B, that the coefficient $2\pi i\, L(2)$ of $z$ in the period polynomial vanish, i.e., that $\beta_1 + \beta_2/2^2 + \beta_3/5^2 + \beta_4/10^2 = 0$; on the line of solutions of the above relations the left-hand side equals $-\frac{144}{29}\beta_1$, so this case has no nonzero solutions.
For $\varepsilon = -1$, normalizing $g$ so that the coefficient of $q$ in its
$q$-series expansion is $1$ (as for Beukers' function
\eqref{eq:beukers-gofz-derivedformula}), we obtain
\begin{equation}
\label{eq:10d-gofz}
g(z) = \frac{1}{1680}\Big(
7E_4(z) - 132 E_4(2z) + 825 E_4(5z) - 700 E_4(10z) \Big).
\end{equation}
So far everything matches the 6B computation step for step.
Since $f$ and $g$ share the character $\chi$, $f$ must satisfy
$f(-1/10z) = -10 z^2 f(z)$. Together with the Eisenstein subspace relation
and the normalization of Assumption~4, this gives, as in
\eqref{eq:alpha-family-epsminus}, a one-parameter family
$$
(\alpha_1,\alpha_2,\alpha_3,\alpha_4) \in
\big(0,-\tfrac23,\tfrac53,0\big) + \C\cdot(1,-6,15,-10),
$$
and as before, Assumption~9 holds if and only if $\alpha_1 \in \Q$.

The $L$-function of $g$ is
$L(s) = 240\big(\beta_1 + \beta_2 2^{-s} + \beta_3 5^{-s} + \beta_4 10^{-s}\big)\zeta(s)\zeta(s-3)$,
and since $\beta_1 + \beta_2/2^4 + \beta_3/5^4 + \beta_4/10^4 = 0$, it is
entire, so Assumption~6 holds. Repeating the calculations of
Lemmas~\ref{lem:gtilde-periodpoly} and~\ref{lem:delta012-values} with $W_{10}$
in place of $W_6$ gives
$$
\widetilde g(z) + 10 z^2\, \widetilde g(-1/10z)
= L(3) + 2\pi i\, L(2)\, z + \tfrac12 (2\pi i)^2 L(1)\, z^2
= \tfrac{9}{35}\zeta(3)\,\big(1 + 10 z^2\big),
$$
where $L(2) = 0$ because $\beta_1 + \beta_2/2^2 + \beta_3/5^2 + \beta_4/10^2 = 0$.
Thus Assumption~7, in its form $h(-1/10z) = -\tfrac1{10} z^{-2} h(z)$ for the
group $\Gamma_0(10)+10$, is satisfied with $h(z) = \widetilde g(z) - W$, where
\[
W = \frac{9}{35}\,\zeta(3).
\]
The derivation therefore produces a genuine candidate construction, with functions $t_\kappa(z)$, $f(z)$, $g(z)$, $\widetilde{g}(z)$ satisfying Assumptions 1--7 and Assumption 9.

However, in the end, the construction fails for a similar reason as the first of the two reasons for failure we cited in the case of the class 6B: namely, Assumption 8 cannot be satisfied for any integer choice of~$\kappa$.
To see this, recall from Section~\ref{sec:anaytic-cont-Cofu} that the singularities of $C(u)$ can only lie at the $t_\kappa$-values of the special points of $X_\Gamma$. As with the point $e_-$ in the case of 6B, Assumption~7 ensures that there is no singularity at the $t_\kappa$-value of the fixed point $i/\sqrt{10}$ of $W_{10}$ (where $T = 3+4\sqrt5$). The other three special points do give rise to singularities, by the same reasoning as in the proofs of Lemma~\ref{lem:rV-notzero} and Proposition~\ref{prop:anaytic-cont-C0ofu2}(ii); for the cusp this is the part of the proof of Lemma~\ref{lem:rV-notzero} showing that $r_P \not\equiv 0$, and for the two elliptic points a direct calculation shows that the analogue of $r_V$ is nonzero. The $t_\kappa$-values of these three points are
$$
\frac{1}{\kappa-6}, \qquad \frac{1}{\kappa-5}, \qquad \frac{1}{\kappa+3-4\sqrt5}.
$$
Now, for any integer $\kappa$ at least one of the numbers $1/(\kappa-5)$ and $1/(\kappa-6)$ lies in the closed unit disc, so the radius $R$ of the maximal origin-centered disk of analytic continuation of $C(u)$ satisfies~$R \le 1 < e^3$, and Assumption~8 fails.

One might think that our generalization of the derivation of Sec.~\ref{sec:motivated-derivation-beukers} to class 10D was perhaps too simplistic. Indeed, one could try to get rid of the singularity of $C(u)$ coming from the elliptic point with~$T=-5$ by imposing an additional transformation law analogous to \eqref{eq:h-modularrel} for the involution $\left(\begin{smallmatrix}3&-1\\10&-3\end{smallmatrix}\right)$ that fixes that point. This idea also fails, again for two reasons: first, a direct calculation shows that no nonzero $g$ satisfies such a law. Second, even if that obstruction were not present and an additional singularity could be eliminated, the best choice to maximize $R$ would be $\kappa = 6$, for which the nearest remaining singularity, coming from the elliptic point with $T = 3-4\sqrt5$, is at
$$
u = \frac{1}{9-4\sqrt5} = 9 + 4\sqrt5 = \varphi^6
= 17.944271\ldots,
$$
where $\varphi = \frac{1+\sqrt5}{2}$ is the golden ratio. Since
$e^3 = 20.085536\ldots > \varphi^6$, even in this counterfactual scenario Assumption~8 would still fail, by a factor of $e^3/\varphi^6 = 1.11933\ldots$.

Several lessons can be drawn from the above analysis. First, the class-10D construction fails for a structural reason with no counterpart in the case of 6B: the curve $X_{\textnormal{10D}}$ has an additional elliptic point, with $T=-5$, which produces a singularity of $C(u)$ that cannot be eliminated. Second, even if this obstruction were overcome, the construction would still fail, narrowly, for an additional reason that can be characterized as a sort of diophantine accident: the special values of
$T_{\textnormal{10D}}$ do not come close enough to an integer. 
A final lesson is that there appears to be room to generalize the techniques of Beukers' method by imposing additional transformation rules on $h(z)$, in the hope of removing more singularities so as to enlarge the region to which $C(u)$ can be analytically continued. In the current example the idea turns out to be unsuccessful, but in the broader context we are interested in, of classifying all Apéry-Beukers-type irrationality proofs associated with Conway-Norton moonshine groups, we will explore precisely that type of generalization.

\subsubsection{Third example: the class 6D, and a constant that is not real}

\label{sec:cn-third-example}

Our third example concerns the Conway-Norton class 6D, whose associated group is
$$
\Gamma = \Gamma_0(6)+2,
$$
obtained by adjoining to $\Gamma_0(6)$ the
Atkin--Lehner involution $w_2$ of index~$2$, given by
$$
w_2(z) = \frac{2z-1}{6z-2} .
$$
The curve $X_\Gamma$ again has four special points: the base cusp $\infty$, a
second cusp at which $T = 4$, and two elliptic points of order $2$,
namely the fixed point
$$
z_0 = \tfrac13 + \tfrac{\sqrt2}{6}\, i
$$
of $w_2$ together with its reflection $-\bar z_0$. The special values are given by
\[
T(z_0),\ T(-\bar z_0) = -3 \pm 4\sqrt2\, i ,
\]
the two roots of the equation $T^2+6T+41 = 0$; see Fig.~\ref{fig:cn-examples-funddomains}(b).

The derivation proceeds analogously to the previous ones. Write $\varepsilon = \chi(w_2) \in \{\pm1\}$. By the modularity assumptions, $f$ and $g$ are given by the ansatz \eqref{eq:def-fofz-unknownparams}--\eqref{eq:def-gofz-unknownparams}, and by modularity under $w_2$ they should also satisfy
\begin{align}
\label{eq:6d-fmodularity}
f\big(w_2(z)\big) &= \tfrac{\varepsilon}{2} (6z-2)^2 f(z),
\\
\label{eq:6d-gmodularity}
g\big(w_2(z)\big) &= \tfrac{\varepsilon}{4} (6z-2)^4 g(z).
\end{align}
A short calculation shows that this leads to the linear relations
$$
\alpha_2 = 2\varepsilon\alpha_1, \quad \alpha_4 = 2\varepsilon\alpha_3,
\qquad
\beta_2 = 4\varepsilon\beta_1, \quad \beta_4 = 4\varepsilon\beta_3.
$$
The vanishing of the constant term of $g$ gives the further relation
$\beta_3 = -\beta_1$, which determines $g$ up to a constant. Normalizing it so that $g = q + O(q^2)$ gives
\begin{equation}
\label{eq:6d-gofz}
g(z) = \frac{1}{240}\Big( E_4(z) + 4\varepsilon E_4(2z) - E_4(3z) - 4\varepsilon E_4(6z) \Big).
\end{equation}

We now assume the existence of a constant $W$ such that $h(z) = \widetilde{g}(z) - W$ satisfies the analogue of Assumption~7 for $w_2$, namely
\begin{equation}
\label{eq:6d-h-modularrel}
h\left( \frac{2z-1}{6z-2} \right) = 2\varepsilon\, (6z-2)^{-2} h(z)
\qquad (z\in \uhp).
\end{equation}
The calculation follows the same steps as Lemmas~\ref{lem:gtilde-periodpoly} and~\ref{lem:delta012-values}, with one twist: $W_6$ maps $\infty$ to the cusp $0$, whereas $w_2$ maps $\infty$ to the cusp $\frac13$, so the radial limits now have to be taken at $\frac13$. Along the path $z = \frac13 + iy$ we have $q^n = \omega^n e^{-2\pi n y}$, where we denote $\omega = e^{2\pi i/3}$; and therefore the Dirichlet series that appears in place of $L(s)$ is the ``twisted'' series
\begin{equation}
\Lambda(s) = \sum_{n=1}^\infty \frac{\omega^n \gamma_n}{n^s}
\qquad (\re(s)>4),
\label{eq:def-twistedL-Lambda}
\end{equation}
where, as before, $\gamma_n$ denotes the coefficient of $q^n$ in the $q$-series expansion of $g$. 

The series \eqref{eq:def-twistedL-Lambda} seems nonstandard, but we now show it can in fact be expressed explicitly in terms of classical $L$-functions.

\begin{lem}[Explicit formula for $\Lambda(s)$]
\label{lem:6d-Rofs}
Denote by $\chi_3$ the nontrivial Dirichlet character modulo $3$, i.e., $\chi_3(n) = 0, 1, -1$ according as $n \equiv 0, 1, 2 \pmod 3$, and let $L(s,\chi_3) = \sum_{n=1}^\infty \chi_3(n) n^{-s}$ denote its Dirichlet $L$-function.
Then
\begin{equation}
\label{eq:6d-Rofs-formula}
\Lambda(s) =
\frac12\big(1+\varepsilon\, 2^{2-s}\big)\big(1-3^{-s}\big)\big(3^{4-s}-1\big)\, \zeta(s) \zeta(s-3) + \frac{i\sqrt{3}}{2} \big(1-\varepsilon\, 2^{2-s}\big) L(s,\chi_3) L(s-3,\chi_3).
\end{equation}
In particular, $\Lambda(s)$ extends to an entire function of $s$.
\end{lem}

\begin{proof}
Define $\mathbf{1}_{3\mid n}$ as $1$ if $3\mid n$ and $0$ otherwise.
Each of the following identities is straightforward to verify:
\begin{align}
\omega^{\pm n} &= \frac{-1+3 \cdot \mathbf{1}_{3\mid n}}{2} \pm \frac{i\sqrt3}{2} \chi_3(n),
\label{eq:omegapmn}
\\
\chi_3(k)\sigma_3(k) &= \sum_{d\mid k} \chi_3(d) \cdot \chi_3(k/d)(k/d)^3
\label{eq:chi3sigma3}
\\
\sum_{k=1}^\infty \frac{\mathbf{1}_{3\mid k}\,\sigma_3(k)}{k^s} &= \Big(1-(1-3^{-s})(1-3^{3-s})\Big)\zeta(s)\zeta(s-3),
\label{eq:one3midk}
\\
\sum_{k=1}^\infty \frac{\chi_3(k)\sigma_3(k)}{k^s} &= L(s,\chi_3)L(s-3,\chi_3),
\label{Lschi3Lsm3chi3}
\end{align}
Now observe that by \eqref{eq:6d-gofz}, we have
\begin{equation}
\label{eq:gamman-6D}
\gamma_n = \sigma_3(n) + 4\varepsilon\sigma_3(n/2) - \sigma_3(n/3) - 4\varepsilon\sigma_3(n/6), 
\end{equation}
with the convention that $\sigma_3(x)=0$ if $x\notin\Z$.
The relation \eqref{eq:6d-Rofs-formula} follows from \eqref{eq:omegapmn}--\eqref{eq:gamman-6D} after some algebra, which we omit.

Finally, $L(s,\chi_3)$ is entire since $\chi_3$ is non-principal, so the only possible singularities of the right-hand side of \eqref{eq:6d-Rofs-formula} are the simple poles of $\zeta(s)\zeta(s-3)$ at $s=1$ and $s=4$. The first is cancelled by the zero $\zeta(-2) = 0$ of $\zeta(s-3)$, and the second by the zero of the factor $3^{4-s}-1$.
\end{proof}

One interesting corollary is that the analogue of Assumption~6 holds automatically in this example. Next, we derive analogues of Lemmas~\ref{lem:gtilde-periodpoly} and~\ref{lem:delta012-values}, which are combined in the following lemma.

\begin{lem}[The period polynomial of $g$ at $w_2$]
\label{lem:6d-gtilde-periodpoly}
We have
\begin{equation}
\label{eq:gtildeofz-sortofmodular-class6D-main}
\widetilde{g}(z) - \frac{\varepsilon}{2} (6z-2)^2\, \widetilde{g}\left(\frac{2z-1}{6z-2}\right)
= \delta_2 (6z-2)^2 + \delta_1 (6z-2) + \delta_0 \qquad (z\in \uhp),
\end{equation}
where
\begin{equation}
\label{eq:6d-delta-values}
\delta_0 = \Lambda(3), \qquad
\delta_1 = \frac{\pi i}{3} \Lambda(2), \qquad
\delta_2 = - \frac{\pi^2}{18} \Lambda(1).
\end{equation}
\end{lem}

\begin{proof}
Observe that
\begin{align}
\label{eq:triv-derivativeiden1-main}
\frac{d}{dz} \left( (6z-2)^2 \widetilde{g}\left(\frac{2z-1}{6z-2}\right) \right) & =
12 (6 z-2) \widetilde{g}\left(\frac{2 z-1}{6 z-2}\right) +
2 \widetilde{g}'\left(\frac{2 z-1}{6 z-2}\right),
\\
\label{eq:triv-derivativeiden2-main}
\frac{d^2}{dz^2} \left( (6z-2)^2 \widetilde{g}\left(\frac{2z-1}{6z-2}\right) \right)  & =
72 \widetilde{g}\left(\frac{2 z-1}{6 z-2}\right)
+ \frac{24}{6 z-2} \widetilde{g}'\left(\frac{2 z-1}{6 z-2}\right)
+ \frac{4}{(6 z-2)^2} \widetilde{g}''\left(\frac{2 z-1}{6 z-2}\right),
\\
\label{eq:triv-derivativeiden3-main}
\frac{d^3}{dz^3} \left( (6z-2)^2 \widetilde{g}\left(\frac{2z-1}{6z-2}\right) \right) & =
\frac{8}{(6z-2)^4} \widetilde{g}'''\left(\frac{2z-1}{6z-2}\right).
\end{align}
Therefore, by \eqref{eq:gofz-gtildeofz-rel} and \eqref{eq:6d-gmodularity},
$$
\frac{d^3}{dz^3} \left( \widetilde{g}(z) - \frac{\varepsilon}2 (6z-2)^2 \widetilde{g}\left(\frac{2z-1}{6z-2}\right)  \right)
=
(2\pi i)^3 \left( g(z)
- \frac{4\varepsilon}{(6z-2)^4}\, g\left(\frac{2z-1}{6z-2}\right) \right)
= 0,
$$
so the left-hand side of \eqref{eq:gtildeofz-sortofmodular-class6D-main} is a polynomial in $6z-2$ of degree $\le 2$.

To identify its coefficients, let $z = \frac13 + iy$ with $y\to0+$. Then
$$
6z-2 = 6iy,
\qquad
\frac{2z-1}{6z-2} = \frac13 + \frac{i}{18y},
$$
so the left-hand side of \eqref{eq:gtildeofz-sortofmodular-class6D-main} becomes
$$
\widetilde{g}\left(\frac13 + iy\right) + 18\varepsilon y^2\, \widetilde{g}\left(\frac13 + \frac{i}{18y}\right)
=
\sum_{n=1}^\infty \frac{\omega^n\gamma_n}{n^3} e^{-2\pi n y}
+ 18\varepsilon y^2 \sum_{n=1}^\infty \frac{\omega^n\gamma_n}{n^3} e^{-2\pi n/18y}.
$$
The second term tends to $0$ exponentially fast as $y\to0+$. The first tends to $\Lambda(3)$, by Lemma~\ref{lem:analytic-continuation} applied with $a_n = \omega^n\gamma_n$, $F(s) = \Lambda(s)$, $x = e^{-2\pi y}$ and $\sigma= 3$; the hypotheses of that lemma hold since $a_n = O(n^{3+\epsilon})$, $\Lambda(s)$ is entire by Lemma~\ref{lem:6d-Rofs}, and the bound \eqref{eq:Fofs-verticalstrip-bound} follows from \eqref{eq:6d-Rofs-formula} and the polynomial growth of $\zeta(s)$ and $L(s,\chi_3)$ in vertical strips. Since the right-hand side of \eqref{eq:gtildeofz-sortofmodular-class6D-main} tends to $\delta_0$, this gives $\delta_0 = \Lambda(3)$.

Similarly, differentiating \eqref{eq:gtildeofz-sortofmodular-class6D-main} once and twice with the help of \eqref{eq:triv-derivativeiden1-main}--\eqref{eq:triv-derivativeiden2-main}, the terms involving $\widetilde g$ and its derivatives at $\frac{2z-1}{6z-2} = \frac13 + \frac{i}{18y}$ have coefficients that grow at most polynomially in $\frac1y$, so they still tend to $0$. The remaining terms are $\widetilde g'(z) = 2\pi i \sum_{n\ge1} \gamma_n n^{-2} q^n$ and $\widetilde g''(z) = (2\pi i)^2 \sum_{n\ge1} \gamma_n n^{-1} q^n$, which by Lemma~\ref{lem:analytic-continuation} with $\sigma= 2$ and $\sigma= 1$ tend to $2\pi i \Lambda(2)$ and $(2\pi i)^2 \Lambda(1)$, respectively, while the first and second derivatives of the right-hand side tend to $6\delta_1$ and $72\delta_2$. This gives the claimed values of $\delta_1$ and $\delta_2$ in \eqref{eq:6d-delta-values}.
\end{proof}

Now, by \eqref{eq:gtildeofz-sortofmodular-class6D-main},
$$
h(z) - \frac{\varepsilon}2 (6z-2)^2\, h\left( \frac{2z-1}{6z-2} \right) =
\left(\delta_2 + \frac{\varepsilon}2 W\right) (6z-2)^2 + \delta_1 (6z-2) + \left(\delta_0 - W \right),
$$
and the transformation law \eqref{eq:6d-h-modularrel} says precisely that this expression vanishes identically. That is, it is equivalent to the three conditions
\begin{equation}
\label{eq:6d-delta-constraints}
\delta_0 = W, \qquad \delta_1 = 0, \qquad \delta_2 = -\frac{\varepsilon}2 W,
\end{equation}
analogous to the constraints of Lemma~\ref{lem:delta-values-from-transformation-law}.

It remains to evaluate $\Lambda(1)$, $\Lambda(2)$ and $\Lambda(3)$ using \eqref{eq:6d-Rofs-formula}, which is a routine calculation using the special values
$$
\begin{array}{cccc}
\zeta(0) = -\frac12,
&
\zeta(-1) = -\frac{1}{12},
&
\zeta'(-2) = - \frac{\zeta(3)}{4\pi^2},
&
L(1,\chi_3) = \frac{\pi}{3\sqrt{3}},
\\[5pt]
L(-2,\chi_3) = -\frac29,
&
L(-1,\chi_3) = 0,
&
L(0,\chi_3) = \frac13,
&
L(3,\chi_3) = \frac{4\pi^3}{81\sqrt{3}}
\end{array}
$$
(at $s=1$, the product $\zeta(s)\zeta(s-3)$ takes the value $\zeta'(-2)$, since $\zeta(s) = \frac{1}{s-1}+O(1)$ and $\zeta(s-3) = \zeta'(-2)(s-1) + O((s-1)^2)$). Since $L(-1,\chi_3)=0$, only the first term of \eqref{eq:6d-Rofs-formula} contributes at $s=2$, and we find
$$
\Lambda(2) = \frac12 (1+\varepsilon) \cdot \frac89 \cdot 8 \cdot \zeta(2)\zeta(-1) = -\frac{4\pi^2}{81}(1+\varepsilon).
$$
For $\varepsilon = +1$ this is nonzero, so $\delta_1 \ne 0$, and the transformation law \eqref{eq:6d-h-modularrel} cannot hold for any $W$. We must therefore take $\varepsilon = -1$. In that case $\Lambda(2) = 0$, so the condition $\delta_1 = 0$ holds, and
$$
\Lambda(3) = -\frac{13}{54}\zeta(3) + \frac{i\pi^3}{81},
\qquad
\Lambda(1) = \frac{13\,\zeta(3)}{6\pi^2} - \frac{i\pi}{9}.
$$
The condition $\delta_0 = W$ then determines $W$, and the condition $\delta_2 = \frac12 W$ is satisfied automatically, since $-\frac{\pi^2}{18} \Lambda(1) = \frac12 \Lambda(3)$. We conclude that the analogue of Assumption~7 at the point $z_0$ holds, with
\begin{equation}
\label{eq:6d-W}
W = \Lambda(3) = -\frac{13}{54}\zeta(3) + \frac{i\pi^3}{81}.
\end{equation}
With $\varepsilon=-1$, the relations $\alpha_2 = -2\alpha_1$, $\alpha_4 = -2\alpha_3$ determine $f$ up to one free parameter, just as in the 6B derivation. Thus, as with 10D, the derivation produces a candidate construction satisfying the analogues of Assumptions~1--7, and also of Assumption~9 if the free parameter in $f$ is chosen to be rational.

The new phenomenon we encounter in this example is that the constant $W$ --- the ``irrationality candidate'' --- is not real, and this is what makes the construction fail. To see why, let us first understand why $W$ came out real in the previous examples. Since $g$ has real $q$-series coefficients, we have $\overline{\widetilde g(-\bar z)} = \widetilde g(z)$. The reflection $z\mapsto -\bar z$ conjugates $w_2$ into the element
$$
w_2^* = \begin{pmatrix} 2 & 1 \\ -6 & -2 \end{pmatrix} \in \Gamma,
\qquad
w_2^*(z) = \frac{2z+1}{-6z-2},
$$
which fixes the reflected point $-\bar z_0$. Taking complex conjugates in \eqref{eq:6d-h-modularrel} (with $z$ replaced by $-\bar z$) therefore shows that $\widetilde g - \overline{W}$ satisfies the same transformation law with $w_2$ replaced by $w_2^*$. In the cases of 6B and 10D, the fixed point $i/\sqrt N$ of the Fricke involution lies on the imaginary axis, and the same argument with $W_N$ in place of $w_2$ gives back the transformation law for $W_N$ itself (as $W_N^* = -W_N$). So both $\widetilde g - W$ and $\widetilde g - \overline W$ satisfy that law, and therefore so does the constant function $\overline W - W$, which forces $W = \overline{W}$. For 6D, on the other hand, the points $z_0$ and $-\bar z_0$ are the two different elliptic points of $X_\Gamma$, so there is no reason for $W$ to be real; and indeed, the imaginary part of $W$ comes from the term $L(3,\chi_3) = \frac{4\pi^3}{81\sqrt3}$ in \eqref{eq:6d-Rofs-formula}, produced by the twist by $\omega^n$.

The same argument shows that Assumption~8 fails. As in Section~\ref{sec:anaytic-cont-Cofu}, write $C_\kappa(u)$ for the function $C(u)$ defined by \eqref{def:Cofu} with $t = t_\kappa$, and $R_\kappa$ for the maximal radius of a disk $|u|<R_\kappa$ to which $C_\kappa(u)$ has an analytic continuation. Recall that for each $\kappa$, the singularities of $C_\kappa(u)$ can only lie at the $t_\kappa$-values of the special points of $X_\Gamma$, and that Assumption~7 ensures that there is no singularity at the $t_\kappa$-value of $z_0$. Eliminating the singularity at the $t_\kappa$-value of $-\bar z_0$ would require $h = \widetilde g - W$ to satisfy the transformation law for $w_2^*$ as well; but $\widetilde g - \overline W$ satisfies that law, so this would again force $W = \overline W$, which is false. (In other words, the analogue of $r_V$ at $-\bar z_0$ is the nonzero polynomial $r_{w_2^*} = (\overline{W} - W)\big(1 + \frac12(6z+2)^{2}\big)$.) Therefore, for every integer $\kappa$, $C_\kappa(u)$ has a singularity at
$$
u = t_\kappa(-\bar z_0) = \frac{1}{\kappa + T(-\bar z_0)},
\qquad\textrm{where }
\big|\kappa + T(-\bar z_0)\big| \ge \big|\im T(-\bar z_0)\big| = 4\sqrt2.
$$
Hence $R_\kappa \le \frac{1}{4\sqrt2} < e^3$ for every $\kappa$, and Assumption~8 cannot be satisfied. By symmetry, the same conclusion holds if the transformation law is imposed at $-\bar z_0$ instead of $z_0$.

So 6D fails for a different reason than those we encountered for 6B and 10D: the special values $T(z_0)$, $T(-\bar z_0)$ are not real. More generally, any special point $P$ whose singularity is not eliminated gives the bound $R_\kappa \le 1/|T(P)+\kappa|$, so Assumption~8 requires $|T(P)+\kappa| < e^{-3}$, i.e., $T(P)$ must lie very close to the integer $-\kappa$; a special value with $|\im T(P)| \ge e^{-3}$ rules this out for every $\kappa$. The question of how close the special values of the Conway--Norton hauptmoduls can come to the integers will play a central role in Section~\ref{sec:cn-classification}.

\subsubsection{Fourth example: $\zeta(5)$ and the class 12H}

\label{sec:cn-fourth-example}

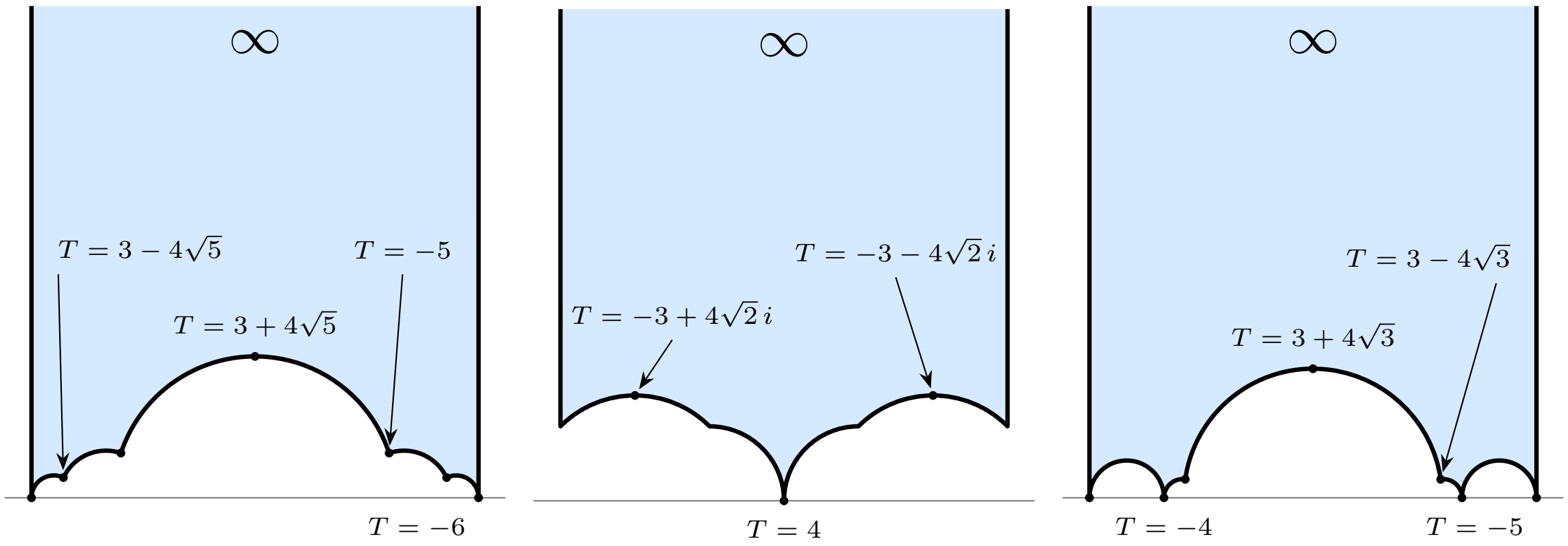
\begin{figure}
\begin{center}
\begin{tabular}{@{}c@{\hspace{4pt}}c@{\hspace{4pt}}c@{}}
\input{fundamental_domain_10D} &
\input{fundamental_domain_6D} &
\input{fundamental_domain_12H}
\\[2pt]
{\small (a) 10D: $\Gamma = \Gamma_0(10)+10$} &
{\small (b) 6D: $\Gamma = \Gamma_0(6)+2$} &
{\small (c) 12H: $\Gamma = \Gamma_0(12)+12$}
\end{tabular}
\end{center}
\caption{Fundamental domains for the groups of the second, third and fourth examples of Sections~\ref{sec:cn-second-example}--\ref{sec:cn-fourth-example} (for the first example, see Fig.~\ref{fig:6b-funddomain}). The special points on the boundary of each domain are marked, and each is labeled, at one of its representatives, by the value of the hauptmodul $T$ there. In (a) and (c), mirror-image points are $\Gamma$-equivalent.}
\label{fig:cn-examples-funddomains}
\end{figure}

The first example may leave the impression that a weight-$6$ construction
targeting $\zeta(5)$ cannot be built at all. This is not the case, and we now give an example that illustrates this fact. We take
$$
\Gamma = \Gamma_0(12)+12,
$$
the group associated with Conway-Norton class 12H. We will look for functions $t(z)$, $f(z)$, $g(z)$ satisfying an adapted list of assumptions, where $f$ is modular of weight $4$ under $\Gamma$, $g$ is of weight $6$, and $\widetilde g$ is defined as in \eqref{eq:gtilde-weight6}. 
The curve $X_\Gamma$ has five special
points: the base cusp $\infty$, two further cusps with
$$
T = -4 \qquad\textnormal{and}\qquad T = -5,
$$
and two elliptic points of order $2$ with $T = 3 \pm 4\sqrt3$ (Fig.~\ref{fig:cn-examples-funddomains}(c)). Since $t_\kappa = 1/(T+\kappa)$, the cusp with $T=-4$ has $t_\kappa$-value $1/(\kappa-4)$, which for every integer $\kappa \neq 4$ lies in the closed unit disc, where it would produce a singularity of $C_\kappa(u)$ that rules out Assumption~8$'$. We therefore take $\kappa = 4$, which moves this point to $u=\infty$.

Our ansatz for $g(z)$, the analogue of \eqref{eq:def-gofz-unknownparams}, becomes
\[
g(z) = \sum_{m \mid 12} \beta_m E_6(mz).
\]
The transformation law
$g(-1/12z) = 1728\,\varepsilon z^6 g(z)$, together with the vanishing of the
constant term, leave a two-dimensional space of solutions for the coefficient vector $(\beta_1,\beta_2,\beta_3,\beta_4,\beta_6,\beta_{12})$ for each choice of $\varepsilon$, instead of a
one-dimensional one. Thus we have an extra degree of freedom available, and this leads to a construction existing (though it will still fail to satisfy the analogue of Assumption~8, as we will show below).

Exactly as in Section~\ref{sec:cn-first-example}, the
analogue of that section's Assumption 7$'$ implies that $W = L(5)$ (where $L(s)$ is the $L$-function associated to $g(z)$ as before), and gives an additional
linear relation $\sum_{m\mid 12} \beta_m / m^4 = 0$.

As in the previous examples, this transformation law is what ensures that $C_\kappa(u)$ has no singularity at the $t_\kappa$-value of the fixed point $i/\sqrt{12}$ of the Fricke involution $W_{12}$. Imposing the additional relation on the two-dimensional space of solutions above, one finds, for
$\varepsilon = -1$, a one-dimensional solution space spanned by
\begin{equation}
\label{eq:12h-gofz}
\begin{aligned}
g(z) &= -\frac{1}{504}\Big( E_6(z) - 176E_6(2z) + 2079E_6(3z) - 4928E_6(4z) + 4752E_6(6z) - 1728E_6(12z) \Big)
\\ &= q - 143q^2 + 2323q^3 - 9679q^4 + 3126q^5 + 38467q^6 + \ldots,
\end{aligned}
\end{equation}
which has \emph{integral} $q$-series expansion:
together with
\begin{equation}
\label{eq:12h-W}
W = \frac{11}{144}\,\zeta(5).
\end{equation}
For $\varepsilon = +1$ we also find a separate solution with an integral $q$-series expansion:
$$
\begin{aligned}
g(z) &= -\frac{1}{504}\Big( E_6(z) - 104E_6(2z) + 351E_6(3z) + 832E_6(4z) - 2808E_6(6z) + 1728E_6(12z) \Big)
\\ &= q - 71q^2 + 595q^3 - 1543q^4 + 3126q^5 - 8549q^6 + \ldots,
\end{aligned}
$$ 
for which
$W = \tfrac{25}{144}\zeta(5)$. 
In other words, for each choice of $\varepsilon$, the class 12H yields a candidate construction of weight $6$ whose constant $W$ is a rational multiple of $\zeta(5)$.

However, both constructions fail to satisfy the analogue of Assumption~8$'$, which requires $R_\kappa > e^5$, where, as in Section~\ref{sec:cn-third-example}, $R_\kappa$ denotes the maximal radius of a disk $|u|<R_\kappa$ to which $C_\kappa(u)$ has an analytic continuation. As before, the singularities of $C_\kappa(u)$ can only lie at the $t_\kappa$-values of the special points of $X_\Gamma$, and the transformation law for $W_{12}$ eliminates only the one coming from the Fricke fixed point $i/\sqrt{12}$ (where $T = 3+4\sqrt3$). The two cusps with $T=-4$ and $T=-5$ (namely the cusps $\frac13$ and $\frac12$) do give rise to singularities, as is the case for the cusp $\frac12$ for 6B: by the argument in the proof of Lemma~\ref{lem:rV-notzero}, this follows from the fact that $g$ has a nonzero constant term at each of these cusps, which one checks by a direct calculation for both choices of $\varepsilon$. The $t_\kappa$-values of these two cusps are
$$
\frac{1}{\kappa-4}, \qquad \frac{1}{\kappa-5},
$$
and for any integer $\kappa$ at least one of them lies in the closed unit disc. Hence $R_\kappa \le 1 < e^5$, and Assumption~8$'$ fails.

Moreover, even if the singularity coming from the cusp with $T=-5$ could somehow be eliminated, the construction would still fail. In that case the cusp with $T=-4$ would force the choice $\kappa = 4$ (which places its $t_\kappa$-value at $\infty$), and the nearest remaining singularity, coming from the elliptic point with $T = 3-4\sqrt3$, would be at
$$
u = \frac{1}{7-4\sqrt3} = 7+4\sqrt3 = 13.928\ldots,
$$
which is smaller than $e^5 = 148.413\ldots$ by a factor of around $10.66$.

\subsection{Generalization to all Conway-Norton moonshine groups}

\label{sec:beukers-triples}

Having sharpened our intuition through a study of the examples of the previous section, we are now ready to abstract and generalize the construction. Let $\Gamma$ be a Conway-Norton group,
which will remain fixed throughout the discussion, and let $T = T_\Gamma$ be its McKay--Thompson series normalized as in~\eqref{eq:mkcay-thompson}. For $h > 1$ the
series $T$ transforms under $\Gamma$ with a character of order $h$; we write
$F \le \Gamma$ for the kernel of that character, the \firstmention{fixing
group} of $T$, so that $T$ is a hauptmodul for the genus-zero curve
$X = \uhp^*/F$, and $F = \Gamma$ when $h = 1$. By a
\firstmention{special point} of $X$ we continue to mean a cusp class or an
elliptic class.

We write $N$ for the \firstmention{level} of $F$, the least integer with
$\Gamma_0(N) \le F$; for $h = 1$, in the notation $n+e,f,\ldots$ of
Conway and Norton, $N = n$. For $h>1$, in the notation $n|h+e,f,\ldots$, the
character of $T$ is trivial on $\Gamma_0(nh)$ \cite{conway-norton}, so that
$\Gamma_0(nh) \le F$ and $N$ is well defined; in fact $N = nh$. Indeed, if
$\Gamma_0(M) \le F$, then $\left(\begin{smallmatrix} 1 & 0 \\ M & 1
\end{smallmatrix}\right) \in \Gamma$, which forces $n \mid M$; and the
character of $T$ takes the value $e^{\pm 2\pi i/h}$ on $\left(\begin{smallmatrix}
1 & 0 \\ n & 1 \end{smallmatrix}\right)$, a primitive $h$-th root of unity, so
that also $h \mid M/n$. (When $\Gamma$ contains the Fricke involution $z \mapsto
-1/(nhz)$, this involution conjugates $z \mapsto z+1/h$, on which the character
takes the value $e^{-2\pi i/h}$, into $\left(\begin{smallmatrix} 1 & 0 \\ n & 1
\end{smallmatrix}\right)^{-1}$, giving the value $e^{2\pi i/h}$; for the
remaining classes the value is $e^{-2\pi i/h}$, as we verified numerically.)

Fix an integer $\kappa$ and write $t = t_\kappa$. Let $\chi$ be a character
of $F$, and let $g$ be a modular form of weight $k$ for $F$ with character
$\overline\chi$, the inverse of $\chi$, and vanishing constant term (in
Definition~\ref{def:beukers-certificate} below, $\chi$ will be the character
of a second form $f$). Write
\[
g = \sum_{n\ge1}\gamma_n q^n
\]
and let
\[
\widetilde{g}(z) = \sum_{n=1}^\infty \frac{\gamma_n}{n^{k-1}} q^n
=
\frac{(-2\pi i)^{k-1}}{(k-2)!}
\int_z^{i\infty} g(w)(w-z)^{k-2}\,dw
\]
denote as before the Eichler integral of $g$, so that
\[
\widetilde{g}^{(k-1)}(z) = (2\pi i)^{k-1} g(z).
\]

The condition in the definition below involves the stabilizer of a
representative in $\uhp$ of a special point $P$. Different representatives of
$P$ have conjugate stabilizers, and the condition \eqref{eq:coboundary-condition}
can hold at one representative and fail at another. The relevant
representative is the one seen from the cusp $\infty$ in the $t$-plane. For a
special point $P$ with $T(P) \neq -\kappa$, we lift the segment from $0$ to
$t(P)$, passing any other special values that lie on it on the left, to a path
in $\uhp$ that starts at the cusp $i\infty$, and we take the endpoint of this
path as the representative of $P$. The lift is determined up to translation by
an integer, which does not affect \eqref{eq:coboundary-condition}, since
$\widetilde g$ is $1$-periodic. For 6B and $\kappa = 12$, the segment from $0$
to $t_{12}(e_-)$ lifts to the part of the imaginary axis above $i/\sqrt6$ (see
Fig.~\ref{fig:monodromy}(a)--(b)), so this is the representative used in
Section~\ref{sec:motivated-derivation-beukers}.

\begin{defi}[Repairable points and the sets $S_\kappa(W)$]
\label{def:repairable}
Let $P$ be a special point of $X$ other than the cusp~$\infty$, with $T(P) \ne
-\kappa$, and let $\sigma_P$ generate the stabilizer in $F$ of its
representative specified above. Call $P$ \firstmention{repairable} for $g$ if
there is a constant $W\in \C$ with
\begin{equation}
\label{eq:coboundary-condition}
\big(\widetilde g - W\big)\Big|_{2-k}\sigma_P
= \overline\chi(\sigma_P) \big(\widetilde g - W\big).
\end{equation}
It is immediate to see that~$W$ is then unique, and we denote it as $W_P$. For $W \in \C$ denote
$$
S_\kappa(W) = \{ P \, :\, P \ \textnormal{is a repairable special point with } W_P = W \}.
$$
\end{defi}

The cusp $\infty$ is excluded because there
\eqref{eq:coboundary-condition} holds for every constant: $\widetilde g$ is
$1$-periodic, and $\overline\chi$ is trivial on the translation $z \mapsto
z+1$ because $g$ is $1$-periodic. The relation
\eqref{eq:coboundary-condition} at the Fricke fixed point of $\Gamma_0(6)+6$,
with $k = 4$, is precisely Assumption 7 of Section~\ref{sec:assumptions}, and
$W_P$ is precisely $\tfrac16\zeta(3)$. Through the choice of representatives,
$S_\kappa(W)$ depends on $\kappa$ as well as on $g$ and $W$.

We define for $W \in \C$ the
\firstmention{rate} 
$$
\rho_\kappa(W) = \max\Big\{\, |T(P)+\kappa| \;:\; P \textnormal{ special},\
P\neq \infty, P \notin S_\kappa(W),\ T(P)\ne-\kappa \,\Big\},
$$
with the convention that $\rho_\kappa(W) = 0$ if the set is empty.
The point excluded by the condition
$T(P) \ne -\kappa$, if it is special, is the one carrying the pole of
$t$. It never belongs to $S_\kappa(W)$, and since it lies outside every disc
$|t| < R$, it never limits the rate.

\begin{defi}[Beukers certificate]
\label{def:beukers-certificate}
Let $k \ge 4$ be an even integer. A \firstmention{Beukers certificate of weight~$k$}
on $\Gamma$ is a tuple $(\chi,t,f,g,W)$, where: $\chi$ is a character of the group $F$; $W$ is a complex number (the ``irrationality candidate''); and $t, f, g$ are meromorphic functions on $\uhp$, such that the following assumptions are satisfied:
\begin{enumerate}
\item $t$ is a hauptmodul for $F$ with a $q$-series expansion with integer
coefficients that starts as 
\[
t = q + O(q^2);
\]
Equivalently, $t$ is expressible as
\begin{equation} \label{eq:t-tkappa-rel}
t = t_\kappa = \frac{1}{T+\kappa}
\end{equation}
for some $\kappa \in \Z$.

\item $f \in M_{k-2}(F, \chi) \cap E_{k-2}^{\textnormal{(old)}}(\Gamma_0(N))$,
normalized so that its $q$-series expansion has constant term $1$, and with the $q$-series coefficients being rational numbers with bounded denominators;

\item $g \in M_{k}(F, \overline\chi) \cap E_{k}^{\textnormal{(old)}}(\Gamma_0(N))$,
$g \not\equiv 0$, with its $q$-series expansion having vanishing constant term and rational coefficients
with bounded denominators;

\item $S_\kappa(W) \ne \emptyset$ (where $\kappa$ is defined by \eqref{eq:t-tkappa-rel}), that is, $W = W_P$ for at least one
repairable point $P$ for $g$;
\item the rate satisfies
\begin{equation}
\label{eq:certificate-gate}
0 \;<\; \rho_\kappa(W) \;<\; e^{-(k-1)} .
\end{equation}
\end{enumerate}
Here $\overline\chi = \chi^{-1}$ is the inverse character to $\chi$.
\end{defi}

Since $f$ is a modular form on $\Gamma_0(N)$ with trivial character, $\chi$ is
trivial on $\Gamma_0(N)$, which has finite index in $F$. So $\chi$ takes values
in the roots of unity, and $\overline\chi$ is also its complex conjugate.

The restriction to even weights $k$ is motivated by those values being associated with the odd zeta values $\zeta(3), \zeta(5), \ldots$; odd weights, which could be applicable to other special values of $L$-functions, are not considered in this paper.

In the above definition, condition 5 is crucial for obtaining an irrationality proof: it compares the rate of decay of the linear forms associated with the irrationality candidate $W$ with the growth of their denominators. But this condition is rarely satisfied in practice, so we also consider what happens in its absence.

\begin{defi}[Beukers quasi-certificate]
\label{def:beukers-quasi-certificate}
A \firstmention{Beukers quasi-certificate of weight $k$} on $\Gamma$ is a tuple
$(\chi,t,f,g,W)$ satisfying conditions 1--4 of
Definition~\ref{def:beukers-certificate}, but not necessarily condition 5.
\end{defi}

Given a Beukers quasi-certificate $(\chi,t,f,g,W)$ of weight~$k$, define sequences $(a_n)_{n=0}^\infty$, $(b_n)_{n=0}^{\infty}$ as the coefficients in the expansions
\[
f(z) = \sum_{n\ge0} a_n t(z)^n,
\qquad
f(z)\,\widetilde g = \sum_{n\ge1} b_n t(z)^n,
\]
which are valid in a neighborhood of $z=i\infty$. The existence of these expansions is justified through local inversion of power series and the relation $t = q + O(q^2)$, exactly as in Sect.~\ref{sec:zeta3-irr-proof}.

Denote 
\begin{equation}
\label{eq:anbn-from-certificate}
\Phi = f\cdot(\widetilde g - W) = \sum_{n=0}^\infty (b_n - W a_n)t^n.
\end{equation}
The approach to trying to prove the irrationality of $W$ involves studying the linear forms $b_n - W a_n$, the $t$-series expansion coefficients of $\Phi$, using an argument that generalizes the analysis in Section~\ref{sec:motivated-derivation-beukers}.

\paragraph{Remarks.}
\begin{enumerate}

\item The index $k$ is the weight of $g$; Ap\'ery's case is $k = 4$ and a proof
of the irrationality of $\zeta(5)$ would need $k = 6$. The constant $W$ is then
an $L$-value at $s = k-1$.
\item The constant $W$ is part of the data and is not determined by
$(\chi,t,f,g)$: different repairable points may have different constants $W_P$,
and each of them gives its own quasi-certificate, with its own set $S_\kappa(W)$ and
its own rate. In the other direction, if $(\chi,t,f,g,W)$ is a quasi-certificate
then so is $(\chi,t,f,cg,cW)$ for every $c \in \Q^\times$, with the same set $S$
and the same rate; we regard such tuples as differing only in normalization.
\item Condition~4 in Definition~\ref{def:beukers-certificate} excludes only uninteresting tuples. If $S_\kappa(W) = \emptyset$,
the rate is a number $\rho_\emptyset$ that does not depend on $W$. If it
satisfied \eqref{eq:certificate-gate}, the proof of
Lemma~\ref{lem:certificate-criterion} below would apply to every such $W$ and
prove it irrational, rational numbers included;
so $\rho_\emptyset$ never satisfies \eqref{eq:certificate-gate}.

\end{enumerate}

The next two lemmas help extract useful information from the definitions above, and generalize ideas that are already implicit in the examples of Sections~\ref{sec:cn-first-example} and~\ref{sec:cn-second-example}.

\begin{lem}[Properties of a quasi-certificate]
\label{lem:certificate-properties}
For any Beukers quasi-certificate of weight $k$ there is a constant
$c \in \mathbb{N}$ with $c\,a_n \in \Z$ and $c\,D_n^{k-1} b_n \in \Z$ for all
$n$, where $D_n = \operatorname{lcm}(1,\ldots,n)$, such that the relation
\begin{equation}
\label{eq:bnminusWan-asym}
\limsup_{n\to\infty} \big| b_n - W a_n \big|^{1/n} \;=\; \rho_\kappa(W)
\end{equation}
holds.
\end{lem}

\begin{lem}[Non-degeneracy]
\label{lem:certificate-degeneracy}
For any Beukers quasi-certificate, at least two special points of $X$ other
than $\infty$ lie outside $S_\kappa(W)$. In particular $\rho_\kappa(W) > 0$.
\end{lem}

Lemma~\ref{lem:certificate-properties} identifies $\rho_\kappa(W)$ as the exponential rate of decay of the linear forms $b_n - Wa_n$. Lemma~\ref{lem:certificate-degeneracy} explains why the framework cannot be pushed to rate zero. The stabilizers of the special points generate $F$, subject
to a single relation, so if all of them but one were repaired, $\Phi$ would be
invariant under all of $F$; this is impossible, since a holomorphic modular form
of negative weight vanishes. One of the two points left over may be the one
carrying the pole of $t$. This is what happens for 6B with $\kappa = 12$, where
the two points are $e_+$ and the cusp $\tfrac12$, at which $T = -12$.

\paragraph{Proofs of the Lemmas~\ref{lem:certificate-properties}--\ref{lem:certificate-degeneracy}.}
For $\gamma \in F$ let
$$
r_\gamma = (\widetilde g - W) - \chi(\gamma)\,
(\widetilde g - W)\big|_{2-k}\gamma ,
$$
so that $P$ is repairable with $W_P = W$ precisely when $r_{\sigma_P} \equiv
0$. Since the characters $\chi$ of $f$ and $\overline\chi$ of $g$~cancel, a
computation generalizing the one in the proof of
Lemma~\ref{lem:Phi-monodromy-transformation} gives
$$
\Phi(\gamma z) = \Phi(z) - f(z)\, r_\gamma(z)
\qquad (\gamma \in F,\ z \in \uhp).
$$
Thus $r_\gamma \equiv 0$ if and only if $\Phi \circ \gamma = \Phi$, and the
elements $\gamma$ with this property form a subgroup $F_W$ of $F$. This group contains
the translation $z \mapsto z+1$, and the elements $\sigma_P$ for $P \in S_\kappa(W)$.

Let $C(u) = \sum_{n\ge0} (b_n - Wa_n) u^n$, so that $C(t(z)) = \Phi(z)$
for $z$ near $i\infty$ by \eqref{eq:anbn-from-certificate}, and let $\Sigma
\subset \mathbb{P}^1$ be the set of $t$-values of the special points of $X$.
The proofs of Lemmas~\ref{lem:new-monodromy} and~\ref{lem:anaytic-cont-Cofu}
apply verbatim (modulo obvious adaptations to the notation) to show that $C$ continues analytically along every path in
$\C \setminus \Sigma$, and that continuation along a loop turns $C$ into $C -
(r_\gamma f)\circ Z$, where $\gamma \in F$ is the monodromy of the loop and $Z$
is the local inverse of $t$. In particular, continuation along the loop is
trivial if and only if its monodromy lies in $F_W$. A small loop around $0$ has
monodromy $z \mapsto z+1$. Next, consider a loop that runs out along the segment from $0$ to a
finite point $t(P) \neq 0$ of $\Sigma$, once around $t(P)$, and then back along the
segment, where, as in the paragraph preceding Definition~\ref{def:repairable},
any other points of $\Sigma$ that lie on the segment are passed on the left.
The representative of $P$ in that definition was chosen as the endpoint of the
lift of this same path, so the monodromy of the loop is $\sigma_P^{\pm1}$. These loops, one for each finite
point of $\Sigma$, together with a loop around $\infty$ if $\infty \in \Sigma$,
generate the fundamental group of $\mathbb{P}^1 \setminus \Sigma$, subject to
a single relation: their product, suitably ordered, is trivial. 
Likewise, the loops for the points of $\Sigma$ in a disc $|u| < R$ generate the fundamental
group of that disc minus $\Sigma$. 

Finally, every $\gamma \in F$ is the monodromy of some loop. Indeed, let $\uhp'$
be $\uhp$ minus the elliptic points of $F$. As in the proof of
Lemma~\ref{lem:new-monodromy}, $t$ restricts to a covering map from $\uhp'$ onto
$\mathbb{P}^1 \setminus \Sigma$, whose fibers are the orbits of $F$. Let $z_0 \in
\uhp'$ be the preimage near $i\infty$ of the base point of the loops. Since
$\uhp'$ is connected, there is a path in it from $z_0$ to $\gamma z_0$, and the
image of this path under $t$ is a loop whose lift starting at $z_0$ ends at
$\gamma z_0$, that is, a loop with monodromy $\gamma$.

\begin{proof}[Proof of Lemma~\ref{lem:certificate-properties}]
Choose $c_1, c_2 \in \mathbb{N}$ such that $c_1 f$ and $c_2 g$ have integer
$q$-series coefficients. Since the $q$-series expansion of $t$ has integer
coefficients, the series reversion argument in the
proof of Lemma~\ref{lem:Nan-is-integer} gives $c_1 a_n \in \Z$. The coefficient
of $q^m$ in $c_2\widetilde g$ is $c_2\gamma_m/m^{k-1}$, which becomes an integer
when multiplied by $D_n^{k-1}$ if $m \le n$. Since $b_n$ depends only on the
coefficients of $q^0, \ldots, q^n$ in $f\widetilde g$, the same argument gives
$c_1c_2 D_n^{k-1} b_n \in \Z$. Denote $c = c_1c_2$.

By the Cauchy--Hadamard formula, to prove \eqref{eq:bnminusWan-asym} it is sufficient to show that $C$ has radius of
convergence $1/\rho_\kappa(W)$, interpreted as $\infty$ if $\rho_\kappa(W) = 0$. Let $D$ be
the disc $|u| < 1/\rho_\kappa(W)$. A point $t(P) \ne 0$ of $\Sigma$ in $D$ comes from
a special point $P \ne \infty$ with $T(P) \ne -\kappa$ and $|T(P) + \kappa| >
\rho_\kappa(W)$, so $P \in S_\kappa(W)$ by the definition of $\rho_\kappa(W)$. Hence the loops
described above for the points of $\Sigma \cap D$ all have monodromy in $F_W$.
Since these loops generate the fundamental group of $D \setminus \Sigma$, $C$
continues to a single-valued holomorphic function on $D \setminus \Sigma$.

Now, we claim that the singularities of $C$ at the points of $\Sigma \cap D$ are removable. At the
$t$-value of an elliptic point, this is because $C(u) = \Phi(Z(u))$ stays
bounded, $\Phi$ being holomorphic on $\uhp$. At the $t$-value of a cusp, write
the cusp as $\delta(\infty)$ with $\delta \in \SL(2,\Z)$, so the singularity is of the form $t(\delta(\infty))$. Since $C$ is
single-valued near $t(\delta(\infty))$, the function $\Phi \circ \delta$ is
periodic. By Bol's identity (see the Remark following
Lemma~\ref{lem:delta012-values}), the $(k-1)$-st derivative of $\widetilde
g|_{2-k}\delta$ is $(2\pi i)^{k-1} g|_k\delta$. So $\widetilde g|_{2-k}\delta$
is a polynomial of degree at most $k-1$ plus a convergent $q$-series. As $f|_{k-2}\delta$ is
bounded as $\im w \to \infty$, $\Phi\circ\delta$ grows at most polynomially in
$\im w$, so it is holomorphic at $i\infty$ and $C$ is bounded near $t(\delta(\infty))$. This shows that $t(\delta(\infty))$ is indeed a removable singularity. So $C$ continues analytically to a holomorphic function on~$D$, and hence the radius of convergence of its power series expansion around $u=0$ is at least $1/\rho_\kappa(W)$.

To prove that this is actually the exact radius of convergence, suppose $\rho_\kappa(W) > 0$ and let $P$ attain the maximum in the
definition of $\rho_\kappa(W)$, so that $|t(P)| = 1/\rho_\kappa(W)$. The loop described above
for $t(P)$ has monodromy $\sigma_P^{\pm1} \notin F_W$, since $P \notin S_\kappa(W)$,
so continuation of $C$ along it is nontrivial. This loop lies in the disc $|u|
< 1/\rho_\kappa(W) + \epsilon$ for every $\epsilon > 0$, so $C$ is not holomorphic on
any such disc.
\end{proof}

\begin{proof}[Proof of Lemma~\ref{lem:certificate-degeneracy}]
Suppose that every special point of $X$ other than $\infty$ belongs to $S_\kappa(W)$,
with at most one exception $P^*$. If $T = -\kappa$ at a special point, that
point is $P^*$. The loops described above for the points of $\Sigma$ other
than $t(P^*)$ then all have monodromy in $F_W$. 
Since the product of all the loops, suitably ordered, is trivial, the loop
around $t(P^*)$ is a product of the others and their inverses, so the others
generate the fundamental group of $\mathbb{P}^1 \setminus \Sigma$, and hence $F_W = F$. That is,
$\widetilde g - W$ is invariant under the weight $2-k$ action of $F$ with
character $\overline\chi$. By the argument in the previous proof, $\widetilde g - W$
is also holomorphic at every cusp, so it is a holomorphic modular form of
negative weight $2-k$ for $F$, and therefore $\widetilde g \equiv W$. Then $g =
(2\pi i)^{1-k}\,\widetilde g^{(k-1)} \equiv 0$, contradicting condition~3 of
Definition~\ref{def:beukers-certificate}.

For the last claim: since $T$ is injective on $X$, at most one of the two points
satisfies $T(P) = -\kappa$. So some special point $P \ne \infty$ with $T(P) \ne
-\kappa$ lies outside $S_\kappa(W)$, and then $\rho_\kappa(W) \ge |T(P)+\kappa| > 0$.
\end{proof}

Combining the two lemmas with the Apéry-Beukers irrationality argument from Sec.~\ref{sec:motivated-derivation-beukers} gives the key criterion that we will use to classify all Beukers certificates associated with Conway-Norton moonshine groups.

\begin{lem}[The certificate criterion]
\label{lem:certificate-criterion}
Let $(\chi,t,f,g,W)$ be a Beukers quasi-certificate of weight $k$.
\begin{enumerate}

\item If $(\chi,t,f,g,W)$ is a Beukers certificate, then $W$ is
irrational.

\item If $(\chi,t,f,g,W)$ is not a Beukers certificate, then 
\begin{equation}
\label{eq:limsup-dnkm1}
\limsup_{n\to\infty} \big| D_n^{k-1}(b_n - W a_n) \big|^{1/n}
> 1.
\end{equation}
Consequently, Beukers' method of Section~\ref{sec:motivated-derivation-beukers} applied to $(\chi, t, f, g, W)$ is insufficient to prove the irrationality of $W$.

\item 
A necessary condition for $(\chi,t,f,g,W)$ to be a Beukers certificate is that there exist two distinct special points $P, P' \ne \infty$ of $X$, and an integer $m$ with
$$
0 < |T(P) - m| < e^{-(k-1)}, \qquad |T(P') - m| \le |T(P) - m| .
$$

\end{enumerate}
\end{lem}

\begin{proof}
Proof of claim 1. Assume by contradiction that $W = p/s$ with $p, s \in \Z$, $s \ge 1$. By
Lemma~\ref{lem:certificate-properties} the numbers
$N_n = c\,D_n^{k-1}(s b_n - p a_n)$ are integers, and since $D_n^{1/n} \to
e$ by the prime number theorem, $\limsup |N_n|^{1/n} = e^{k-1}\rho_\kappa(W) < 1$. So
$N_n = 0$ for all large $n$, that is, $b_n = W a_n$ for all large $n$. But then
$\limsup|b_n - Wa_n|^{1/n} = 0$, contradicting
Lemma~\ref{lem:certificate-properties}, since $\rho_\kappa(W) > 0$ by
Lemma~\ref{lem:certificate-degeneracy}.

Proof of claim 2. By Lemma~\ref{lem:certificate-degeneracy}, $\rho_\kappa(W) > 0$, so
the fact that $(\chi,t,f,g,W)$ is not a Beukers certificate means that $\rho_\kappa(W) \ge e^{-(k-1)}$. Equality
cannot occur: $\rho_\kappa(W)$ is algebraic, being the distance from the special value
$T(P)$, an algebraic number, to an integer, while $e^{-(k-1)}$ is
transcendental. The relation \eqref{eq:limsup-dnkm1} follows from
Lemma~\ref{lem:certificate-properties} and $D_n^{1/n} \to e$. Since the $\limsup$ in \eqref{eq:limsup-dnkm1} is greater than $1$, the argument in the proof of claim 1 above breaks down, since, in the notation of that proof, $\limsup |N_n|^{1/n} = e^{k-1} \rho_\kappa(W) > 1$, so $N_n$ does not converge to $0$, and we do not arrive at a contradiction.

Proof of claim 3. 
Assume that $(\chi,t,f,g,W)$ is a Beukers certificate.
We will show that the condition of the claim is satisfied with $m=-\kappa$ (where $\kappa$ is determined as before by \eqref{eq:t-tkappa-rel}).
Let~$P$ attain the maximum in the definition of
$\rho_\kappa(W)$. Then, by the definitions and Lemma~\ref{lem:certificate-degeneracy}, $0 < \rho_\kappa(W) = |T(P) + \kappa| < e^{-(k-1)}$.
By Lemma~\ref{lem:certificate-degeneracy} there is a second special
point $P' \ne \infty$ outside $S_\kappa(W)$. Either $T(P') = -\kappa$, or $P'$ is one of the points over which the maximum defining $\rho_\kappa(W)$ is taken; in both cases $|T(P') + \kappa| \le \rho_\kappa(W) = |T(P) + \kappa|$.
\end{proof}

Thus a single diophantine quantity controls the whole landscape: the distance
from the special values of the moonshine hauptmoduls to the integers.
Appendix~\ref{app:best-rates} tabulates, for each class, the smallest value of
$\rho_\kappa(W)$ that Lemma~\ref{lem:certificate-degeneracy} permits.
For 6B at $k=4$ that distance is $(\sqrt2-1)^4 = 0.0294\ldots < e^{-3} =
0.0498\ldots$ and the gate is open; for 10D at $k=4$ it is
$(\sqrt5-2)^2 = 0.0557\ldots > e^{-3}$ and the gate is shut; for 6B at $k=6$ it
is again $0.0294\ldots$, now to be compared with $e^{-5} = 0.0067\ldots$, and
the gate is shut again. In the language of the definitions of this section, the examples of
Sections~\ref{sec:cn-first-example}--\ref{sec:cn-fourth-example} produce
quasi-certificates that are not certificates.

\paragraph{An example with two repairable points.}
In each of the quasi-certificates of
Sections~\ref{sec:cn-second-example}--\ref{sec:cn-fourth-example}, the set
$S_\kappa(W)$ consists of a single point. We end this section with an example in
which it has two. Take the class 15C, with $\Gamma = \Gamma_0(15)+15$, and weight
$k = 4$. The curve $X$ has six special points: the cusp $\infty$, the cusp
$\frac13$ (equivalently $\frac15$), at which $T = -3$, and four elliptic points of
order $2$, all of them fixed points of involutions in the coset
$\Gamma_0(15)W_{15}$. We take $\kappa = 3$, so that, as for 6B with $\kappa =
12$, the pole of $t$ is at a cusp, and
$$
t = t_3 = \frac{\eta(z)^3\,\eta(15z)^3}{\eta(3z)^3\,\eta(5z)^3}
= q - 3q^2 + 8q^4 - 9q^5 + \ldots .
$$
Writing $\varphi = \frac{1+\sqrt5}{2}$, the four elliptic points, at the
representatives specified by the convention described before
Definition~\ref{def:repairable}, and their $T$-values are
$$
\begin{array}{lll}
P_1 = \frac{i}{\sqrt{15}}, &
T(P_1) = \frac{5+5\sqrt5}{2}, &
T(P_1) + 3 = \varphi^5, \\[4pt]
P_2 = \frac12 + \frac{i}{2\sqrt{15}}, &
T(P_2) = -\frac{7+\sqrt5}{2}, &
T(P_2) + 3 = -\varphi, \\[4pt]
Q_1 = \frac14 + \frac{i}{4\sqrt{15}}, &
T(Q_1) = -\frac{7-\sqrt5}{2}, &
T(Q_1) + 3 = \varphi^{-1}, \\[4pt]
Q_2 = \frac58 + \frac{i}{8\sqrt{15}}, &
T(Q_2) = \frac{5-5\sqrt5}{2}, &
T(Q_2) + 3 = -\varphi^{-5}.
\end{array}
$$
Indeed, the segments from $0$ to $t(P_1) = \varphi^{-5}$ and to $t(P_2) =
-\varphi^{-1}$ lift to the parts of the lines $\re z = 0$ and $\re z = \frac12$
above $P_1$ and $P_2$, on which $T$ is real. The segments to $t(Q_1) = \varphi$
and $t(Q_2) = -\varphi^5$ pass $t(P_1)$ and $t(P_2)$, respectively, and their
lifts continue from there along the circles $|z| = 1/\sqrt{15}$ and $|z -
\frac12| = 1/(2\sqrt{15})$.

As in the second example, we take $g = \sum_{m \mid 15} \beta_m E_4(mz)$, an
eigenform of $W_{15}$ with eigenvalue $\varepsilon$ and with vanishing constant
term. This determines $g$ up to a constant, and the transformation law at $P_1$
forces $\varepsilon = -1$, since for $\varepsilon = +1$ the coefficient $L(2)$
does not vanish. Normalizing as before,
$$
g(z) = \frac{1}{240}\Big( E_4(z) - 126 E_4(3z) + 350 E_4(5z) - 225
E_4(15z) \Big) = q + 9q^2 - 98q^3 + 73q^4 + 476q^5 + \ldots,
$$
with $L$-function $L(s) = \big(1 - 126\cdot 3^{-s} + 350\cdot 5^{-s} -
225\cdot 15^{-s}\big)\zeta(s)\zeta(s-3)$. Writing $f = \sum_{m\mid 15} \alpha_m
E_2(mz)$, the solutions of $f(-1/15z) = -15z^2 f(z)$ with constant term $1$
form the family
$$
(\alpha_1, \alpha_3, \alpha_5, \alpha_{15}) \in \big(0, -\tfrac32, \tfrac52,
0\big) + \C\cdot(1,-21,35,-15),
$$
and we may take any member with $\alpha_1 \in \Q$, for instance $f =
\frac12\big(5E_2(5z) - 3E_2(3z)\big) = 1 + 36q^3 - 60q^5 + 108q^6 +
\ldots$.

Since $L(2) = 0$, $L(3) = \frac{7}{15}\zeta(3)$ and
$L(1) = 14\zeta'(-2) = -\frac{7\zeta(3)}{2\pi^2}$,
repeating the calculations of Lemmas~\ref{lem:gtilde-periodpoly}
and~\ref{lem:delta012-values} with $W_{15}$ in place of $W_6$ gives
$$
\widetilde g(z) + 15z^2\, \widetilde g(-1/15z) = L(3) + 2\pi i\,
L(2)\, z + \tfrac12 (2\pi i)^2 L(1)\, z^2 = \tfrac{7}{15}\zeta(3)\,
\big(1 + 15z^2\big),
$$
so $P_1$ is repairable, with $W_{P_1} = \frac{7}{15}\zeta(3)$. The
stabilizer of $P_2$ is generated by
$\sigma = \left(\begin{smallmatrix} 15 & -8 \\ 30 & -15
\end{smallmatrix}\right)$, of determinant $15$, which maps $\infty$ to
$\frac12$. The proof of Lemma~\ref{lem:6d-gtilde-periodpoly} applies with $w_2$
replaced by $\sigma$ and the cusp $\frac13$ by $\frac12$, and gives
$$
\widetilde g(z) + \tfrac{1}{15}(30z-15)^2\, \widetilde g(\sigma z)
= \delta_2 (30z-15)^2 + \delta_1 (30z-15) + \delta_0,
$$
with $\delta_0 = \Lambda(3)$, $\delta_1 =
\frac{\pi i}{15}\Lambda(2)$, $\delta_2 = -\frac{\pi^2}{450}\Lambda(1)$,
where now, since $q^n = (-1)^n e^{-2\pi n y}$ on the line $z = \frac12 + iy$,
$$
\Lambda(s) = \sum_{n=1}^\infty \frac{(-1)^n \gamma_n}{n^s}.
$$
Since $15$ is odd, $\gamma_{2^a n} = \sigma_3(2^a)\gamma_n$ for odd $n$, so the
terms of $L(s)$ with $n$ odd add up to $(1-2^{-s})(1-2^{3-s})L(s)$, and therefore
$$
\Lambda(s) = \Big(1 - 2\big(1-2^{-s}\big)\big(1-2^{3-s}\big)\Big) L(s).
$$
The factor in front equals $1$, $\frac52$ and $4$ at $s = 3, 2, 1$. Hence
$\delta_0 = \frac{7}{15}\zeta(3)$, $\delta_1 = 0$ and $\delta_2 =
\frac{7}{225}\zeta(3)$, that is,
$$
\widetilde g(z) + \tfrac{1}{15}(30z-15)^2\, \widetilde g(\sigma z)
= \tfrac{7}{15}\zeta(3) \Big(1 + \tfrac{1}{15}(30z-15)^2\Big),
$$
which says that $h = \widetilde g - \frac{7}{15}\zeta(3)$ satisfies $h(\sigma
z) = -15(30z-15)^{-2} h(z)$. So $P_2$ is repairable as well, with the same
constant $W_{P_2} = \frac{7}{15}\zeta(3)$. At $Q_1$ and $Q_2$ the analogous
calculation involves the twists by $i^n$ and $e^{5\pi i n/4}$, at the cusps
$\frac14$ and $\frac58$, and the constants come out non-real: numerically,
$$
W_{Q_1} = \tfrac{7}{15}\zeta(3) + \tfrac{2}{15}\pi^3 i, \qquad
W_{Q_2} = \tfrac{7}{15}\zeta(3) + \tfrac{3}{10}\pi^3 i.
$$

Thus, with $\chi$ the character of $\Gamma$ that is trivial on $\Gamma_0(15)$
and takes the value $-1$ on $W_{15}$, the tuple $(\chi, t_3, f, g,
\frac{7}{15}\zeta(3))$ is a quasi-certificate with $S_3(W) = \{P_1, P_2\}$.
The special points other than $\infty$ outside $S_3(W)$ are the
cusp $\frac13$, which carries the pole of $t$, and $Q_1$ and $Q_2$, so
$$
\rho_3(W) = \max\big(\varphi^{-1}, \varphi^{-5}\big) = \varphi^{-1} =
0.618\ldots .
$$
Repairing $P_2$ improves the rate from $\varphi$ to $\varphi^{-1}$, but this
is still far above $e^{-3}$. Numerically, the linear forms $b_n - Wa_n$,
where $(a_n) = 1, 0, 0, 36, 324, 2856, 25560, \ldots$, indeed decay like
$\varphi^{-n}$, as Lemma~\ref{lem:certificate-properties} predicts.

The calculation at $P_2$ used only that the level is odd. For
$\Gamma_0(N)+N$ with $N$ odd, the point $\frac12 + \frac{i}{2\sqrt N}$ is fixed
by $\left(\begin{smallmatrix} N & -(N+1)/2 \\ 2N & -N
\end{smallmatrix}\right) \in \Gamma_0(N)W_N$, and the same argument shows that
whenever $\frac{i}{\sqrt N}$ is repairable at weight $4$, so is $\frac12 +
\frac{i}{2\sqrt N}$, with the same constant.

\subsection{The classification}

\label{sec:cn-classification}

\begin{thm}[The moonshine gate spectrum]
\label{thm:gate-spectrum-new}
Let $\Gamma$ range over the Conway-Norton groups, let $T = T_\Gamma$ be
the McKay--Thompson series of $\Gamma$ normalized with constant term $0$, and let $P$ range over the special points of
$X$. 

\begin{enumerate}

\item For every integer $m$, either $T(P) = m$ exactly, or
\begin{equation}
\label{eq:gate-lower-bound-new}
\big| T(P) - m \big| \;\ge\; 17-12\sqrt2 = (\sqrt2-1)^4
= 0.0294372515\ldots,
\end{equation}
with equality precisely for the two order-$2$ elliptic points of the class 6B
curve, whose $T$-values are $5\pm12\sqrt2$. 

\item The complete list of pairs
$(\Gamma,P)$ with $0 < |T(P)-m| < e^{-3}$ for some $m \in \Z$ is given in the
following table:
\begin{center}
\upshape
\begin{tabular}{@{}l l l r l@{}}
\toprule
$\Gamma$ & $P$ & $T(P)$ & $m$ & $|T(P)-m|$ \\
\midrule
6B & $(12+i\sqrt6)/30$ & $5-12\sqrt2 = -11.97056\ldots$ & $-12$ & $0.02943\ldots$ \\
6B & $i/\sqrt6$ & $5+12\sqrt2 = 21.97056\ldots$ & $22$ & $0.02943\ldots$ \\
41A & $i/\sqrt{41}$ & $4.03146\ldots$ & $4$ & $0.03146\ldots$ \\
78BC & $(39+i\sqrt{39})/78$ & $-1.96557\ldots$ & $-2$ & $0.03442\ldots$ \\
71AB & $(71+i\sqrt{71})/142$ & $-2.04292\ldots$ & $-2$ & $0.04292\ldots$ \\
29A & $(29+i\sqrt{29})/58$ & $-3.04937\ldots$ & $-3$ & $0.04937\ldots$ \\
\bottomrule
\end{tabular}
\end{center}
All six points are elliptic of order $2$. In particular,
no special value of any moonshine hauptmodul lies within distance $e^{-5}$ of
an integer without being an integer.
\end{enumerate}
\end{thm}

\begin{proof}
The special points of all $174$ Conway-Norton curves, and the values of the
McKay--Thompson series at them, are tabulated in Appendix~\ref{app:special-values}. These values were calculated using computer code written by Claude AI. Assuming the correctness of the table, the claims of the theorem can be straightforwardly read by looking at the numerical values in the table. Since the table is long and involves $1385$
entries, it can be helpful to run an automated computer search on a digitally stored version of the table, but in any case human verification based on the table is also easy.
\end{proof}

Combining Theorem~\ref{thm:gate-spectrum-new} with
Lemma~\ref{lem:certificate-criterion} gives the classification. We write
$g_{\textnormal{B}}$ for Beukers' function \eqref{eq:beukers-assumptions-g}, and
$\chi_{\textnormal{B}}$ for its character, which is trivial on $\Gamma_0(6)$ and
takes the value $-1$ on $W_6$.

\begin{thm}[Classification of Beukers certificates]
\label{thm:classification-new}
\leavevmode
\begin{enumerate}

\item 
There are no Beukers certificates of even weight $k\ge 6$ for any Conway-Norton moonshine group. 
Therefore the framework of this paper cannot prove the irrationality of $\zeta(5)$ on any moonshine group.
\item The Beukers certificates of weight $4$ are precisely the tuples
$$
\big(\chi_{\textnormal{B}},\ t_{12},\ f,\ c\,g_{\textnormal{B}},\ \tfrac{c}{6}\zeta(3)\big),
\qquad c \in \Q^\times,
$$
on the class \textnormal{6B}, where $f$ ranges over the one-parameter family
\eqref{eq:beukers-assumptions-f}. Each of them has rate
$(\sqrt2-1)^4$ and gate margin
$e^3(\sqrt2-1)^4 = 0.5912\ldots < 1$.
\end{enumerate}
\end{thm}

Thus, up to the normalization of $(g,W)$ and the choice of $f$ within the
family \eqref{eq:beukers-assumptions-f}, among which Beukers' own function is
singled out by Theorem~\ref{thm:beukers-f-characterization}, Beukers'
functions $(t,f,g)$ together with $W = \tfrac16\zeta(3)$ form the unique
Beukers certificate of weight $k \ge 4$ on the $174$ Conway-Norton groups.

\begin{proof}[Proof of Theorem~\ref{thm:classification-new}, given
Theorem~\ref{thm:gate-spectrum-new}]
By Lemma~\ref{lem:certificate-criterion}, a Beukers certificate of weight $k$
requires two distinct special points $P, P' \ne \infty$ of $X$ and an integer
$m = -\kappa$ with
\begin{equation}
\label{eq:two-points-near-m}
0 < |T(P) - m| < e^{-(k-1)}, \qquad |T(P') - m| \le |T(P) - m| .
\end{equation}

Proof of claim 1. If $k \ge 6$ then $e^{-(k-1)} \le e^{-5} = 0.0067\ldots <
(\sqrt2-1)^4$, so by Theorem~\ref{thm:gate-spectrum-new} there is no such $P$
on any of the curves. Note that the argument is insensitive to the choice of
$f$, to the Eisenstein conditions, to the set $S_\kappa(W)$, and to $\kappa$: it is a
statement about the moonshine curves alone.

Proof of claim 2. At $k = 4$, Theorem~\ref{thm:gate-spectrum-new} leaves six
possibilities for the class together with $P$ and $m$: the class 6B with $P =
e_+$, $m = -12$ or with $P = e_-$, $m = 22$, and one point each on the classes
41A, 78BC, 71AB and 29A, with $m = 4, -2, -2, -3$ respectively. Since
$|T(P') - m| < e^{-3}$, the same theorem shows that either $T(P') = m$, or
$P'$, with the same class and the same $m$, is also among these six. The
latter is impossible, since no two of the six share both the class and $m$.
Hence $T(P') = m$: the integer $m$ must itself be a special value of $X$. By
the table of special values in Appendix~\ref{app:special-values}, the special values on
these five curves that are integers are $-12$ on 6B, $-2$ on 29A, $0$ on 41A
and $1$ on 78BC, and there are none on 71AB. So only the first possibility
remains, and the classes 29A, 41A, 71AB and 78BC, as well as the point $e_-$ of
6B, are ruled out by Lemma~\ref{lem:certificate-degeneracy} alone.

Thus $\Gamma = \Gamma_0(6)+6$, $\kappa = 12$, $P = e_+$, and $t = t_{12}$,
which is the coordinate $t_0$ of Section~\ref{sec:motivated-derivation-beukers}.
The special points of $X$ other than $\infty$ are the cusp $\tfrac12$, which
carries the pole of $t_{12}$, and $e_\pm$, with $T(e_\pm) = 5 \mp 12\sqrt2$, so
that $|T(e_+)+12| = (\sqrt2-1)^4$ and $|T(e_-)+12| = 17+12\sqrt2$. Since
$\rho_{12}(W) = (\sqrt2-1)^4$, we must have $e_- \in S_{12}(W)$, and by the
convention preceding Definition~\ref{def:repairable} this means that
\eqref{eq:coboundary-condition} holds for the Fricke involution $W_6$, which
fixes $i/\sqrt6$. The tuple $(\chi,t_{12},f,g,W)$ then satisfies Assumptions 1--9 of
Section~\ref{sec:assumptions}, with the constant $\tfrac16\zeta(3)$ of
Assumption 7 replaced by~$W$:
\begin{itemize}
\item Assumption 1 holds by the choice of class;
\item Assumption 2 is condition 1 of Definition~\ref{def:beukers-certificate};
\item Assumptions 3--5 and 9 follow from conditions 2 and 3 of that
definition. (Here $F = \Gamma$ and $N = 6$, and $\overline\chi = \chi$, since
$\chi$ is trivial on $\Gamma_0(6)$ and $W_6$ is an involution, so that $\chi$
only takes the values $\pm1$.)
\item Assumption 6 is the vanishing of the residue of $L(s)$ at $s = 4$, that
is, of the constant term of $g$ at the cusp $0$, which follows from its
vanishing at $\infty$ since $g$ is a Fricke eigenform;
\item Assumption 7 is $e_- \in S_{12}(W)$;
\item Assumption 8 is, by Lemma~\ref{lem:certificate-properties},
the inequality $\rho_{12}(W) < e^{-3}$ of condition 5.
\end{itemize}
In the derivation of Section~\ref{sec:motivated-derivation-beukers}, replacing
$\tfrac16\zeta(3)$ by $W$ multiplies the right-hand sides of
\eqref{eq:psi1236-newlinrel1}--\eqref{eq:psi1236-newlinrel3} by
$c = 6W/\zeta(3)$, and so it yields $g = c\,g_{\textnormal{B}}$. Here
$c \ne 0$ because $g \not\equiv 0$, and $c \in \Q$ because $g$ has rational
coefficients. The derivation also yields $f$ in the family
\eqref{eq:beukers-assumptions-f}.

Conversely, for each such tuple, $e_- \in S_{12}(W)$, since Beukers' functions
satisfy Assumption 7. By Lemma~\ref{lem:certificate-degeneracy}, two of the
points $\tfrac12$, $e_+$, $e_-$ lie outside $S_{12}(W)$, so $e_+ \notin
S_{12}(W)$. Hence $\rho_{12}(W) = |T(e_+)+12| =
(\sqrt2-1)^4 < e^{-3}$, and the tuple is a certificate.
\end{proof}

\appendix

\section{Table of Conway-Norton moonshine groups}
\label{app:cn-groups}

The table below lists the 174 distinct Conway-Norton groups (with the classes 27A and
27B merged into a single entry 27AB), one per row, in the natural order of
their class names. For each group it gives the class name, the symbol encoding
the representation~\eqref{eq:conway-norton-representation}, an explicit
formula for a hauptmodul, and the source of that formula.

The formulas are written in terms of $q = e^{2\pi i z}$, with the following
notation:
\begin{itemize}
\item $\eta(q^m) = q^{m/24} \prod_{n=1}^\infty (1-q^{mn})$ denotes the
Dedekind eta function evaluated at $mz$, that is, $\eta(mz)$.
\item $J(q) = E_4(z)^3/\eta(z)^{24} = q^{-1} + 744 + 196884\,q + \cdots$ is
Klein's $j$-invariant.
\item $G(q)$ and $H(q)$ are the Rogers-Ramanujan functions
$$
G(q) = \prod_{n=0}^\infty \frac{1}{(1-q^{5n+1})(1-q^{5n+4})},
\qquad
H(q) = \prod_{n=0}^\infty \frac{1}{(1-q^{5n+2})(1-q^{5n+3})}.
$$
\end{itemize}
The formulas are not normalized to have vanishing constant term. Each formula
in the column ``Hauptmodul $T+c$'' has a $q$-expansion of the form
$q^{-1} + c + O(q)$, and is equal to $T_\Gamma + c$, where $T_\Gamma$ is the
McKay-Thompson series of the group and $c$ is a constant. For example, for the
class 2B, the formula $\eta(q)^{24}/\eta(q^2)^{24} = q^{-1} - 24 + 276\,q -
\cdots$ is equal to $T_{\textnormal{2B}} - 24$.

\input{cn-groups-table.tex}

\newpage

\section{Special points and special values}
\label{app:special-values}

For each Conway--Norton class, the table below lists the special points $P$ of
the curve $X$ of Section~\ref{sec:beukers-triples}, each by one representative
in $\uhp \cup \Q \cup \{\infty\}$ (not necessarily the one singled out by the
convention preceding Definition~\ref{def:repairable}): first the cusps, then
the elliptic points, with their orders. Alongside each point are the value
$T(P)$ of the McKay--Thompson series, to six decimal places, and its minimal
polynomial over $\Q$, which is printed once for each Galois orbit of special
values.

\input{special-values-table.tex}

\newpage

\section{A lower bound for $\rho_\kappa(W)$ on each moonshine curve}
\label{app:best-rates}

For a Conway--Norton group $\Gamma$, let
$$
\rho^*(\Gamma) = \min_{\kappa \in \Z}\ \min_{P \ne P'}\ \max\big( |T(P)+\kappa|,\ |T(P')+\kappa| \big),
$$
where $P, P'$ range over pairs of distinct special points of $X$ other than
$\infty$; in other words, $\rho^*(\Gamma)$ is the minimum over $\kappa$ of the
second smallest of the distances $|T(P)+\kappa|$. By
Lemma~\ref{lem:certificate-degeneracy}, at least two special points other than
$\infty$ lie outside $S_\kappa(W)$, and the one carrying the pole of
$t_\kappa$, if there is one, has $|T(P)+\kappa| = 0$. Hence every Beukers
quasi-certificate on $\Gamma$ satisfies $\rho_\kappa(W) \ge \rho^*(\Gamma)$,
and the necessary condition in part 3 of Lemma~\ref{lem:certificate-criterion}
is precisely $\rho^*(\Gamma) < e^{-(k-1)}$. The table below lists
$\rho^*(\Gamma)$ for every class, together with a value of $\kappa$ attaining
the minimum and the two special values nearest to $-\kappa$. The class 6B,
with $\rho^*(\Gamma) = (\sqrt2-1)^4$, is the only one with $\rho^*(\Gamma) <
e^{-3}$; the next smallest values are those of 10D, 12H and 14C.

\input{rate-table.tex}

\end{document}

%% file: fundamental_domain_6B.tex
%
\begin{tikzpicture}[x=6cm, y=6cm, >=Stealth,
    every node/.style={font=\small}]
  \def\ytop{1.35}
  \def\cy{0.08165} 
  \definecolor{fdblue}{RGB}{214,234,255}
  \fill[fdblue]
    (-0.5,\ytop) -- (-0.5,0)
    arc[start angle=180, end angle=78.463, radius=1/12]
    arc[start angle=168.463, end angle=11.537, radius=0.40825]
    arc[start angle=101.537, end angle=0, radius=1/12]
    -- (0.5,\ytop) -- cycle;
  \draw[gray] (-0.75,0) -- (0.75,0);
  \draw[very thick]
    (-0.5,\ytop) -- (-0.5,0)
    arc[start angle=180, end angle=78.463, radius=1/12]
    arc[start angle=168.463, end angle=11.537, radius=0.40825]
    arc[start angle=101.537, end angle=0, radius=1/12]
    -- (0.5,\ytop);
  \draw[densely dotted] (-0.4,0) -- (-0.4,\cy);
  \draw[densely dotted] (0.4,0) -- (0.4,\cy);
  \foreach \p in {(-0.5,0), (0.5,0), (-0.4,\cy), (0.4,\cy)}
    \fill \p circle[radius=1.3pt];
  \draw (-0.86,-0.04) -- (0.75,-0.04);
  \draw (-0.86,-0.04) -- (-0.86,\ytop);
  \foreach \x/\lab in {-0.5/-\frac12, -0.4/-\frac25, 0/0, 0.4/\frac25, 0.5/\frac12}
    \draw (\x,-0.04) -- ++(0,-0.012) node[below] {$\lab$};
  \foreach \y in {0.0,0.2,0.4,0.6,0.8,1.0,1.2}
    \draw (-0.86,\y) -- ++(-0.012,0) node[left, font=\footnotesize] {$\y$};
  \node[below=14pt] at (0,-0.04) {$\re z$};
  \node[rotate=90, above=20pt] at (-0.86,0.675) {$\im z$};
  \node at (0,1.29) {\Large$\infty$};
  \node[anchor=west] at (-0.49,0.69) {$\re z=-\frac12$};
  \node[anchor=east] at (0.49,0.69) {$\re z=\frac12$};
  \node at (0,0.49) {$|z|=\frac{1}{\sqrt6}$};
  \node[font=\footnotesize] (Cm) at (-0.16,0.19) {$-\frac25+\frac{\sqrt6}{30}i$};
  \node[font=\footnotesize] (Cp) at (0.16,0.19) {$\frac25+\frac{\sqrt6}{30}i$};
  \draw[->, thin, shorten >=6pt] (Cm.west) -- (-0.41,\cy+0.006);
  \draw[->, thin, shorten >=6pt] (Cp.east) -- (0.41,\cy+0.006);
  \node[font=\footnotesize, anchor=east] (Lm) at (-0.51,0.29) {$|z+\frac{5}{12}|=\frac{1}{12}$};
  \node[font=\footnotesize, anchor=west] (Rm) at (0.51,0.29) {$|z-\frac{5}{12}|=\frac{1}{12}$};
  \draw[->, thin, shorten >=1.5pt] (Lm.south east) ++(-0.02,0) -- (-0.445,0.086);
  \draw[->, thin, shorten >=1.5pt] (Rm.south west) ++(0.02,0) -- (0.445,0.086);
\end{tikzpicture}

%% file: monodromy_loops_i.tex
\input{monodromy_common}
\begin{tikzpicture}[x=0.85cm, y=0.85cm, monodromy]
  \def\uz{1.0}   
  \def\rz{0.4}   
  \def\mum{2.6}  
  \def\rm{0.6}   
  \def\mup{4.7}  
  \def\d{0.04}   
  \draw[gray, ->] (-0.8,0) -- (6.1,0) node[right, black] {$\re u$};
  \draw[branch cut] (\mup,0) -- (5.9,0);
  \pgfmathsetmacro{\az}{asin(\d/\rz)}
  \draw[thick, loopzero, arrows at={0.3 and 0.75 step 0.4}]
    (\uz,\d) -- ({\rz*cos(\az)},\d)
    arc[start angle=\az, end angle=360-\az, radius=\rz] -- (\uz,-\d);
  \pgfmathsetmacro{\am}{asin(\d/\rm)}
  \draw[thick, loopmu, arrows at={0.09 and 0.95 step 0.28}]
    (\uz,\d) -- ({\mum-\rm*cos(\am)},\d)
    arc[start angle=180-\am, end angle=540+\am, radius=\rm] -- (\uz,-\d);
  \node[dot] at (0,0) {};      \node[below=10pt] at (0,0) {$0$};
  \node[dot] at (\mum,0) {};   \node[below=2pt] at (\mum,0) {$\mu_-$};
  \node[dot] at (\mup,0) {};   \node[below=2pt] at (\mup,0) {$\mu_+$};
  \node[dot] at (\uz,0) {};    \node[below right=-1pt] at (\uz,0) {$u_0$};
  \node[loopzero] at (-0.55,0.5) {$\sigma_0$};
  \node[loopmu] at (\mum+1.0,0.55) {$\sigma_{\mu_-}$};
\end{tikzpicture}

%% file: monodromy_lifts_i.tex
\input{monodromy_common}
\input{monodromy_lifts_data}
\begin{tikzpicture}[x=3.3cm, y=3.3cm, monodromy]
  \begin{scope}
    \clip (-0.6,-0.02) rectangle (1.15,1.25);
    \path[tile] plot coordinates {\tileS} -- cycle;
    \path[tile] plot coordinates {\tileWsix} -- cycle;
    \fundamentaldomainD
  \end{scope}
  \draw[gray] (-0.6,0) -- (1.15,0);
  \foreach \x/\lab in {-0.5/-\frac12, 0/0, 0.5/\frac12, 1/1}
    \draw[gray] (\x,0) -- ++(0,-0.02) node[below, black] {$\lab$};
  \draw[thick, loopzero, arrows at={0.1 and 0.95 step 0.2}]
    plot coordinates {\liftSigmaZero};
  \draw[thick, loopmu, arrows at={0.08 and 0.95 step 0.21}]
    plot coordinates {\liftSigmaMuMinus};
  \foreach \p in {(0,0.40825), (-0.5,0), (0.5,0)} \node[dot] at \p {};
  \node[dot] at (0,0.8) {};
  \node[dot, loopzero] at (1,0.8) {};
  \node[dot, loopmu] at (0,0.20833) {};
  \node at (-0.25,1.1) {$D$};
  \node at (0.8,1.1) {$S(D)$};
  \node at (-0.18,0.22) {$W_6(D)$};
  \node[above left] at (0,0.8) {$z_0$};
  \node[below] at (1,0.8) {$S(z_0)$};
  \node[right] at (0,0.20833) {$W_6(z_0)$};
  \node[above right=-1pt] at (0,0.40825) {$e_-$};
\end{tikzpicture}

%% file: monodromy_loops_ii.tex
\input{monodromy_common}
\begin{tikzpicture}[x=0.68cm, y=0.68cm, monodromy]
  \def\uz{0.7}   
  \def\mum{2.0}  
  \def\mup{5.6}  
  \draw[gray, ->] (-1.1,0) -- (8.0,0) node[right, black] {$\re u$};
  \draw[branch cut] (\mup,0) -- (7.8,0);
  \coordinate (u1) at ({\mup-0.85},0.3);
  \draw[thick, looppi, arrows at={0.1 and 0.95 step 0.2}]
    (\uz,0) .. controls (\uz,0.5) and (0.,0.75) .. (-0.35,1.05)
    .. controls (-0.7,1.35) and (0.1,2.2) .. (2.0,2.2)
    .. controls (3.8,2.2) and (4.4,1.0) .. (u1);
  \draw[thick, looppi, arrows at={0.2 and 0.9 step 0.3}]
    (u1) arc[start angle={180-19.44}, end angle={180-19.44+360}, radius=0.9014];
  \node[dot] at (0,0) {};      \node[below=2pt] at (0,0) {$0$};
  \node[dot] at (\mum,0) {};   \node[below=2pt] at (\mum,0) {$\mu_-$};
  \node[dot] at (\mup,0) {};   \node[below=2pt] at (\mup,0) {$\mu_+$};
  \node[dot] at (\uz,0) {};    \node[below=2pt] at (\uz,0) {$u_0$};
  \node[dot, looppi] at (u1) {}; \node[above left=-1pt] at (u1) {$u_1$};
  \node[looppi] at (3.6,2.05) {$\beta$};
  \node[looppi] at (\mup+0.95,0.9) {$\sigma_{\mu_+}$};
\end{tikzpicture}

%% file: monodromy_lifts_ii.tex
\input{monodromy_common}
\input{monodromy_lifts_data}
\begin{tikzpicture}[x=4.4cm, y=4.4cm, monodromy]
  \def\cy{0.08165} 
  \def\scene#1{%
    \path[tile] plot coordinates {\tileS} -- cycle;
    \path[tile] plot coordinates {\tileWsix} -- cycle;
    \path[tile] plot coordinates {\tileV} -- cycle;
    \fundamentaldomainD
    \draw[gray] (-0.6,0) -- (1.15,0);
    \draw[thick, looppi, arrows at={#1}] plot coordinates {\liftPi};
    \foreach \p in {(0,0.40825), (0.4,\cy), (0.5,0)} \node[dot] at \p {};
    \node[dot] at (0,0.8) {};
    \node[dot, looppi] at (0.40333,0.00667) {};
  }
  \begin{scope}
    \clip (-0.15,-0.02) rectangle (0.6,0.95);
    \scene{0.06 and 0.5 step 0.11}
  \end{scope}
  \foreach \x/\lab in {0/0, 0.5/\frac12}
    \draw[gray] (\x,0) -- ++(0,-0.02) node[below, black] {$\lab$};
  \node at (0.22,0.9) {$D$};
  \node at (0.2,0.2) {$W_6(D)$};
  \node[above left] at (0,0.8) {$z_0$};
  \node[above right=-1pt] at (0,0.40825) {$e_-$};
  \def\wx{0.35}  \def\wy{-0.003} \def\ww{0.11}  
  \def\ix{0.68}  \def\iy{0.1}    \def\iw{0.5}   
  \draw[gray] (\wx,\wy) rectangle ++(\ww,\ww);
  \draw[gray, densely dotted] (\wx+\ww,\wy+\ww) -- (\ix,\iy+\iw)
                              (\wx+\ww,\wy) -- (\ix,\iy);
  \begin{scope}
    \clip (\ix,\iy) rectangle ++(\iw,\iw);
    \begin{scope}[shift={(\ix,\iy)}, scale=\iw/\ww, shift={(-\wx,-\wy)}]
      \scene{0.47 and 0.9 step 0.04}
      \node[above right=1pt] at (0.4,\cy) {$e_+$};
      \node[right=2pt] at (0.4033,0.0067) {$V(z_0)$};
      \node at (0.375,0.03) {$V(D)$};
      \node at (0.44,0.1) {$D$};
    \end{scope}
  \end{scope}
  \draw[gray] (\ix,\iy) rectangle ++(\iw,\iw);
\end{tikzpicture}

%% file: fundamental_domain_10D.tex
\begin{tikzpicture}[x=4.3cm, y=4.3cm, >=Stealth,
    every node/.style={font=\scriptsize}]
  \def\ytop{1.1}
  \definecolor{fdblue}{RGB}{214,234,255}
  \fill[fdblue]
    (-0.5,\ytop) -- (-0.5,0.00000)
    arc[start angle=180.000, end angle=64.623, radius=0.05000]
    arc[start angle=154.623, end angle=71.565, radius=0.10541]
    arc[start angle=161.565, end angle=18.435, radius=0.31623]
    arc[start angle=108.435, end angle=25.377, radius=0.10541]
    arc[start angle=115.377, end angle=0.000, radius=0.05000]
    -- (0.5,\ytop) -- cycle;
  \draw[gray] (-0.56,0) -- (0.56,0);
  \draw[very thick, line join=round]
    (-0.5,\ytop) -- (-0.5,0.00000)
    arc[start angle=180.000, end angle=64.623, radius=0.05000]
    arc[start angle=154.623, end angle=71.565, radius=0.10541]
    arc[start angle=161.565, end angle=18.435, radius=0.31623]
    arc[start angle=108.435, end angle=25.377, radius=0.10541]
    arc[start angle=115.377, end angle=0.000, radius=0.05000]
    -- (0.5,\ytop);
  \foreach \p in {(-0.50000,0.00000), (0.50000,0.00000), (-0.30000,0.10000), (0.30000,0.10000), (-0.42857,0.04518), (0.42857,0.04518), (0.00000,0.31623)}
    \fill \p circle[radius=1.2pt];
  \node at (0,\ytop-0.08) {\Large$\infty$};
  \node[anchor=north east] (L0) at (0.5000,-0.0150) {$T=-6$};
  \node[anchor=south] (L1) at (0.0000,0.3312) {$T=3+4\sqrt5$};
  \node[anchor=south] (L2) at (0.3300,0.5000) {$T=-5$};
  \draw[->, thin, shorten >=2pt] (L2.south) ++(0,0) -- (0.30000,0.10000);
  \node[anchor=south west] (L3) at (-0.4700,0.5000) {$T=3-4\sqrt5$};
  \draw[->, thin, shorten >=2pt] (L3.south west) ++(0.03,0) -- (-0.42857,0.04518);
\end{tikzpicture}

%% file: fundamental_domain_6D.tex
\begin{tikzpicture}[x=4.3cm, y=4.3cm, >=Stealth,
    every node/.style={font=\scriptsize}]
  \def\ytop{1.1}
  \definecolor{fdblue}{RGB}{214,234,255}
  \fill[fdblue]
    (-0.5,\ytop) -- (-0.5,0.16667)
    arc[start angle=135.000, end angle=45.000, radius=0.23570]
    arc[start angle=90.000, end angle=0.000, radius=0.16667]
    arc[start angle=180.000, end angle=90.000, radius=0.16667]
    arc[start angle=135.000, end angle=45.000, radius=0.23570]
    -- (0.5,\ytop) -- cycle;
  \draw[gray] (-0.56,0) -- (0.56,0);
  \draw[very thick, line join=round]
    (-0.5,\ytop) -- (-0.5,0.16667)
    arc[start angle=135.000, end angle=45.000, radius=0.23570]
    arc[start angle=90.000, end angle=0.000, radius=0.16667]
    arc[start angle=180.000, end angle=90.000, radius=0.16667]
    arc[start angle=135.000, end angle=45.000, radius=0.23570]
    -- (0.5,\ytop);
  \foreach \p in {(0.00000,0.00000), (-0.33333,0.23570), (0.33333,0.23570)}
    \fill \p circle[radius=1.2pt];
  \node at (0,\ytop-0.08) {\Large$\infty$};
  \node[anchor=north] (L0) at (0.0000,-0.0150) {$T=4$};
  \node[anchor=south] (L1) at (-0.2500,0.3600) {$T=-3+4\sqrt2\,i$};
  \draw[->, thin, shorten >=2pt] (L1.south) ++(0,0) -- (-0.33333,0.23570);
  \node[anchor=south] (L2) at (0.2500,0.5000) {$T=-3-4\sqrt2\,i$};
  \draw[->, thin, shorten >=2pt] (L2.south) ++(0,0) -- (0.33333,0.23570);
\end{tikzpicture}

%% file: fundamental_domain_12H.tex
\begin{tikzpicture}[x=4.3cm, y=4.3cm, >=Stealth,
    every node/.style={font=\scriptsize}]
  \def\ytop{1.1}
  \definecolor{fdblue}{RGB}{214,234,255}
  \fill[fdblue]
    (-0.5,\ytop) -- (-0.5,0.00000)
    arc[start angle=180.000, end angle=0.000, radius=0.08333]
    arc[start angle=180.000, end angle=81.787, radius=0.04167]
    arc[start angle=171.787, end angle=8.213, radius=0.28868]
    arc[start angle=98.213, end angle=0.000, radius=0.04167]
    arc[start angle=180.000, end angle=0.000, radius=0.08333]
    -- (0.5,\ytop) -- cycle;
  \draw[gray] (-0.56,0) -- (0.56,0);
  \draw[very thick, line join=round]
    (-0.5,\ytop) -- (-0.5,0.00000)
    arc[start angle=180.000, end angle=0.000, radius=0.08333]
    arc[start angle=180.000, end angle=81.787, radius=0.04167]
    arc[start angle=171.787, end angle=8.213, radius=0.28868]
    arc[start angle=98.213, end angle=0.000, radius=0.04167]
    arc[start angle=180.000, end angle=0.000, radius=0.08333]
    -- (0.5,\ytop);
  \foreach \p in {(-0.50000,0.00000), (0.50000,0.00000), (-0.33333,0.00000), (0.33333,0.00000), (-0.28571,0.04124), (0.28571,0.04124), (0.00000,0.28868)}
    \fill \p circle[radius=1.2pt];
  \node at (0,\ytop-0.08) {\Large$\infty$};
  \node[anchor=north east] (L0) at (0.5000,-0.0150) {$T=-5$};
  \node[anchor=north] (L1) at (-0.3333,-0.0150) {$T=-4$};
  \node[anchor=south] (L2) at (0.0000,0.3037) {$T=3+4\sqrt3$};
  \node[anchor=south east] (L3) at (0.4700,0.4800) {$T=3-4\sqrt3$};
  \draw[->, thin, shorten >=2pt] (L3.south east) ++(-0.06,0) -- (0.28571,0.04124);
\end{tikzpicture}

%% file: cn-groups-table.tex
{\small
\setlength{\tabcolsep}{5pt}
\setlength{\extrarowheight}{2pt}
\begin{longtable}{@{}l l >{\raggedright\arraybackslash}p{\dimexpr\textwidth-4.6cm\relax} l@{}}
\toprule
Class & Symbol & Hauptmodul $T+c$ & Ref \\
\midrule
\endfirsthead
\toprule
Class & Symbol & Hauptmodul $T+c$ & Ref \\
\midrule
\endhead
\midrule \multicolumn{4}{r}{\emph{continued on next page}} \\
\endfoot
\bottomrule
\endlastfoot
1A & $1$ & $J(q)$ & \cite{conway-norton} \\[3pt]
2A & $2{+}$ & $\frac{\eta(q)^{24}}{\eta(q^{2})^{24}}+\frac{4096\,\eta(q^{2})^{24}}{\eta(q)^{24}}$ & \cite{conway-norton} \\[3pt]
2B & $2{-}$ & $\frac{\eta(q)^{24}}{\eta(q^{2})^{24}}$ & \cite{conway-norton} \\[3pt]
3A & $3{+}$ & $\frac{\eta(q)^{12}}{\eta(q^{3})^{12}}+\frac{729\,\eta(q^{3})^{12}}{\eta(q)^{12}}$ & \cite{conway-norton} \\[3pt]
3B & $3{-}$ & $\frac{\eta(q)^{12}}{\eta(q^{3})^{12}}$ & \cite{conway-norton} \\[3pt]
3C & $3|3$ & $J(q^{3})^{\frac{1}{3}}$ & \cite{conway-norton} \\[3pt]
4A & $4{+}$ & $\frac{\eta(q^{2})^{48}}{\eta(q)^{24}\,\eta(q^{4})^{24}}$ & \cite{conway-norton} \\[3pt]
4B & $4|2{+}$ & $\frac{\eta(q^{2})^{12}}{\eta(q^{4})^{12}}+\frac{64\,\eta(q^{4})^{12}}{\eta(q^{2})^{12}}$ & \cite{conway-norton} \\
\end{longtable}
}

%% file: special-values-table.tex
%
{\footnotesize
\setlength{\tabcolsep}{3pt}
\setlength{\extrarowheight}{0.5pt}
\begin{longtable}{@{}l r >{\raggedright\arraybackslash}p{3.4cm} >{\raggedright\arraybackslash}p{5.4cm} r@{}}
\toprule
& Order & $P$ & Min.\ poly.\ of $T(P)$ & $T(P)$ \\
\midrule
\endfirsthead
\toprule
& Order & $P$ & Min.\ poly.\ of $T(P)$ & $T(P)$ \\
\midrule
\endhead
\midrule \multicolumn{5}{r}{\emph{continued on next page}} \\
\endfoot
\bottomrule
\endlastfoot
\multicolumn{5}{@{}l}{\textbf{1A}\quad 1 cusp, 2 elliptic points} \\*
cusps: &  & $\infty$ &  & $\infty$ \\*
elliptic pts: & 3 & $(1+i\sqrt{3})/2$ & $T + 744$ & $-744.000000$ \\
 & 2 & $i$ & $T - 984$ & $984.000000$ \\[3pt]
\multicolumn{5}{@{}l}{\textbf{2A}\quad 1 cusp, 2 elliptic points} \\*
cusps: &  & $\infty$ &  & $\infty$ \\*
elliptic pts: & 4 & $(1+i)/2$ & $T + 104$ & $-104.000000$ \\
 & 2 & $i/\sqrt{2}$ & $T - 152$ & $152.000000$ \\
\end{longtable}
}

%% file: rate-table.tex
{\footnotesize
\setlength{\tabcolsep}{4pt}
\setlength{\extrarowheight}{0.5pt}
\begin{longtable}{@{}l r r l@{}}
\toprule
Class & $\kappa$ & $\rho^*(\Gamma)$ & the two special values nearest $-\kappa$ \\
\midrule
\endfirsthead
\toprule
Class & $\kappa$ & $\rho^*(\Gamma)$ & the two special values nearest $-\kappa$ \\
\midrule
\endhead
\midrule \multicolumn{4}{r}{\emph{continued on next page}} \\
\endfoot
\bottomrule
\endlastfoot
1A & $-120$ & $864.000000$ & $-744.000000$, \ $984.000000$ \\
2A & $-24$ & $128.000000$ & $-104.000000$, \ $152.000000$ \\
2B & $8$ & $32.000000$ & $24.000000$, \ $-40.000000$ \\
3A & $-12$ & $54.000000$ & $-42.000000$, \ $66.000000$ \\
3B & $1$ & $14.000000$ & $12.000000$, \ $-15.000000$ \\
3C & $6$ & $10.392305$ & $-6.000000 - 10.392305\,i$, \ $-6.000000 + 10.392305\,i$ \\
4A & $-8$ & $32.000000$ & $-24.000000$, \ $40.000000$ \\
4B & $8$ & $8.000000$ & $-16.000000$, \ $0.000000$ \\
4C & $0$ & $8.000000$ & $8.000000$, \ $-8.000000$ \\
4D & $0$ & $8.000000$ & $0.000000$, \ $0.000000 - 8.000000\,i$ \\
5A & $16$ & $0.360680$ & $-16.000000$, \ $-16.360680$ \\
5B & $5$ & $2.000000$ & $-5.000000 - 2.000000\,i$, \ $-5.000000 + 2.000000\,i$ \\
6A & $12$ & $2.000000$ & $-10.000000$, \ $-14.000000$ \\
6B & $12$ & $0.029437$ & $-12.000000$, \ $-11.970563$ \\
6C & $-4$ & $2.000000$ & $2.000000$, \ $6.000000$ \\
6D & $3$ & $5.656854$ & $-3.000000 - 5.656854\,i$, \ $-3.000000 + 5.656854\,i$ \\
6E & $3$ & $1.000000$ & $-3.000000$, \ $-4.000000$ \\
6F & $2$ & $2.000000$ & $-4.000000$, \ $0.000000$ \\
7A & $9$ & $1.000000$ & $-9.000000$, \ $-10.000000$ \\
7B & $2$ & $2.645751$ & $-2.500000 - 2.598076\,i$, \ $-2.500000 + 2.598076\,i$ \\
8A & $8$ & $0.686292$ & $-8.000000$, \ $-7.313708$ \\
8B & $4$ & $4.000000$ & $-8.000000$, \ $0.000000$ \\
8C & $0$ & $4.000000$ & $4.000000$, \ $-4.000000$ \\
8D & $0$ & $4.000000$ & $0.000000$, \ $0.000000 - 4.000000\,i$ \\
8E & $2$ & $2.000000$ & $-4.000000$, \ $0.000000$ \\
8F & $2$ & $2.000000$ & $-2.000000 - 2.000000\,i$, \ $-2.000000 + 2.000000\,i$ \\
9A & $7$ & $1.000000$ & $-7.392305$, \ $-6.000000$ \\
9B & $1$ & $2.645751$ & $-1.500000 - 2.598076\,i$, \ $-1.500000 + 2.598076\,i$ \\
10A & $6$ & $2.000000$ & $-4.000000$, \ $-8.000000$ \\
10B & $-3$ & $1.000000$ & $2.472136$, \ $4.000000$ \\
10C & $1$ & $4.000000$ & $2.000000$, \ $-1.000000 - 4.000000\,i$ \\
10D & $6$ & $0.055728$ & $-6.000000$, \ $-5.944272$ \\
10E & $1$ & $1.000000$ & $-1.000000$, \ $-2.000000$ \\
11A & $4$ & $0.519393$ & $-4.413750 - 0.313974\,i$, \ $-4.413750 + 0.313974\,i$ \\
12A & $4$ & $2.000000$ & $-2.000000$, \ $-6.000000$ \\
12B & $-3$ & $1.000000$ & $3.000000$, \ $4.000000$ \\
12C & $0$ & $2.000000$ & $2.000000$, \ $-2.000000$ \\
12D & $-2$ & $2.000000$ & $4.000000$, \ $0.000000$ \\
12E & $0$ & $2.000000$ & $2.000000$, \ $-2.000000$ \\
12F & $0$ & $0.171573$ & $0.000000$, \ $0.171573$ \\
12G & $1$ & $2.828427$ & $0.000000$, \ $-1.000000 - 2.828427\,i$ \\
12H & $4$ & $0.071797$ & $-4.000000$, \ $-3.928203$ \\
12I & $0$ & $1.000000$ & $0.000000$, \ $1.000000$ \\
12J & $2$ & $1.035276$ & $-1.732051 - 1.000000\,i$, \ $-1.732051 + 1.000000\,i$ \\
13A & $3$ & $1.000000$ & $-3.000000$, \ $-4.000000$ \\
13B & $1$ & $2.000000$ & $-1.000000 - 2.000000\,i$, \ $-1.000000 + 2.000000\,i$ \\
14A & $2$ & $0.656854$ & $-2.000000$, \ $-2.656854$ \\
14B & $-2$ & $1.000000$ & $2.000000$, \ $3.000000$ \\
14C & $4$ & $0.079508$ & $-4.000000$, \ $-3.920492$ \\
15A & $3$ & $2.000000$ & $-4.000000$, \ $-3.000000 - 2.000000\,i$ \\
15B & $-1$ & $1.293740$ & $2.000000$, \ $0.618034 - 1.236068\,i$ \\
15C & $3$ & $0.090170$ & $-3.000000$, \ $-3.090170$ \\
15D & $2$ & $0.267949$ & $-2.232051 - 0.133975\,i$, \ $-2.232051 + 0.133975\,i$ \\
16A & $0$ & $0.828427$ & $0.000000$, \ $0.828427$ \\
16B & $1$ & $1.000000$ & $-2.000000$, \ $0.000000$ \\
16C & $4$ & $0.343146$ & $-4.000000$, \ $-3.656854$ \\
17A & $3$ & $0.827441$ & $-2.561553 - 0.701728\,i$, \ $-2.561553 + 0.701728\,i$ \\
18A & $0$ & $2.645751$ & $1.000000$, \ $-0.500000 - 2.598076\,i$ \\
18B & $1$ & $1.000000$ & $-1.000000$, \ $-2.000000$ \\
18C & $-2$ & $0.464102$ & $2.000000$, \ $2.464102$ \\
18D & $0$ & $1.000000$ & $0.000000$, \ $0.500000 - 0.866025\,i$ \\
18E & $3$ & $0.101021$ & $-3.000000$, \ $-2.898979$ \\
19A & $1$ & $0.361103$ & $-1.334490 - 0.136058\,i$, \ $-1.334490 + 0.136058\,i$ \\
20A & $3$ & $1.000000$ & $-2.472136$, \ $-4.000000$ \\
20B & $0$ & $2.000000$ & $0.000000$, \ $0.000000 - 2.000000\,i$ \\
20C & $-1$ & $1.000000$ & $1.000000$, \ $2.000000$ \\
20D & $0$ & $1.236068$ & $0.000000$, \ $0.000000 - 1.236068\,i$ \\
20E & $0$ & $0.236068$ & $0.000000$, \ $0.236068$ \\
20F & $2$ & $0.119726$ & $-2.000000$, \ $-1.880274$ \\
21A & $4$ & $0.291503$ & $-4.000000$, \ $-4.291503$ \\
21B & $1$ & $1.000000$ & $-1.500000 - 0.866025\,i$, \ $-1.500000 + 0.866025\,i$ \\
21C & $0$ & $1.000000$ & $0.500000 - 0.866025\,i$, \ $0.500000 + 0.866025\,i$ \\
21D & $2$ & $0.122413$ & $-2.000000$, \ $-1.877587$ \\
22A & $1$ & $0.543689$ & $-0.808512 - 0.508852\,i$, \ $-0.808512 + 0.508852\,i$ \\
22B & $-2$ & $0.704402$ & $2.000000$, \ $1.295598$ \\
23AB & $1$ & $0.655866$ & $-1.337641 - 0.562280\,i$, \ $-1.337641 + 0.562280\,i$ \\
24A & $1$ & $1.000000$ & $-2.000000$, \ $0.000000$ \\
24B & $2$ & $0.535898$ & $-2.000000$, \ $-1.464102$ \\
24C & $-1$ & $0.585786$ & $1.000000$, \ $1.414214 - 0.414214\,i$ \\
24D & $1$ & $1.732051$ & $0.000000$, \ $-1.000000 - 1.732051\,i$ \\
24E & $1$ & $1.000000$ & $-2.000000$, \ $0.000000$ \\
24F & $0$ & $0.414214$ & $0.000000$, \ $0.414214$ \\
24G & $1$ & $1.082392$ & $0.000000$, \ $-1.414214 - 1.000000\,i$ \\
24H & $0$ & $0.267949$ & $0.000000$, \ $0.267949$ \\
24I & $2$ & $0.131652$ & $-2.000000$, \ $-2.131652$ \\
24J & $1$ & $0.517638$ & $-1.366025 - 0.366025\,i$, \ $-1.366025 + 0.366025\,i$ \\
25A & $3$ & $0.472136$ & $-2.618034$, \ $-3.472136$ \\
26A & $2$ & $0.521380$ & $-1.678678 - 0.410596\,i$, \ $-1.678678 + 0.410596\,i$ \\
26B & $2$ & $0.138527$ & $-2.000000$, \ $-1.861473$ \\
27A & $1$ & $0.809296$ & $-1.053622 - 0.807518\,i$, \ $-1.053622 + 0.807518\,i$ \\
27B & $1$ & $0.809296$ & $-1.053622 - 0.807518\,i$, \ $-1.053622 + 0.807518\,i$ \\
28A & $2$ & $0.171573$ & $-2.000000$, \ $-1.828427$ \\
28B & $2$ & $1.000000$ & $-2.000000$, \ $-3.000000$ \\
28C & $0$ & $1.000000$ & $1.000000$, \ $-1.000000$ \\
28D & $0$ & $0.281972$ & $0.000000$, \ $0.281972$ \\
29A & $0$ & $0.279668$ & $-0.269668 - 0.074116\,i$, \ $-0.269668 + 0.074116\,i$ \\
30A & $-3$ & $0.145898$ & $3.000000$, \ $2.854102$ \\
30B & $0$ & $1.000000$ & $0.000000$, \ $1.000000$ \\
30C & $0$ & $1.000000$ & $0.000000$, \ $1.000000$ \\
30D & $2$ & $0.145898$ & $-2.000000$, \ $-1.854102$ \\
30E & $0$ & $0.381966$ & $0.000000$, \ $-0.190983 - 0.330792\,i$ \\
30F & $1$ & $0.171573$ & $-1.000000$, \ $-0.828427$ \\
30G & $-1$ & $0.236068$ & $1.000000$, \ $1.236068$ \\
31AB & $2$ & $0.384576$ & $-2.380685 - 0.054573\,i$, \ $-2.380685 + 0.054573\,i$ \\
32A & $2$ & $0.306666$ & $-2.000000$, \ $-1.693334$ \\
32B & $1$ & $0.414214$ & $-1.414214$, \ $-0.585786$ \\
33A & $0$ & $0.823756$ & $0.395890 - 0.722388\,i$, \ $0.395890 + 0.722388\,i$ \\
33B & $0$ & $0.704402$ & $0.000000$, \ $-0.704402$ \\
34A & $0$ & $0.561553$ & $0.438447$, \ $0.561553$ \\
35A & $1$ & $1.923349$ & $-2.000000$, \ $-1.068074 - 1.922144\,i$ \\
35B & $1$ & $0.187830$ & $-1.000000$, \ $-1.187830$ \\
36A & $2$ & $0.464102$ & $-2.000000$, \ $-2.464102$ \\
36B & $0$ & $1.000000$ & $0.000000$, \ $-0.500000 - 0.866025\,i$ \\
36C & $0$ & $1.000000$ & $0.000000$, \ $1.000000$ \\
36D & $1$ & $0.189591$ & $-1.000000$, \ $-0.810409$ \\
38A & $1$ & $0.881239$ & $-1.075385 - 0.878009\,i$, \ $-1.075385 + 0.878009\,i$ \\
39A & $-1$ & $0.302776$ & $1.000000$, \ $0.697224$ \\
39B & $1$ & $0.302776$ & $-1.000000$, \ $-1.302776$ \\
39CD & $1$ & $0.195811$ & $-1.000000$, \ $-0.804189$ \\
40A & $1$ & $1.000000$ & $-2.000000$, \ $-1.000000 - 1.000000\,i$ \\
40B & $2$ & $0.763932$ & $-2.000000$, \ $-1.236068$ \\
40CD & $0$ & $0.346014$ & $0.000000$, \ $0.346014$ \\
41A & $2$ & $0.425099$ & $-1.693897 - 0.294975\,i$, \ $-1.693897 + 0.294975\,i$ \\
42A & $0$ & $1.000000$ & $0.000000$, \ $1.000000$ \\
42B & $-2$ & $0.208712$ & $2.000000$, \ $1.791288$ \\
42C & $1$ & $0.456850$ & $-1.000000$, \ $-1.395644 - 0.228425\,i$ \\
42D & $1$ & $0.208712$ & $-1.000000$, \ $-0.791288$ \\
44AB & $2$ & $0.704402$ & $-2.000000$, \ $-1.295598$ \\
45A & $3$ & $0.381966$ & $-2.854102$, \ $-2.618034$ \\
46AB & $0$ & $0.495098$ & $0.430160$, \ $-0.377439 - 0.320410\,i$ \\
46CD & $2$ & $0.245122$ & $-1.828427$, \ $-1.754878$ \\
47AB & $0$ & $0.499429$ & $-0.362769 - 0.343261\,i$, \ $-0.362769 + 0.343261\,i$ \\
48A & $0$ & $0.732051$ & $0.000000$, \ $0.732051$ \\
50A & $-1$ & $0.381966$ & $1.000000$, \ $0.618034$ \\
51A & $0$ & $0.480534$ & $0.300243 - 0.375189\,i$, \ $0.300243 + 0.375189\,i$ \\
52A & $0$ & $1.314596$ & $0.000000$, \ $-0.157298 - 1.305152\,i$ \\
52B & $0$ & $0.372192$ & $0.000000$, \ $0.372192$ \\
54A & $0$ & $1.000000$ & $-0.500000 - 0.866025\,i$, \ $-0.500000 + 0.866025\,i$ \\
55A & $-1$ & $0.382976$ & $1.381966$, \ $1.382976$ \\
56A & $1$ & $0.457577$ & $-1.000000$, \ $-0.542423$ \\
56BC & $1$ & $0.208239$ & $-0.978318 - 0.207107\,i$, \ $-0.978318 + 0.207107\,i$ \\
57A & $-1$ & $0.189003$ & $1.186234 - 0.032238\,i$, \ $1.186234 + 0.032238\,i$ \\
59AB & $2$ & $0.430338$ & $-2.205569$, \ $-1.570553 - 0.027685\,i$ \\
60A & $2$ & $0.236068$ & $-2.000000$, \ $-2.236068$ \\
60B & $0$ & $1.000000$ & $0.000000$, \ $-1.000000$ \\
60C & $1$ & $0.236068$ & $-1.000000$, \ $-1.236068$ \\
60D & $-1$ & $0.346014$ & $1.000000$, \ $0.786151 - 0.272020\,i$ \\
60E & $0$ & $0.381966$ & $0.000000$, \ $0.381966$ \\
60F & $1$ & $0.381966$ & $-1.000000$, \ $-0.618034$ \\
62AB & $-1$ & $0.375830$ & $0.682328$, \ $0.624170$ \\
66A & $2$ & $0.382976$ & $-2.372281$, \ $-2.382976$ \\
66B & $1$ & $0.242121$ & $-1.000000$, \ $-0.757879$ \\
68A & $2$ & $0.438447$ & $-1.600485$, \ $-1.561553$ \\
69AB & $2$ & $0.430160$ & $-2.091158$, \ $-1.569840$ \\
70A & $2$ & $0.594313$ & $-2.000000$, \ $-2.594313$ \\
70B & $-1$ & $0.303915$ & $1.000000$, \ $0.696085$ \\
71AB & $-1$ & $0.124710$ & $0.876353 - 0.016247\,i$, \ $0.876353 + 0.016247\,i$ \\
78A & $-1$ & $0.314596$ & $1.302776$, \ $1.314596$ \\
78BC & $-1$ & $0.337203$ & $1.000000$, \ $0.662797$ \\
84A & $0$ & $1.000000$ & $1.000000$, \ $-1.000000$ \\
84B & $0$ & $0.456850$ & $0.000000$, \ $0.000000 - 0.456850\,i$ \\
84C & $-1$ & $0.456850$ & $1.000000$, \ $1.395644 - 0.228425\,i$ \\
87AB & $0$ & $0.626615$ & $-0.273409 - 0.563821\,i$, \ $-0.273409 + 0.563821\,i$ \\
88AB & $1$ & $0.543689$ & $-0.839287$, \ $-1.191488 - 0.508852\,i$ \\
92AB & $0$ & $0.495098$ & $-0.430160$, \ $0.377439 - 0.320410\,i$ \\
93AB & $1$ & $0.277132$ & $-0.802763 - 0.194678\,i$, \ $-0.802763 + 0.194678\,i$ \\
94AB & $2$ & $0.265309$ & $-1.753537$, \ $-1.734691$ \\
95AB & $2$ & $0.130395$ & $-2.130162$, \ $-2.130395$ \\
104AB & $1$ & $0.773853$ & $-1.521380$, \ $-0.857874 - 0.760690\,i$ \\
105A & $-2$ & $0.405687$ & $1.618034$, \ $1.594313$ \\
110A & $-1$ & $0.381966$ & $1.000000$, \ $0.618034$ \\
119AB & $1$ & $0.480534$ & $-1.300243 - 0.375189\,i$, \ $-1.300243 + 0.375189\,i$ \\
\end{longtable}
}